\documentclass[11pt,leqno]{amsart}

\usepackage[T1]{fontenc}
\usepackage{lmodern,amssymb,mathrsfs}
\usepackage{microtype}
\usepackage[margin=1.0313in]{geometry}
\usepackage{etoolbox}
\allowdisplaybreaks[2]
\usepackage[colorlinks=true,linkcolor=blue,citecolor=red,urlcolor=blue,linktoc=all]{hyperref}
\usepackage[noabbrev]{cleveref}
\hypersetup{
  bookmarksdepth=3,
  pdftitle={Pseudo-Kobayashi Hyperbolicity and the Green-Griffiths-Lang Conjecture under a Two-Plane Curvature Condition},
  pdfauthor={Xiangsen Qin and Yuanhong Tian},
  pdfsubject={Entire curves, the Kobayashi pseudodistance and general type}
}

\makeatletter
\patchcmd{\@maketitle}{\dimen@34\p@}{\dimen@22\p@}{}{}
\patchcmd{\@starttoc}{32\p@\@plus14\p@}{14\p@\@plus3\p@}{}{}
\AtBeginDocument{\def\@textbottom{\vskip\z@\@plus\baselineskip}}
\newcommand{\introproofheading}{\@startsection{paragraph}{4}%
  \z@{.65\linespacing\@plus.15\linespacing\@minus.1\linespacing}%
  {.22\linespacing}{\normalfont\bfseries}}
\makeatother

\numberwithin{equation}{section}
\newtheorem{maintheorem}{Theorem}

\newtheorem{theorem}{Theorem}[section]
\newtheorem{lemma}[theorem]{Lemma}
\newtheorem{proposition}[theorem]{Proposition}
\newtheorem{corollary}[theorem]{Corollary}
\crefname{maintheorem}{Theorem}{Theorems}
\Crefname{maintheorem}{Theorem}{Theorems}
\crefname{theorem}{Theorem}{Theorems}
\Crefname{theorem}{Theorem}{Theorems}
\crefname{lemma}{Lemma}{Lemmas}
\Crefname{lemma}{Lemma}{Lemmas}
\crefname{corollary}{Corollary}{Corollaries}
\Crefname{corollary}{Corollary}{Corollaries}
\crefname{proposition}{Proposition}{Propositions}
\Crefname{proposition}{Proposition}{Propositions}
\crefname{section}{Section}{Sections}
\Crefname{section}{Section}{Sections}
\crefname{subsection}{Section}{Sections}
\Crefname{subsection}{Section}{Sections}
\newcommand{\restatementheading}{Theorem}
\newtheorem*{restatementinner}{\restatementheading}

\AtBeginEnvironment{lemma}{%
  \renewcommand{\labelenumi}{\textup{(\roman{enumi})}}}

\theoremstyle{definition}

\theoremstyle{remark}

\newcommand{\proofstep}[2]{\par\medskip\noindent\textbf{Step #1. #2.}\enspace\ignorespaces}

\newcommand{\R}{\mathbb R}
\newcommand{\C}{\mathbb C}
\newcommand{\PP}{\mathbb P}
\newcommand{\Z}{\mathbb Z}
\newcommand{\OO}{\mathcal O}
\newcommand{\Disc}{\mathbb D}
\newcommand{\T}{\mathbb T}
\newcommand{\ddc}{dd^c}
\DeclareMathOperator{\av}{av}
\DeclareMathOperator{\ord}{ord}
\DeclareMathOperator{\im}{im}

\DeclareMathOperator{\Sym}{Sym}
\DeclareMathOperator{\rk}{rk}

\DeclareMathOperator{\tr}{tr}

\newcommand{\fs}{\mathrm{FS}}

\DeclareMathOperator{\supp}{supp}
\DeclareMathOperator{\Hom}{Hom}

\newcommand{\bibdoi}[1]{\href{https://doi.org/#1}{DOI~\nolinkurl{#1}}}
\patchcmd{\thebibliography}{\labelsep .5em}{\labelsep .8em}{}{}
\apptocmd{\thebibliography}{%
  \addtolength{\baselineskip}{-.9pt}%
  \raggedright}{}{}

\title[Two-plane curvature and hyperbolicity]
{Hyperbolicity of Compact Complex Manifolds under a Two-Plane Curvature Condition}
\author[X. Qin]{Xiangsen Qin}
\address{Chern Institute of Mathematics and LPMC, Nankai University,
Tianjin 300071, China}
\email{qinxiangsen@nankai.edu.cn}
\author[Y. Tian]{Yuanhong Tian}
\address{School of Mathematics and Statistics, Beijing Institute of Technology,
Beijing 100081, China}
\email{yuanhongtian@bit.edu.cn}

\begin{document}

\begin{abstract}
Let $X$ be a compact complex manifold of dimension $n\ge2$ which is either
K\"ahler or of algebraic dimension at least $n-2$. Suppose that the two-plane
curvature condition on $\bigwedge^2T^{1,0}X$ holds with a potential
$\varphi\in C^2(X\setminus Z_\varphi,\R)$ bounded from above, where $Z_\varphi$
is a proper closed analytic subset of $X$.
We assume that for any holomorphic foliation by curves on a projective
manifold there exists a proper modification covered by finite abelian
quotient charts such that, at each singularity in these charts, the linear
part of a local generator of the lifted foliation has a nonzero eigenvalue.
Under this assumption, we prove that if $\dim Z_\varphi\le1$, then $X$ is pseudo-Kobayashi
hyperbolic and the union of the images of all nonconstant entire curves in $X$
is a finite union of rational and elliptic curves. In the projective case,
this proves the Green--Griffiths--Lang conjecture.
When $\dim Z_\varphi\le2$, we also prove that $X$ is Kobayashi hyperbolic
provided that all irreducible curves in $X$ and all surface components of
$Z_\varphi$ are of general type.
\end{abstract}
\AddToHook{env/equation/begin}{\def\HyperRaiseLinkDefault{2.5\baselineskip}}
\maketitle
\tableofcontents

\section{Introduction}\label{intro:sec}

By an \emph{entire curve} in a complex space $X$, we mean a holomorphic
map $\C\to X$. We say that $X$ is \emph{Brody hyperbolic} if every entire
curve is constant, and \emph{Kobayashi hyperbolic} if the Kobayashi
pseudodistance $d_X$ separates points. We put $d_X=+\infty$ for points in
different connected components. When $X$ is compact, these two notions are equivalent
by Brody's theorem \cite[Theorem~4.1]{Brody78} in the formulation of Lang
\cite[Theorem~VIII.1.1]{Lang91} (see also \cite[p.~166]{Lang86}).
In this case, we simply say that the space is \emph{hyperbolic}. Throughout this paper, all compact complex manifolds
are assumed to be connected and of positive dimension.

Let $S$ be a compact Riemann surface of genus $g$. By the uniformization theorem
\cite{Koebe07,Poin08}, $S$ is hyperbolic if and only if $g\ge2$.
Note that the degree of the canonical bundle $K_S$ is $2g-2$. Hence we have
\begin{equation}\label{intro:curve}
 S\text{ is hyperbolic}
 \quad\Longleftrightarrow\quad K_S\text{ is ample}
 \quad\Longleftrightarrow\quad S\text{ is of general type}.
\end{equation}

Kobayashi and Ochiai \cite[p.~7]{KO75} suggested that any reduced
irreducible compact hyperbolic complex space $X$ should be of general type,
i.e., $K_{\widetilde X}$ is big for any resolution $\widetilde X\to X$
(see \cite[Corollary~1.3]{Ueno73}). In dimension at least two, blowing up a smooth
point preserves the property of being of general type but introduces rational curves.

Lang \cite[Conjecture~5.6]{Lang86} conjectured that an irreducible
projective variety $X$ of positive dimension, possibly singular, is hyperbolic
if and only if every positive-dimensional irreducible subvariety of $X$,
including $X$ itself, is of general type. He further conjectured that $X$
is of general type if and only if it is pseudo-Kobayashi hyperbolic
\cite[Conjecture~VIII.1.4]{Lang91}.

Recall that a complex space $X$ is said to be \emph{pseudo-Kobayashi hyperbolic} if
there exists a proper closed analytic subset $E\subsetneq X$, called
an \emph{exceptional set} for $d_X$, such that
\begin{equation}\label{intro:sep}
d_X(x,y)>0\quad\text{whenever }x\in X\setminus E\text{ and }y\in X\setminus\{x\} .
\end{equation}
Denote by $\mathscr C(X)$ the union of all rational and elliptic curves in $X$,
i.e., all compact irreducible curves whose normalizations are of genus
zero or one. Then for any exceptional set $E$ for $d_X$, we have
\begin{equation}\label{intro:chain}
                   \mathscr C(X)\subseteq\bigcup_f f(\C)\subseteq E ,
\end{equation}
where $f$ runs over all nonconstant entire curves in $X$.
Indeed, the first inclusion follows from the uniformization theorem. The second follows from
\eqref{intro:sep} and the fact that $d_X(f(z),f(w))\le d_\C(z,w)=0$ for any $z,w\in\C$.

For any subset $A$ of a projective variety $X$, we denote by
$\overline A^{\mathrm{Zar}}$ its Zariski closure. Suppose that $X$ is irreducible
and of general type. Then the Green--Griffiths--Lang (GGL) conjecture
in its strong form asserts that $\overline{\bigcup_f f(\C)}^{\mathrm{Zar}}\subsetneq X$
\cite[Conjecture~5.8]{Lang86} (see also \cite[pp.~179--180]{Lang91}).
In its weak form, the conjecture asserts that each $f$ is algebraically degenerate, i.e.,
$\overline{f(\C)}^{\mathrm{Zar}}\subsetneq X$ \cite[Conjecture~5.5]{Lang86}.
For these two formulations, see \cite[Conjectures~1 and~2]{NWY07} and \cite[pp.~2--3]{Dem20}.
It follows from \eqref{intro:chain} and Chow's theorem \cite[Proposition~13]{Serre56}
that the strong form holds if $X$ is pseudo-Kobayashi hyperbolic.

\medskip
In this paper, assuming \hyperlink{assumption.RF}{\textup{(RF)}} below,
we give sufficient conditions in terms of curvature for a compact complex
manifold to be pseudo-Kobayashi hyperbolic or Kobayashi hyperbolic.

\subsection{Pseudo-Kobayashi hyperbolicity}\label{intro:inputs}

Let $(X,\omega_X)$ be a compact Hermitian manifold of dimension
$n\ge2$ and let $T^{1,0}X$ be its holomorphic tangent bundle. Suppose that there exist
a Hermitian metric $h_2$ on $\bigwedge^2T^{1,0}X$, a proper closed analytic subset $Z_\varphi\subsetneq X$
and a function $\varphi\in C^2(X\setminus Z_\varphi,\R)$ bounded from above such that
\begin{equation}\label{intro:curv}
 \langle R^{h_2}(v,\bar v)(v\wedge w),v\wedge w\rangle_{h_2}
 \le-\sqrt{-1}(\ddc\varphi-\omega_X)(v,\bar v)\|v\wedge w\|_{h_2}^2
\end{equation}
for any $x\in X\setminus Z_\varphi$ and any $v,w\in T^{1,0}_xX$.
Here $R^{h_2}$ denotes the Chern curvature tensor of $h_2$ and
$\ddc:=\frac{\sqrt{-1}}{2\pi}\partial\bar\partial$.
Note that $h_2$ need not be induced by a metric on $T^{1,0}X$.

Since $v\wedge(w+\lambda v)=v\wedge w$ for any $\lambda\in\C$, we may assume
that the two vectors are orthogonal. Thus, by homogeneity, it suffices
to verify \eqref{intro:curv} for $\omega_X$-orthonormal pairs.
If the left-hand side is negative for all such pairs on $X$, then by compactness
it is bounded from above by $-c\|v\wedge w\|_{h_2}^2$ for some $c>0$.
In this case, replacing $\omega_X$ by $c\omega_X$, we obtain \eqref{intro:curv} with $\varphi=0$
and $Z_\varphi=\varnothing$.

In case $h_2$ is induced by a K\"ahler metric $g$, for any two
$g$-orthonormal vectors $v,w$ we have
\begin{equation}\label{intro:ricci}
 \langle R^{h_2}(v,\bar v)(v\wedge w),v\wedge w\rangle_{h_2}
 =R^g(v,\bar v,v,\bar v)+R^g(v,\bar v,w,\bar w),
\end{equation}
where $R^g(v,\bar v,w,\bar w)=\langle R^g(v,\bar v)w,w\rangle_g$.
The right-hand side is negative for any such pair if and only if the metric
has negative $2$-Ricci curvature in the sense of Ni \cite{Ni21}.
For example, the Bergman metric on a bounded symmetric domain
\cite[\S9, (5)]{CCR22} and the metrics induced by immersive period maps
of polarized complex variations of Hodge structure \cite[\S2.1]{BC20} have this property.
One can also take the dual of a Griffiths-positive metric on
$\Omega_X^2=\bigwedge^2(T^{1,0}X)^*$ to obtain \eqref{intro:curv}
(see \cite{Moh22} for examples).

We will make use of the following assumption on foliations by curves.

\medskip\noindent
\MakeLinkTarget*{assumption.RF}\textbf{(RF).} \emph{Let $\mathcal F$ be a holomorphic foliation by
curves on a projective manifold $X$ of dimension $n$. Then there
exists a proper modification $\mu\colon Y\to X$ such that every
point of $Y$ has a neighbourhood biholomorphic to a quotient $U/G$,
where $U\subset\C^n$ is a domain and $G$ is a finite abelian group
acting holomorphically on $U$. The pullback of $\mathcal F$ by
$U\to U/G\hookrightarrow Y\xrightarrow{\mu}X$ is locally generated
by a holomorphic vector field $V$ whose zero set has codimension
at least two and such that $dV_p$ has at least one nonzero
eigenvalue whenever $V(p)=0$.}

An algebraic version of \hyperlink{assumption.RF}{\textup{(RF)}} was stated in
the exposition of the Resolution project \cite[Theorem~7.1]{RF26}.
Bhatt and Koll\'ar \cite{BK26} made public the Lean code which they received
anonymously. As they pointed out, the machine-generated exposition may
contain errors or may fail to describe the Lean formalization accurately.
Guo, Hou and Xie \cite[Theorem~C.1]{GHX26a} have proposed a proof of
an algebraic version with cyclic quotient charts. Since we have not
verified their proof, we keep \hyperlink{assumption.RF}{\textup{(RF)}}
as an assumption. In this paper, we only use the analytic version stated above.

Denote by $a(X)$ the algebraic dimension of $X$, i.e., the maximal number
of algebraically independent meromorphic functions on $X$.

\begin{maintheorem}\label[maintheorem]{intro:principal}
Assume \hyperlink{assumption.RF}{\textup{(RF)}}. Let $X$ be a compact complex manifold of
dimension $n\ge2$ satisfying \eqref{intro:curv} with
$\dim Z_\varphi\le1$. Suppose that $X$ is K\"ahler or that $a(X)\ge n-2$.
Then $X$ is pseudo-Kobayashi hyperbolic.
More precisely, the union of the images of all nonconstant entire curves
in $X$ coincides with $\mathscr C(X)$, which is a finite union of rational and elliptic
curves. Moreover, $Z_\varphi\cup\mathscr C(X)$ is an exceptional set for $d_X$.
\end{maintheorem}

In particular, if $X$ is projective, we obtain the strong form of
the GGL conjecture.

\subsection{Kobayashi hyperbolicity}
We now give conditions under which we can strengthen the conclusion of \Cref{intro:principal}
and obtain Kobayashi hyperbolicity.
\begin{maintheorem}\label[maintheorem]{intro:lang}
Assume \hyperlink{assumption.RF}{\textup{(RF)}}. Let $X$ be a compact complex manifold of
dimension $n\ge2$ satisfying \eqref{intro:curv} with
$\dim Z_\varphi\le2$. Suppose that $X$ is K\"ahler or that $a(X)\ge n-2$.
If every irreducible curve in $X$ and every
two-dimensional irreducible component of $Z_\varphi$ are of
general type, then $X$ is Kobayashi hyperbolic.
\end{maintheorem}

By \cite[Corollary~1.4]{QTHyp26}, the assumptions
on the curves in $X$ and the surface components of $Z_\varphi$ in
\Cref{intro:lang} are also necessary.

Let $X$ be a projective manifold with canonical bundle $K_X$ and let
$H$ be a fixed ample line bundle on $X$. For any smooth connected projective
curve $C$, we denote by $g(C)$ the genus of $C$.
By normalization and the Riemann--Hurwitz formula, $X$ is \emph{algebraically hyperbolic}
in the sense of Demailly \cite[Definition~3.2]{Dem20} if and only if there exists a constant $c>0$ such that
\begin{equation}\label{intro:degree}
                  \deg_C f^*H\le c(2g(C)-2)
\end{equation}
for every $C$ and every nonconstant morphism $f\colon C\to X$.

For any projective variety $Y$, denote by $\underline{\Hom}_{\C}(Y,X)$ the
scheme of morphisms from $Y$ to $X$. We say that $X$ is \emph{$1$-bounded}
if $\underline{\Hom}_{\C}(C,X)$ is of finite
type for any $C$, or equivalently, if the degrees $\deg_C f^*H$ are
bounded for each fixed $C$
\cite[Definition~1.10]{JK20}.
It is \emph{bounded} if $\underline{\Hom}_{\C}(Y,X)$ is of finite type
for every normal irreducible projective variety $Y$ \cite[Definition~4.1]{JK20}.
It is \emph{groupless} if every morphism from an abelian variety to
$X$ is constant \cite[Lemma~2.7]{JK20}.

As an application of \Cref{intro:lang}, we obtain the following result concerning
the hyperbolicity conjectures of Lang and Demailly and the boundedness conjecture
of Javanpeykar and Kamenova \cite[Conjectures~1.3, 1.4 and~11.3]{JK20} (see also \cite{JK26}).

\begin{corollary}\label[corollary]{intro:bounded}
Assume \hyperlink{assumption.RF}{\textup{(RF)}}. Let $X$ be a projective
manifold of dimension at least two satisfying \eqref{intro:curv} with
$\dim Z_\varphi\le2$. Then the following conditions are equivalent.
\begin{enumerate}
\renewcommand{\labelenumi}{\textup{(\roman{enumi})}}
\item $X$ is Kobayashi hyperbolic.
\item $X$ is algebraically hyperbolic.
\item $X$ is bounded.
\item $X$ is $1$-bounded.
\item For every normal irreducible projective variety $Y$ and points
$y\in Y$ and $x\in X$, there are only finitely many morphisms
$f\colon Y\to X$ with $f(y)=x$.
\item $X$ is groupless.
\item Every positive-dimensional irreducible subvariety of $X$,
including $X$ itself, is of general type.
\end{enumerate}
In \textup{(vii)}, one may equivalently require that $K_X$ be ample and
that every positive-dimensional proper irreducible subvariety be of
general type. If $\dim Z_\varphi\le1$, each of the above conditions is
also equivalent to the nonexistence of rational and elliptic curves in $X$.
\end{corollary}

Let $X$ be a compact K\"ahler manifold of dimension at least two with
negative $2$-Ricci curvature. By a theorem of Chu, Lee and Tam \cite{CLT22}, $K_X$ is
ample and hence $X$ is projective. By \eqref{intro:ricci}, we know that \eqref{intro:curv} holds with
$Z_\varphi=\varnothing$. Applying \Cref{intro:principal}, we see that the manifold is pseudo-Kobayashi
hyperbolic. Moreover, by \Cref{intro:bounded}, $X$ is hyperbolic
if and only if $\mathscr C(X)=\varnothing$.

Zheng conjectured that any compact K\"ahler manifold of general type with
nonpositive sectional curvature is hyperbolic
\cite[Conjecture~2]{Zhe02}. As pointed out by Dong and Yu
\cite[Theorem~1.1 and Remark~1.2]{DongYu26}, this follows from the results
of Kobayashi, Zheng and Liu without assuming \hyperlink{assumption.RF}{\textup{(RF)}}.
Dong and Yu also proved the existence of a metric of negative holomorphic
sectional curvature in the original K\"ahler class. We verify \eqref{intro:curv}
for the original metric in \Cref{new:results}.

For any smooth projective surface $M$, we have $\bigwedge^2T^{1,0}M=K_M^{-1}$.
Hence, if $M\to S$ is a smooth projective modification of a compact
complex surface of general type, it follows from the bigness of $K_M$ that
\eqref{intro:curv} holds with $\dim Z_\varphi\le1$ (see \Cref{new:results}).
\par\ifdim\pagegoal<\dimexpr\pagetotal+3\baselineskip\relax\pagebreak[4]\fi
\begin{corollary}\label[corollary]{intro:surface}
Assume \hyperlink{assumption.RF}{\textup{(RF)}}. Let $S$ be a reduced irreducible compact
complex surface. If $S$ is of general type, then $S$ is
pseudo-Kobayashi hyperbolic. If $S$ is projective, then $S$ is
hyperbolic if and only if $S$ and all its irreducible curves are
of general type.
\end{corollary}

Recently, Guo, Hou and Xie \cite[Theorems~1.1 and~1.4]{GHX26a}
announced that the strong form of the GGL conjecture holds for smooth projective
surfaces of general type and that a general surface
of degree $d\ge5$ in $\PP^3$ is hyperbolic.

By \cite[Corollary~1.5]{QTHyp26}, every irreducible pseudo-Kobayashi
hyperbolic projective surface is of general type.
Hence, under \hyperlink{assumption.RF}{\textup{(RF)}}, we obtain from \Cref{intro:surface}
the two equivalences conjectured by Lang for irreducible projective surfaces.

Let $S$ be a smooth projective surface of general type with Chern numbers
$c_1^2,c_2$. Lu and Yau \cite[Theorem~1]{LY90} proved the strong form
of the GGL conjecture in case $c_1^2>2c_2$. If $c_1^2>c_2$, the finiteness
of rational and elliptic curves was proved by Bogomolov
\cite[Corollary~4]{Bog77} (see also \cite[Corollary~3.4.5]{Des79})
and the algebraic degeneracy of entire curves by McQuillan
\cite[Theorem~0.2]{McQ98}. In fact, both proofs work if the cotangent
bundle $\Omega_S^1$ is big \cite[pp.~123--124, 142--143]{McQ98}.
If $S$ admits two linearly independent holomorphic one-forms, the algebraic degeneracy of entire curves
follows from \cite[Corollary~1.1]{NWY07} and the finiteness of rational and elliptic curves from \cite[Corollary~1.2]{Lu10}.

\subsection{Proof strategy}\label{intro:strategy}
Let $X$ be as in \Cref{intro:principal} or \Cref{intro:lang}
and set $n=\dim X$. We first prove that $X$ is \emph{Moishezon}, i.e., bimeromorphic to a projective
manifold. In case $a(X)\ge n-2$, we resolve the indeterminacies of
a dominant meromorphic map $X\dashrightarrow\PP^{n-2}$ and consider its
Stein factorization. It follows from \eqref{intro:curv} that the fibers over a nonempty
open set are surfaces of general type. We can then apply a criterion of Koll\'ar
\cite[Corollary~20]{Kol22} (see \Cref{sec:fields}).

Now suppose that $X$ is K\"ahler and $n\ge3$. In \Cref{intro:principal}, we have
$\dim Z_\varphi\le1$, while in \Cref{intro:lang}, there are no rational
curves in $X$. In both cases we show that $K_X$ is nef. By a theorem of Yau we can construct
twisted K\"ahler--Einstein metrics \cite[\S6, Lemma~2]{Yau78}.
Using \eqref{intro:curv}, we obtain a uniform positive lower bound for their volumes.
This implies that $K_X$ is big (see \Cref{pre:kahler}).
We then reduce the proofs of the two theorems to the following proposition,
which will be proved in \Crefrange{jets:sec}{se:section}.
\begin{proposition}\label[proposition]{intro:obstruction}
Assume \hyperlink{assumption.RF}{\textup{(RF)}}. Let $X$ be a compact Moishezon manifold of
dimension at least two satisfying \eqref{intro:curv}.

\textup{(i)} If $\dim Z_\varphi\le1$ and $X$ contains only finitely
many rational and elliptic curves, then every nonconstant entire
curve in $X$ lies in $\mathscr C(X)$.

\textup{(ii)} If $Z_\varphi$ is hyperbolic and $X$ contains no
rational or elliptic curves, then $X$ is hyperbolic.
\end{proposition}

\introproofheading{\Cref{intro:principal} and \Cref{intro:lang}.}

In \Cref{intro:principal}, any rational or elliptic curve contained in $Z_\varphi$
is an irreducible component since $\dim Z_\varphi\le1$. By \Cref{gt:finite}, there are only finitely many
rational or elliptic curves meeting its complement. Set $E=Z_\varphi\cup\mathscr C(X)$.
To prove \eqref{intro:sep}, suppose that the derivatives at the origin of discs
centered in a compact subset of $X\setminus E$ are not uniformly bounded.
By the reparametrization and the area estimate in \Cref{nc:relative}, we obtain
an entire curve $g$ such that $\Xi(g'(0))=1$, where $\Xi$ vanishes
over $E$. Thus $g$ is nonconstant and $g(0)\notin E$, which contradicts
\Cref{intro:obstruction}\textup{(i)}.

In \Cref{intro:lang}, we only assume that \eqref{intro:curv} holds outside
$Z_\varphi$. Any irreducible curve in $X$ is hyperbolic since its
normalization has genus at least two. As in the proof of \Cref{intro:surface}, we see that
each surface component of $Z_\varphi$ is hyperbolic as well. Since the image of any entire curve in $Z_\varphi$
is contained in one irreducible component, $Z_\varphi$ is hyperbolic. Now the assertion follows from
\Cref{intro:obstruction}\textup{(ii)}.

\introproofheading{\Cref{intro:obstruction}.}

Suppose on the contrary that one of the two assertions does not hold. Then there exists
an entire curve $a\colon\C\to X$ whose analytic Zariski closure $W$
meets $X\setminus Z_\varphi$ and is of dimension at least two
(see \Cref{pl:sec}). We first lift $a$ to a smooth projective modification
$X_0\to W$ and then successively to the Demailly--Semple tower of
$X_0$ \cite[\S6.A]{Dem20}. Denote by $Z_j$ the Zariski closure of
the $j$-th lift. By \eqref{pl:increments}, we have
$\dim Z_{j+1}-\dim Z_j=q\ge0$ for all sufficiently large $j$.

Suppose that $q>0$. For sufficiently large $j$, by reparametrizing
the $j$-th lift we get a $k$-dimensional orbit of $k$-jets over a
general point of the lifted curve in $Z_{j+k}$. Hence the dimension
of the Zariski closure of the union of these orbits is at least
$\dim Z_{j+k}+k=\dim Z_j+k(q+1)$. It follows that this closure is the whole
bundle of $k$-jets tangent to the induced distribution of rank $q+1$.
Note that the jet differential constructed in \Cref{pl:degrees} may vanish on all these jets.
We use its first nonzero normal coefficient to get a bundle map as in \eqref{pl:direct}. By Jensen's formula and the jet estimate, we have $T_a(R)=O(\log R)$. Thus $a$ has finite area by \eqref{pre:area}
and extends to $\PP^1$, which contradicts $\dim W\ge2$. Hence $q=0$ and we obtain a foliation by curves
(see \Cref{pl:terminal}).

Near a singularity, the velocity of a leaf alone may not suffice to estimate the normal
transport. By \hyperlink{assumption.RF}{\textup{(RF)}}, on the cover of each of the chosen quotient charts,
the linear part of a local generator has a nonzero eigenvalue at each
of its zeros. From this we obtain the lower bound in \eqref{gr:chartbound}.

By taking a limit of the normalized currents of integration over the
lifted discs, we obtain a holonomy invariant transverse measure. Using a modification
of Duval's method of choosing discs and annuli \cite[\S\S1--3]{Duv08}, we prove that this measure
is nonzero and that the universal cover of almost every leaf is $\C$.
If the measure had an atom, then by holonomy invariance the limiting
current would have infinite mass, since the projection of the corresponding leaf has infinite area
(see \Cref{co:law}).
In order to compare two neighbouring leaves, we need to estimate the growth
of parallel sections of the normal bundle. For this purpose, consider a
parallel flag in the pullback of the normal bundle to the covering plane.
The first line of the flag projects generically to a nonzero normal direction in
$X$. By \eqref{intro:curv}, its mean growth rate is positive. However, a
limiting transverse secant may first occur in any one of the successive
quotients. Applying Berndtsson's theorem on weighted Bergman kernels
\cite[Theorem~1.1]{Ber06} and the Hahn--Banach theorem, we can choose
the flag in such a way that the mean growth rates of these quotients
are nondecreasing (see \Cref{fl:ordered}).

We next consider the growth of the area of discs on the covering plane.
If the order were less than one on a set of positive measure, we would obtain
a single-valued primitive of a limiting Cauchy transform on an annulus
on which its period is nonzero (see \Cref{sl:no-slow}). By varying the center
of the discs, we rule out the case where the order is greater than one (see \Cref{li:one}).
To prove the linear growth of the area, we use the estimates of Tolsa
for analytic capacity \cite{Tol02,Tol03} to compare the radial averages.
We then prove that on almost every covering plane the rescaled area measures
converge to a positive multiple of arclength on a line passing through the origin
(see \Cref{li:result}).
For each line quotient, we can choose paths in one of the two half-planes
along which the norm of a nonzero parallel section grows.
By \eqref{li:sector} and the proof of \eqref{se:tail}, the weighted flag areas
can be made arbitrarily small by translating sectors of fixed aperture.
On the other hand, using a common time parameter to compare the two leaves
up to the first contact, we obtain a positive lower bound for the sum
of these areas. This is a contradiction.

\section{Preliminaries}\label{pre:sec}

\subsection{Notation and conventions}

For any $z\in\C$ and $r>0$, we put $D(z,r):=\{\zeta\in\C:|\zeta-z|<r\}$,
$D_r:=D(0,r)$, $D_\infty:=\C$, $\Disc:=D_1$ and $\T:=\partial\Disc$.
Denote by $dA=(\sqrt{-1}/2)\,dz\wedge d\bar z$ the Euclidean area form.
We use $\av$ to denote the average on a circle with respect to arclength
or on a disc with respect to area. Denote by $\Delta$ the Euclidean
Laplacian and set $\mathscr L:=\Delta/4=\partial_z\partial_{\bar z}$.
Then we have, in the sense of distributions,
\[
 \ddc u=\pi^{-1}\mathscr L u\,dA\quad(u\in L^1_{\rm loc}),\qquad
 \ddc\log|z-a|^2=\delta_a,
\]
where $\delta_a$ is the unit point mass at $a$. For any real $(1,1)$-form
$\Omega$ on a complex manifold $M$, we write $\Omega[v]:=-\sqrt{-1}\Omega(v,\bar v)$
for $v\in T^{1,0}M$. Let $g\colon S\to M$ be a holomorphic map from a
Riemann surface $S$. In a local coordinate $z$, we write $g'=dg(\partial_z)$.
Then we have $g^*\Omega=2\Omega[g']\,dA$.

Let $(E,h)$ be a Hermitian holomorphic vector bundle over $X$. Denote by
$\nabla$ its Chern connection and put $R^h=\nabla^2$ and $c_1(E,h)=\frac{\sqrt{-1}}{2\pi}\tr R^h$.
Recall that if $e$ is a local holomorphic frame of a Hermitian line bundle $L$, then we have $c_1(L)=-\ddc\log\|e\|^2$.
For any nonzero holomorphic section $\sigma$ of $L$ over a connected
Riemann surface, we have
$\ddc\log\|\sigma\|^2=\sum_a\ord_a(\sigma)\delta_a-c_1(L)$,
where $\ord_a$ denotes the vanishing order of the section at $a$.
Now let $F\subset E$ be a holomorphic subbundle. Denote by
$\nabla^F$ and $\mathrm{II}$ the Chern connection of the subbundle and its second fundamental form, respectively.
Writing $\nabla$ in block form with respect to $F\oplus F^\perp$, we see that the first column is $(\nabla^F,\mathrm{II})^t$
and the upper right block is $-\mathrm{II}^*$. Computing the upper left block of the square, we obtain for any
$u\in F_x$ and $v\in T_x^{1,0}X$,
\begin{equation}\label{pre:subbundle}
 \langle R^F(v,\bar v)u,u\rangle
     =\langle R^h(v,\bar v)u,u\rangle-\|\mathrm{II}_v u\|^2 ,
\end{equation}
where $R^F=(\nabla^F)^2$ and $\mathrm{II}_v=\mathrm{II}(v)$.
In the following, by a Hermitian metric we always mean a smooth one
unless otherwise specified. When there is no confusion, we will omit
the metric in the notation.
We use $c,C>0$ to denote constants which may be different at different occurrences
and which depend only on the fixed data and the parameters indicated.

Suppose that $X$ satisfies \eqref{intro:curv} and let $f\colon S\to X$
be a nonconstant holomorphic map from a connected Riemann surface
such that $f(S)\not\subset Z_\varphi$. In a local coordinate $z$ on $S$, put
\[
 \mathcal V:=\bigwedge^2T^{1,0}X,\qquad V_z:=f'(z)\wedge T^{1,0}_{f(z)}X .
\]
Adding a constant to the potential if necessary, we may assume that
$\sup_{X\setminus Z_\varphi}\varphi=0$. Put $c_X:=1/(2\pi)$ and let $D$ be a Hermitian holomorphic line bundle on $S$. For any integers $1\le q<\dim X$ and $Q\ge1$,
let $P\colon D\to f^*(\bigwedge^q\mathcal V)^{\otimes Q}$ be a nonzero holomorphic bundle map
whose image is generically contained in $(\bigwedge^q V_z)^{\otimes Q}$.
On the complement of $f^{-1}(Z_\varphi)$, put
$\|P\|_X^2:=e^{qQ c_X\varphi\circ f}\|P\|^2$, where the norm on the
right-hand side is induced by $h_2$ and the metric on $D$. We claim that, as currents on $S$,
\begin{equation}\label{pl:direct}
 \ddc\log\|P\|_X^2\ge c_1(D)+Qq c_X f^*\omega_X .
\end{equation}
Indeed, outside $f^{-1}(Z_\varphi)$ and the zero sets of $f'$ and $P$, we can
choose an orthonormal basis of $V_z$ with respect to which the restriction of
$\langle R^{h_2}(f',\overline{f'})\,\cdot,\cdot\rangle_{h_2}$ is diagonal.
With respect to the induced basis of $(\bigwedge^q V_z)^{\otimes Q}$,
the restriction of the ambient curvature form is also diagonal, and each diagonal entry is a sum of $qQ$
eigenvalues of the preceding form. Hence by \eqref{intro:curv} and
\eqref{pre:subbundle} applied to the image line, we obtain
\[
 c_1(D)-\ddc\log\|P\|^2=c_1(P(D))
      \le Qq c_X f^*(\ddc\varphi-\omega_X).
\]
Subtracting a local potential of the right-hand side of \eqref{pl:direct}
from $\log\|P\|_X^2$, we obtain a subharmonic function. Since $\|P\|_X\le\|P\|$,
this function is locally bounded from above and hence extends across the isolated points.

Let $0<R\le\infty$ and let $g\colon D_R\to(M,\Omega)$ be a holomorphic disc
in a Hermitian manifold. For any smooth real two-form $\eta$ on $M$ and any $0<s,r<R$, we define
\begin{equation}\label{pre:area}
 A_g(s,\eta):=\int_{D_s}g^*\eta,\qquad
 T_g(r,\eta):=\int_0^r A_g(s,\eta)\frac{ds}s
             =\int_{D_r}\log\frac r{|z|}\,g^*\eta .
\end{equation}
In the following, if $\eta=\Omega$, we simply write $A_g,T_g$ for the area and the characteristic
function, respectively. Note that we can also take $s=R$ in the definition of $A_g(s)$.
We will use the same notation as in \eqref{pre:area} when working on analytic subspaces
or when the form is multiplied by a bounded Borel function. In particular, we will use the
indicator function $\mathbf1_E$ of a Borel subset $E\subset M$ as a weight.

Suppose that $u\in L^1_{\rm loc}(D_R)$ can be written locally as the sum of a subharmonic
function and a smooth function. Then, with our choice of normalization, by Jensen's formula we have
\begin{equation}\label{pre:jensen}
 \tfrac12\left(\av_{|z|=r}u-\av_{|z|=s}u\right)
 =\int_s^r\left(\int_{D_t}\ddc u\right)\frac{dt}t
 \qquad(0<s<r<R).
\end{equation}
When $s=0$, the same equality holds with the second average replaced by $u(0)$ if this value is finite.
\subsection{Projective modifications}\label{sec:fields}

By a \emph{proper modification} we mean a proper bimeromorphic holomorphic map.
Let $X$ be a reduced irreducible compact complex space of general type
and let $\widetilde X\to X$ be a resolution \cite[Theorem~13.2(1)]{BM97}.
Since the canonical bundle of the resolution is big, we obtain from a pluricanonical
map $n=\dim X$ algebraically independent meromorphic functions.
Hence $X$ is Moishezon by \cite[Theorem~$5_n$]{Moishezon67}
applied to $\widetilde X$.

Let $p\colon Z'\to Z$ be the blowup of a nonzero coherent ideal
$\mathcal I$ on a reduced irreducible compact complex space $Z$.
Write $\mathcal I\OO_{Z'}=\OO_{Z'}(-E)$, where $E$ is an effective
Cartier divisor. We denote by $s_F$ the canonical section of $\OO(F)$
for any effective Cartier divisor $F$.
On an open set $U\subset Z$ where $\mathcal I=(f_0,\ldots,f_N)$,
$p^{-1}(U)$ is the closure of the graph of $[f_0:\cdots:f_N]$ in
$U\times\PP^N$. Hence any holomorphic map $g\colon S\to Z$ from a
connected Riemann surface admits a unique lift provided that $g(S)$ is not contained
in the center. In fact, we only need to cancel the common factors of
the $f_i\circ g$.

Choose local systems of generators $f_\alpha$ of $\mathcal I$ satisfying
$|f_\alpha|\le1$ and a subordinate partition of unity $\rho_\alpha$.
Put $r^2=\sum_\alpha\rho_\alpha|f_\alpha|^2$
(cf.~\cite[proof of Lemma~2.1]{DP04}).
On the set where $\rho_\alpha>0$, we can write $r^2=\|f_\alpha\|_G^2$ for some smooth
Hermitian metric $G$, since each of the other tuples is locally generated by $f_\alpha$.
Let $t$ be a local defining function of $E$ and write $p^*f_\alpha=tF_\alpha$.
Since $F_\alpha$ is nowhere vanishing, $\|s_E\|^2=r^2\circ p$
defines a smooth metric on $\OO(E)$. Note that on $\ker dp$,
$-c_1(\OO(E))=\ddc\log\|F_\alpha\|_{G\circ p}^2$ is positive.
Indeed, it is the pullback of the Fubini--Study form of $G$ by $[F_\alpha]$
and $d[F_\alpha]$ is injective there. Let $\Omega$ be a Hermitian form on $Z$ locally induced by ambient forms.
Then by compactness, for any sufficiently small $\delta>0$, we have
\begin{equation}\label{pre:exceptional}
                  p^*\Omega-\delta c_1(\OO(E))>0 .
\end{equation}

\begin{lemma}\label[lemma]{lem:meromorphic}
Let $\Phi\colon(Z,\Omega)\dashrightarrow(N,\eta)$ be a meromorphic
map from a compact Hermitian Moishezon space to a compact Hermitian
manifold, and let $I$ be its indeterminacy set. Then there exists a function
$H\colon Z\to[-\infty,\infty)$ bounded from above and smooth outside $I$
such that for any holomorphic map $g\colon S\to Z$ from a connected
Riemann surface satisfying $g(S)\not\subset I$, the map $v=\Phi\circ g$ extends
holomorphically and we have, as currents on $S$,
\begin{equation}\label{eq:merbound}
                    v^*\eta\le Cg^*\Omega+\ddc(H\circ g).
\end{equation}
Here the constant $C>0$ is independent of $g$. In particular, $T_v(r)\le CT_g(r)+O_g(1)$
if $S=\C$, and $\int_S v^*\eta\le C\int_S g^*\Omega$ if $S$ is compact.
\end{lemma}
\begin{proof}
By \cite[Theorem~$3_n$]{Moishezon67} with $n=\dim Z$, we can choose a blowup $p\colon Z'\to Z$ of a coherent ideal whose zero set is $I$
such that $\Phi\circ p$ is holomorphic. By compactness and \eqref{pre:exceptional}, we have
$(\Phi\circ p)^*\eta\le C(p^*\Omega-\delta c_1(\OO(E)))$.
Put $H=C\delta\log r^2$. Let $\widetilde g$ be the lift of $g$. Applying the Poincar\'e--Lelong formula
to $\widetilde g^*s_E$, we obtain \eqref{eq:merbound} with $v=(\Phi\circ p)\circ\widetilde g$.
On $\C$, the desired estimate follows from \eqref{pre:jensen} with initial radius one and the upper bound for $H$.
When $S$ is compact, it follows from Stokes's formula.
\end{proof}

\begin{lemma}\label[lemma]{lem:modelbase}
Any reduced irreducible closed analytic subspace $W$ of a compact
Moishezon space admits a smooth projective modification obtained by
a finite sequence of blowups.
\end{lemma}
\begin{proof}
By \cite[Ch.~I, \S1, Theorem~3]{Moishezon66}, $W$ admits
$n=\dim W$ algebraically independent meromorphic functions.
Now the assertion follows from \cite[Theorem~$5_n$]{Moishezon67}.
\end{proof}
Let $X$ be a compact complex manifold of dimension $n\ge2$ satisfying
\eqref{intro:curv} and assume that $a(X)\ge n-2$. Take algebraically independent
meromorphic functions $f_1,\ldots,f_{n-2}$ on $X$. We resolve the graph of
$[1:f_1:\cdots:f_{n-2}]$ by blowups \cite[Theorem~13.2(1)]{BM97}.
Denote the two projections by $\pi\colon Y\to X$ and $p\colon Y\to\PP^{n-2}$.
By Chow's theorem and the algebraic independence of these functions, $p$ is surjective.
Consider the restriction of $\omega_X+\omega_{\fs}$ to the graph,
where $\omega_{\fs}$ is the Fubini--Study form. Applying
\eqref{pre:exceptional} successively, we obtain a Hermitian form $\Omega$ on $Y$.
Denote by $\delta_E$ the constant used at each blowup. Then, omitting
the pullbacks for simplicity, we have outside the exceptional divisors
\[
 \Omega=\pi^*\omega_X+p^*\omega_{\fs}+\ddc\psi,\qquad
 \psi=\sum_E\delta_E\log\|s_E\|^2\le0 .
\]

Let $Y\xrightarrow{q}S\to\PP^{n-2}$ be the Stein factorization of $p$.
Note that $S$ is normal since $Y$ is smooth. Moreover, it is Moishezon
since it is finite over $\PP^{n-2}$. Over a dense open set, $q$ is a submersion
and hence an open map. Shrinking this open set if necessary, we may assume that
each fiber $F$ is a smooth connected surface meeting the isomorphism
locus of $\pi$ over $X\setminus Z_\varphi$.

Put $j=\pi|_F$ and let $e$ be a local frame of $K_F^{-1}$. Since
$\dim F=2$, we can write $e=v\wedge w$ for any given nonzero tangent
vector $v$ and some $w$. Note that the projection to projective space is
constant on $F$. Hence on the above isomorphism locus, it follows from
\eqref{intro:curv} and \eqref{pre:subbundle} that
\[
 \ddc\big(\log\|(\bigwedge^2dj)e\|_{h_2}^2+
        c_X(\varphi\circ j+\psi|_F)\big)\ge c_X\Omega|_F .
\]
Note that the weights of the induced metric on $K_F$ are locally bounded from above.
After subtracting a sufficiently small multiple of $|z|^2$ in local coordinates,
we can extend the resulting plurisubharmonic functions across the omitted
analytic set. Thus $K_F$ is big by \cite[Proposition~8.2(i)]{Dem20}.
When $n=2$, the same argument applies directly to $X$ with $\psi=0$.

By a result of Koll\'ar \cite[Corollary~20 and Example~12]{Kol22}, $q$ is
bimeromorphic over $S$ to a projective morphism. Hence
$Y$ is Moishezon and so is $X$.
\subsection{Estimates on discs}
In this subsection, we estimate the Taylor coefficients of discs of small area on $D_s$,
$0<s<\infty$. Recall that for a Hermitian metric $g$, the Chern holomorphic
sectional curvature in the direction of a vector $v\ne0$ is given by
$R^g(v,\bar v,v,\bar v)/\|v\|_g^4$.

\par\ifdim\pagegoal<\dimexpr\pagetotal+3\baselineskip\relax\pagebreak[4]\fi
\begin{lemma}\label[lemma]{nc:small-area}
Let $v\colon D_s\to(M,\omega_M)$ be a holomorphic disc in a
Hermitian manifold with Chern holomorphic sectional curvature
at most $\kappa>0$. Then
\[
 2\kappa A_v(s)\le1\quad\Longrightarrow\quad
 s^2\sup_{D_{s/2}}\|v'\|^2\le4A_v(s).
\]
\end{lemma}
\begin{proof}
Replacing $v(z)$ by $v(Rz)$ for $R<s$ and then letting $R\uparrow s$,
we may assume that $s=1$ and that $v$ is holomorphic in a neighbourhood of $\overline\Disc$. Put $u=\|v'\|^2$. Since both $A=A_v(1)$ and $b=\max_{\Disc}(1-|z|^2)^2u(z)$ are invariant
under automorphisms of the disc, we may further assume that $u(0)=b$. On the set where $u>0$, by \eqref{pre:subbundle} we have
$\mathscr L\log u\ge-\kappa u
\ge\kappa b\,\mathscr L\log(1-|z|^2)$. Hence
$u(z)(1-|z|^2)^{-\kappa b}$ is subharmonic. Taking the average over circles
and integrating in polar coordinates, we obtain
\[
 A\ge4\pi b\int_0^1 t(1-t^2)^{\kappa b}\,dt=\frac{2\pi b}{1+\kappa b}.
\]
It follows that $b\le A/(2\pi-\kappa A)\le A$. Now the assertion follows
from the invariance of $b$, since $1-|z|^2\ge3/4$ for any point in $D_{1/2}$.
\end{proof}

Let us see how to estimate the Taylor coefficients by the area. Take finitely many
coordinate charts and fix two compact sets $K'\subset\operatorname{int}K$ in each of them. If $A_v(s)$ is sufficiently small,
by \Cref{nc:small-area} we have
$\int_{[z,w]}\|v'(\zeta)\|\,|d\zeta|\le2|z-w|\sqrt{A_v(s)}/s$
for any $z,w\in D_{s/2}$. In particular, we have $v(D_{s/2})\subset K$ as soon as the image of the smaller disc meets $K'$.
The same argument works on the free locus of a finite quotient chart if the metric is smooth on the cover.
In fact, starting at a point over the smaller compact set, we can lift the image of the line segment up to the first exit.
Since the inverse images of $K'$ and $\partial K$ are a positive distance apart, the above estimate shows that the lift cannot reach the boundary.
By simple connectivity, $v$ admits a lift on $D_{s/2}$. Denote by $[z^i]v$ the coefficient of order $i$ in the Taylor expansion
of $v$ or of its lift in the above coordinates. Take $L$ to be an upper bound for the norm of the differential of the coordinate map.
Combining Cauchy's inequalities with the above estimate for $w=0$,
we get
\begin{equation}\label{pre:taylor}
 |[z^i]v|\le(2/s)^i\sup_{D_{s/2}}|v-v(0)|
            \le (2/s)^i L\sqrt{A_v(s)}\qquad(i\ge1).
\end{equation}
We also recall that if $M$ is compact, then any holomorphic map $\Disc^*=\Disc\setminus\{0\}\to M$
with finite area extends holomorphically across the origin (see \cite[Theorem~3.7]{PW93}).

Now let $f\colon\C\to(M,\Omega)$ be an entire curve. Fix $a>0$. For each point of the plane, let
$\rho(z)$ be the largest $0<s\le1$ satisfying $\int_{D(z,s)}f^*\Omega\le a$.
By considering the inclusions between discs with different centers, we know that $\rho$ is $1$-Lipschitz.
When $M$ is compact, we take $a$ sufficiently small and apply \eqref{pre:taylor} in a fixed finite atlas to obtain $[\zeta^i]f(z+\zeta)=O_i(\rho(z)^{-i})$
for any $i\ge1$.

Let $r\ge1$ and $0<t<1$. If $\rho(z)<t$, then
$\int_{D(z,t)}f^*\Omega>a$. Note that for any $w\in D_{r+1}$, the normalized length of
$D(w,t)\cap\{|z|=r\}$ is bounded from above by $\arcsin(t/r)/\pi\le t/(2r)$.
Hence by Fubini's theorem, with $\log^+t=\log\max(1,t)$, we have
\begin{equation}\label{wt:derivative}
 \av_{|z|=r}\log(1/\rho(z))
 \le\int_0^1\min\left\{1,\frac{tA_f(r+1)}{2ar}\right\}\frac{dt}{t}
 \le 1+\log^+\frac{A_f(r+1)}{2ar}.
\end{equation}

\section{Reparametrization and the Kobayashi pseudodistance}\label{nc:sec}

In this section, the domain of a disc is $\Disc$ unless otherwise stated.
In order that the center of the limiting curve in Brody's reparametrization
lie outside a closed analytic set $B$, we use a continuous function $\Xi$ vanishing over $B$ to normalize the derivatives.
For smooth minimal surfaces of general type, McQuillan
\cite[Definition~2.1.2 and Corollary~2.2.4]{McQ12} considered the convergence
of discs, possibly with rational bubbles, when their centers stay away
from a proper algebraic set containing all nonconstant entire curves.

\begin{theorem}\label[theorem]{nc:relative}
Let $(X,\omega_X)$ be a compact Hermitian manifold of dimension
at least two and let $B\subset X$ be a closed analytic subset of dimension
at most one, possibly empty. In case $B\ne\varnothing$, assume that
\eqref{intro:curv} holds with $Z_\varphi\subseteq B$.

\textup{(i)} There exist a compact set $K\subset X\setminus B$,
constants $c,C>0$ and a continuous function
$0\le\Xi\le\|\cdot\|_{\omega_X}$ on $T^{1,0}X$ satisfying
$\Xi(tv)=|t|\Xi(v)$ for any $t\in\C$. This function vanishes over $B$ and
for any compact subset $L\subset X\setminus B$, there exists a constant $c_L>0$ such that
$\Xi(v)\ge c_L\|v\|_{\omega_X}$ over $L$.
For any nonconstant holomorphic disc $f\colon D_R\to X$ satisfying
$f(D_R)\not\subset B$, we have, as currents on $D_R$,
\begin{equation}\label{nc:speed}
 \ddc\log\Xi(f')^2\ge c f^*\omega_X-
               C\mathbf1_{f^{-1}K}\Xi(f')^2\,dA .
\end{equation}

\textup{(ii)} Let $f_j\colon\Disc\to X$ be a sequence of holomorphic discs
with centers in a fixed compact subset of $X\setminus B$
such that $\|f_j'(0)\|\to\infty$. Then after affine reparametrization, a
subsequence converges locally uniformly outside a discrete set to
an entire curve $g$ satisfying $g(0)\in K$ and
\begin{equation}\label{pl:normal}
 \Xi(g'(z))\le\Xi(g'(0))=1,\qquad
 A_g(r)\le\frac{\pi\mathrm e C}{c}r^2,\qquad
 T_g(r)\le\frac{C}{2c}T_g(r,\mathbf1_K\omega_X).
\end{equation}

\textup{(iii)} If the image of every nonconstant entire curve in $X$ is contained in
$B$, then the derivatives at the origin of discs centered in any fixed compact
subset of $X\setminus B$ are uniformly bounded. In particular,
$B$ is an exceptional set for $d_X$.
\end{theorem}

\begin{proof}[Proof of \Cref{nc:relative}\textup{(ii), (iii)} assuming \textup{(i)}]
For sufficiently large $j$, take $z_j$ at which $(1/2-|z|)\Xi(f_j'(z))$ attains its maximum on $\overline D_{1/2}$
and put $s_j=\Xi(f_j'(z_j))$. By \textup{(i)}, we have
$M_j=(1/2-|z_j|)s_j\ge\Xi(f_j'(0))/2\to\infty$.
Set $g_j(z)=f_j(z_j+z/s_j)$. Then for any $0<R<M_j$, we have
\[
 \Xi(g_j'(0))=1,\qquad \sup_{D_R}\Xi(g_j')\le m_j:=(1-R/M_j)^{-1}.
\]
Applying \eqref{pre:jensen} to $\log\Xi(g_j')^2$ with $s=0$ and using
\eqref{pre:area}, \eqref{nc:speed} and the inequality $2\Xi(g_j')^2dA\le g_j^*\omega_X$,
we obtain
\begin{equation}\label{nc:jensen}
 \frac c2 A_{g_j}(R/\sqrt{\mathrm e})\le cT_{g_j}(R)
 \le\log m_j+\frac C2
       \min\{\pi R^2m_j^2,T_{g_j}(R,\mathbf1_K\omega_X)\}.
\end{equation}
Taking $R=\sqrt{\mathrm e}\,r$, we obtain
$\limsup_j A_{g_j}(r)\le(\pi\mathrm e C/c)r^2$.
By \cite[\S1]{Duv08}, using a diagonal argument, we can find a subsequence converging locally uniformly
outside a discrete set to a holomorphic map $g\colon\C\to X$. Now take $r$ sufficiently small. By \Cref{nc:small-area}, we know that
$g_j'$ are uniformly bounded near the origin. So we have locally uniform convergence also near the origin.
Note that $m_j\to1$ for any fixed $R$. By continuity, we get $\Xi(g')\le\Xi(g'(0))=1$ and $g(0)\notin B$.
Applying \eqref{nc:jensen} to $g$ with $1$ in place of $m_j$, we get
\eqref{pl:normal}. Since $T_g(r)>0$, we know that each disc $D_r$ contains a point of $g^{-1}K$.
Letting the radius tend to zero, we have $g(0)\in K$.

The estimate of the derivatives in \textup{(iii)} now follows from the fact that $K\cap B=\varnothing$.
As we will deal with singular surfaces later, we consider the following more general situation. Let $p\colon X\to Y$
be the identity or a composition of blowups of a reduced irreducible compact complex space $Y$.
Take a closed analytic subset $E\subsetneq Y$ containing $p(B)$ and the images
of the centers of the blowups. Fix any two points $x\in Y\setminus E$ and $y\in Y\setminus\{x\}$.
By means of a local embedding, we can find a smooth cutoff function $\chi$ with support disjoint from $E$
such that $\chi(x)=1$ and $\chi(y)=0$.
By \Cref{sec:fields}, we know that a holomorphic disc $f\colon\Disc\to Y$ can be lifted to
$X$ if its image meets $Y\setminus E$. In the other case, we have $\chi\circ f=0$. Composing with automorphisms of the disc and applying the derivative estimate
on $\supp(\chi\circ p)\Subset X\setminus B$, we get
$(1-|z|^2)\|d(\chi\circ f)_z\|\le C_\chi$.
Integrating along chains of discs and taking the infimum, we have
$1\le C_\chi d_Y(x,y)$. Taking $p=\mathrm{id}_X$ and $E=B$, we obtain \textup{(iii)}.
\end{proof}

\par\ifdim\pagegoal<\dimexpr\pagetotal+5\baselineskip\relax\newpage\fi
\subsection{Proofs of the main results}\label{new:results}

We first consider the bigness of $K_X$ in the K\"ahler case.

\begin{proposition}\label[proposition]{pre:kahler}
Let $X$ be a compact K\"ahler manifold of dimension $n\ge2$ satisfying
\eqref{intro:curv}. Suppose that $K_X$ is nef, or that $\dim Z_\varphi\le1$, or that $X$ contains
no rational curves. Then $K_X$ is big.
\end{proposition}
\begin{proof}
The case $n=2$ follows from \Cref{sec:fields}. We may therefore assume that
$n\ge3$. We first show that $K_X$ is nef if $\dim Z_\varphi\le1$
or if $X$ contains no rational curves. Suppose that $\dim Z_\varphi\le1$.
For any rational curve $C\subset X$, take $B=Z_\varphi\cup C$ in
\Cref{nc:relative}\textup{(i)}. We claim that the image of any nonconstant holomorphic map
$f\colon\PP^1\to X\setminus K$ is contained in $B$. Otherwise,
by \eqref{nc:speed}, $\log\Xi(f')^2$ would be subharmonic on $\C$,
which is impossible since $\Xi(f')\le\|f'\|=O(|z|^{-2})$ at infinity.
Choose a neighbourhood $U_C$ of the curve which is a finite union of
elements of a fixed countable base and satisfies $C\subset U_C\subset X\setminus K$.
We may further assume that this neighbourhood omits a point of each irreducible
component of $B$ different from $C$. Thus $C$ is the only rational curve
contained in $U_C$. Since there are only countably many choices for $U_C$,
we see that in either case $X$ contains at most countably many rational curves.

Hence $X$ is not uniruled. By a theorem of Ou, $K_X$ is pseudoeffective \cite[Theorem~1.1]{Ou25}.
If $K_X$ were not nef, then by a result of Cao and H\"oring \cite[Theorem~1.3]{CH20},
there would exist a rational curve $C$ such that $K_X\cdot C<0$. Note that their assumption in
lower dimensions follows from the same theorem of Ou.
Let $f\colon\PP^1\to X$ be the composition of the normalization of $C$ with the inclusion.
Any $g$ sufficiently close to $f$ has image $C$ by the choice of $U_C$ and differs from $f$ by an automorphism since $\deg g^*K_X=\deg f^*K_X<0$.
The normal bundle of the graph of $f$ is $E=f^*T^{1,0}X$. By projection onto
$\PP^1$, we see that its small deformations are also graphs. Hence by
\cite[Corollary~7.10 and Remarks~7.11(1)]{BF03} and the Riemann--Roch theorem, we have
\[
 3=\dim_f\operatorname{Hol}(\PP^1,X)\ge h^0(E)-h^1(E)=n-K_X\cdot C>3 .
\]

Fix a K\"ahler form $\omega\le\omega_X$. For any $0<t\le1$, the class
$2\pi c_1(K_X)+t[\omega]$ contains a K\"ahler form
$\chi_t=-\operatorname{Ric}(\omega)+t\omega+2\pi\ddc h_t$.
Applying \cite[\S6, Lemma~2]{Yau78} with background metric $\chi_t$, $k=1$
and $F=h_t+\log(\omega^n/\chi_t^n)$, we obtain a metric
$g=\chi_t+2\pi\ddc v_t$ such that $g^n=e^{v_t+h_t}\omega^n$. Hence
\[
 \operatorname{Ric}(g):=-2\pi\ddc\log\det g=-g+t\omega .
\]
We identify a real $(1,1)$-form $\alpha$ with the Hermitian form
$\alpha[v]$ as in \Cref{pre:sec}. We use $g$ also for the associated K\"ahler form. Set $H=e^{c_X\varphi}h_2$. With respect to a $g$-unitary frame, we put
\[
 H_{jk,pl}=H(e_j\wedge e_k,e_p\wedge e_l),\qquad
 B_{j\bar p}=\sum_k H_{jk,pk},\qquad u=\tr_g B .
\]
In order to obtain a lower bound for the volume of $g$, we first prove that
\begin{equation}\label{pre:trace}
             \int_X u\,\tr_g\omega\,g^n\le3\int_X u\,g^n .
\end{equation}

Take holomorphic normal coordinates for $g$ at a point outside
$Z_\varphi$. By the formula for the Hessian of the squared norm and
\eqref{intro:curv}, for any constant vector fields $v,w$ we have
\[
 \partial_{\bar v}\partial_v H(v\wedge w,v\wedge w)
 \ge\omega[v]H(v\wedge w,v\wedge w).
\]
We sum over $w=e_k$ and take the average over the unit sphere in $v$. Recall that
$n(n+1)\av_{|v|_g=1}v_i v_j\bar v_p\bar v_l
=\delta_{ip}\delta_{jl}+\delta_{il}\delta_{jp}$.
Denote by $\nabla$ the Chern connection of $g$. Then we obtain
\[
 u\tr_g\omega+\langle\omega,B\rangle_g
 \le\sum_{i,j,k}(\partial_{\bar i}\partial_i H_{jk,jk}
 +\partial_{\bar j}\partial_i H_{jk,ik})
 =\sum_{i,j}\big(\nabla_{\bar i}\nabla_i B_{j\bar j}
 +\nabla_{\bar j}\nabla_i B_{j\bar i}\big)
 -3\langle\operatorname{Ric}(g),B\rangle_g .
 \]
Let us explain the last equality. Differentiating the connection coefficients, we get
two Ricci terms in the first sum, while in the second sum we get only one.
In fact, we have $\sum_{i,j,k,p}R^g_{i\bar j k\bar p}H_{jp,ik}=0$ by the symmetry of the curvature tensor
in $i,k$ and the skew-symmetry of $H_{jp,ik}$
in $i,k$. For similar computations on $T^{1,0}X$, see
\cite[Lemma~7.2]{QTChern} and \cite[Proposition~3.3]{Wan26}.

We now apply the construction for the ideal sheaf of $Z_\varphi$. Let $r^2$ be the function defined in \Cref{sec:fields}.
Then we know that $\ddc\log r^2\ge-Cg$ outside $Z_\varphi$ by \eqref{pre:exceptional}.
Consider the $C^2$ cutoff functions $\chi_m=\max\{1+m^{-1}\log r^2,0\}^3$. They vanish in a neighbourhood
of $Z_\varphi$ and converge to one at each point of its complement. By Stokes's
theorem, the semipositive form $\ddc\chi_m+3Cg/m$ has mass $O(1/m)$.
Multiplying the above inequality by $\chi_m$ and integrating by parts twice,
we obtain from each divergence term a contraction of $B$ with $\ddc\chi_m$. Since
$B$ is bounded for each fixed metric, both integrals are $O(1/m)$.
Letting $m\to\infty$ and using the fact that $\operatorname{Ric}(g)\ge-g$ and
$B\ge0$, we obtain \eqref{pre:trace}.

Since $\int_X u\,g^n>0$, it follows from \eqref{pre:trace} that
$\tr_g\omega\le3$ at some point $x_t\in X$. Put $F_t=g^n/\omega^n$. Then
$2\pi\ddc\log F_t=\operatorname{Ric}(\omega)+g-t\omega\ge-C\omega$.
By the arithmetic-geometric mean inequality and the submean inequality
for the plurisubharmonic functions $e^{C'|z|^2}F_t$ on coordinate balls of uniform radius, we obtain
\[
 (n/3)^n\le F_t(x_t)\le C\int_Xg^n .
\]
Letting $t\downarrow0$, we get $c_1(K_X)^n>0$. Hence $K_X$ is big by
\cite[Theorem~2.12]{DP04} and \cite[Proposition~8.2(i)]{Dem20}.
\end{proof}
\begin{proof}[Proofs of \Cref{intro:principal}, \Cref{intro:surface} and \Cref{intro:lang}]
By \Cref{pre:kahler,sec:fields}, $X$ is Moishezon in both theorems.
In \Cref{intro:principal}, the rational and elliptic curves contained in $Z_\varphi$
are irreducible components. Hence $\mathscr C(X)$ is a finite union of curves by
\Cref{gt:finite}. Combining \Cref{intro:obstruction}\textup{(i)} with the first inclusion in \eqref{intro:chain}, we obtain
$\bigcup_f f(\C)=\mathscr C(X)$.
Now the assertion follows from \Cref{nc:relative}\textup{(iii)} with $B=Z_\varphi\cup\mathscr C(X)$.

Suppose that the surface $S$ in \Cref{intro:surface} is of general type. We can take a smooth projective
modification $\mu\colon M\to S$ obtained by blowups (see \Cref{sec:fields,lem:modelbase}).
Let $H$ be a smooth very ample divisor on $M$. Since $K_M$ is big and $\dim H^0(H,(kK_M)|_H)=O(k)$, by considering the restriction map we obtain $D\in|kK_M-H|$ for some $k\ge1$.
Choose smooth metrics on $K_M,H$ such that $c_1(H)>0$ and $\|s_D\|\le1$ with respect to the induced metric. Set
\[
 \varphi=\frac{2\pi}{k}\log\|s_D\|^2,\qquad
 Z_\varphi=\supp D,\qquad \omega_M=\frac{2\pi}{k}c_1(H).
\]
Then $2\pi c_1(K_M)+\ddc\varphi=\omega_M$ outside
$Z_\varphi$. Hence \eqref{intro:curv} holds for $\bigwedge^2 T^{1,0}M=K_M^{-1}$.
By \Cref{intro:principal} and the proof of \Cref{nc:relative}\textup{(iii)}
with $p=\mu$ and $B=Z_\varphi\cup\mathscr C(M)$, we see that \eqref{intro:sep}
holds for the union $E$ of $\mu(B)$ and the images of the centers.
By properness, $E$ is a closed analytic subset of dimension at most one.
If every irreducible curve in $S$ is of general type, then $E$ is hyperbolic
by normalization and \eqref{intro:curve}. Hence $S$ is hyperbolic by \eqref{intro:chain}.
Conversely, if $S$ is projective and hyperbolic, then $S$ and all its
irreducible curves are of general type by \cite[Corollary~1.4]{QTHyp26}.
This completes the proof of \Cref{intro:surface}.

We now prove \Cref{intro:lang}. Each curve component of $Z_\varphi$ is
hyperbolic by normalization. The hyperbolicity of the surface components
follows from the proof of \Cref{intro:surface}. Note that the image of any entire curve in $Z_\varphi$ is contained in a single
component since $\C$ is irreducible. Now we can apply \Cref{intro:obstruction}\textup{(ii)}. If a smooth
projective surface $S$ of general type contains no rational or elliptic
curves, we can take $M=S$ in the above construction and apply
\Cref{intro:lang} directly.
\end{proof}
\begin{proof}[Proof of \Cref{intro:bounded}]
By a theorem of Demailly \cite[Theorem~3.1]{Dem20}, \textup{(i)} implies \textup{(ii)}.
It follows from the degree estimate in \eqref{intro:degree} that \textup{(iv)}
holds for each fixed $C$.
To see that \textup{(iv)} implies \textup{(iii)} (cf.~\cite[Theorem~9.3]{JK20}),
fix a normal irreducible projective variety $Y$ and choose finitely many
irreducible curves whose classes span the real vector space of $1$-cycles on $Y$ modulo
numerical equivalence. Applying \textup{(iv)} to their normalizations,
we see that the intersection numbers of $f^*H$ with these curves are bounded
as $f\colon Y\to X$ varies. Hence $f^*H$ has only finitely many numerical classes.
By Riemann--Roch for projective schemes, the graphs of $f$ have only finitely many
Hilbert polynomials with respect to $L\boxtimes H$ for a fixed ample line bundle $L$ on $Y$. Thus $\underline{\Hom}_{\C}(Y,X)$
is of finite type, since the graphs form an open subscheme of the Hilbert scheme.
By \cite[Remark~4.3 and Lemma~4.6]{JK20}, \textup{(iii)} implies \textup{(v)}.

Let $f\colon A\to X$ be a morphism from an abelian variety
and fix a point $a\in A$.
Consider the maps $f_m(x)=f(a+m(x-a))$, $m\ge1$, all of which send $a$ to $f(a)$
(cf.~\cite[proof of Proposition~4.4]{JK20}). Since $(df_m)_a=m\,df_a$,
it follows from \textup{(v)} that $df_a=0$. Hence $f$ is constant and we obtain \textup{(vi)}.

Assume that \textup{(vi)} holds. Then any irreducible curve or surface $Y\subseteq X$
is of general type by \cite[Theorem~3.1]{HMZ}.
Indeed, in cases~\textup{(2)} and~\textup{(3)} one has $\dim Y\ge3$.
Hence by \Cref{intro:lang}, we obtain \textup{(i)} from either \textup{(vi)}
or \textup{(vii)}. On the other hand, \textup{(i)} implies \textup{(vii)} by
\cite[Corollary~1.4]{QTHyp26}. Under \textup{(vii)}, $X$ is of general
type and contains no rational curves. Hence $K_X$ is ample by
\cite[Lemma~2.1]{DT19}. Conversely, any ample line bundle is big.
When $\dim Z_\varphi\le1$, the last assertion follows from
\Cref{intro:principal} and Brody's theorem.
\end{proof}

Finally, let $g$ be a K\"ahler metric of nonpositive sectional curvature
on a compact manifold $X$ of general type. By the Bianchi identity, the bisectional
curvature is nonpositive (cf.~\cite[(2.6), (3.5)]{DongYu26}).
By a result of Zheng \cite[pp.~225, 231]{Zhe02}, $K_X$ is ample, $X$ contains no rational
or elliptic curves, and $H(v):=R^g(v,\bar v,v,\bar v)=0$ implies
$\operatorname{Ric}(g)[v]=0$.
Take a positive metric $h$ on $K_X$. Then there exists a smooth real function
$\phi$ such that $2\pi c_1(K_X,h)=\ddc\phi-\operatorname{Ric}(g)$.
Since $H\le0$ and $\ddc\phi[v]>0$ on $\{H=0\}$ in the unit tangent
bundle, by compactness, for any sufficiently small $\lambda>0$ there exists
a constant $\mu>0$ such that for any $g$-orthonormal vectors $v,w$, we have
\[
 H(v)+R^g(v,\bar v,w,\bar w)\le H(v)\le \lambda\ddc\phi[v]-\mu .
\]
Hence, for $\dim X\ge2$, the geometric assumptions in \Cref{intro:lang}
are satisfied by taking $h_2=\bigwedge^2g$, $\varphi=\lambda\phi$,
$\omega_X=\mu\omega_g$ and $Z_\varphi=\varnothing$, where $\omega_g$
denotes the K\"ahler form of $g$.
\subsection{The logarithmic differential}

It remains to give the construction of $\Xi$ in \Cref{nc:relative}\textup{(i)} when
$B\ne\varnothing$. We begin by blowing up all the isolated points and all the singular
points of $B_{\rm red}$. In what follows, $C$ denotes the strict transform of the curve
part and $P=\sum P_i$ denotes the reduced exceptional divisor. As long as some $P_i\cap P_j$
meets $C$, we blow up such a double locus. If there is no such double locus, we blow up
a singular point of $C$ or a point at which it is tangent to $P$, provided such a point
exists. In this way, $P$ always has simple normal crossings and no triple points.

We show that after finitely many steps there is no need to blow up any more. In fact, for any
of the subsequent blowups $b$, we know that $P'\le b^*P$. Hence the divisor we get on the
normalization of $C$ has degree no greater than before. If we blow up a double locus, the
degree is strictly smaller, since $b^*P-P'$ meets the strict transform. On the other hand, if
we consider the direct images of $\OO_C$ under the successive finite modifications of $C$, we
get an increasing sequence of subsheaves of finite colength in the normalization sheaf. Each
time we blow up a singular point, we get a strict inclusion, as the maximal ideal of this
point becomes invertible. There remains the case of a smooth point of tangency. In this case,
after blowing up we have a double locus meeting $C$, so that the next blowup decreases the
degree. This proves the assertion. Let $\pi\colon Z\to X$ be the modification so obtained.

We now have a smooth curve $C$ intersecting $P$ transversally and not meeting any of
the double loci. For each component $D_i$ of $D=(\pi^{-1}B)_{\rm red}=P\cup C$, we
can take $y_i=0$ as its local defining equations, where $y_i=(y_{i,l})_l$ are mutually
disjoint sets of coordinates. Put $e_i=\sum_l y_{i,l}\partial_{y_{i,l}}$. We only
need to replace $\partial_{y_i}$ by $e_i$ in the coordinate frame for each
$D_i\subset P$ to get a local frame of the logarithmic tangent bundle $L$ along $P$.

Let $p\in P$. We choose coordinates in which the first blowup is given by
$(x,u)\mapsto(x,xu)$ over $\pi(p)$. Write $\lambda=dx/x$, without distinguishing
this form from its pullbacks. Observe that $\lambda(e_i)$ is a unit for each component $D_i$ of $P$ through $p$.
Indeed, $x$ vanishes to positive order along every $D_i\subset P$ containing
$p$. For $A=d\pi\colon L\to\pi^*T^{1,0}X$, we shall find a holomorphic
function $h$ in this neighbourhood, nowhere zero off $P$, such that
\begin{equation}\label{nc:logjac}
 h\lambda\wedge L^*\subseteq \im\big(\bigwedge\nolimits^2 A\big)^*
       \subseteq h\bigwedge\nolimits^2 L^* .
\end{equation}
For the first blowup, we can take $h=x^2$, since $dx,d(xu)$ generate
$xL^*$. If we blow up a double locus $s=t=0$, the logarithmic coframe
is preserved in view of $d\log(t/s)=d\log t-d\log s$. At any other
center, we take coordinates $(s,y)$ such that $x=s^m$. In a chart
$(s,y)=r(q,w)$ with one of the entries of $(q,w)$ equal to one,
$\lambda=m(dr/r+dq/q)$ and $dy/r=dw+w\,dr/r$ form a logarithmic coframe.
It follows that the pullbacks of the logarithmic forms before the blowup
generate $\OO\lambda+rL^*$. Taking their exterior products with $\lambda$,
we obtain $r\lambda\wedge L^*$. Moreover, all pairwise exterior
products are divisible by $r$. Hence we may take $rh$ in place of $h$.

Applying the construction in \Cref{sec:fields} to $\pi$ and
$\omega_X$, we obtain a Hermitian form $\Omega$ on $Z$ and a
smooth function $\psi_\pi\le0$ on $Z\setminus P$ such that
\begin{equation}\label{nc:omega}
 \Omega=\pi^*\omega_X+\ddc\psi_\pi\quad\text{on }Z\setminus P .
\end{equation}

\par\ifdim\pagegoal<\dimexpr\pagetotal+4\baselineskip\relax\newpage\fi
\subsection{The curvature estimate}
\begin{proof}[Proof of \Cref{nc:relative}\textup{(i)}]
If $B=\varnothing$, it follows from \eqref{pre:subbundle} that
\eqref{nc:speed} holds for the usual norm with $K=X$, $c=1$, $C=2+\kappa/\pi$ and $\kappa$
as in \Cref{nc:small-area}. In the remaining case, let $v\colon D_R\to Z$
denote the lift of $f$ given by \Cref{sec:fields}. Put $c=c_X/4=1/(8\pi)$.

\proofstep{1}{A speed vanishing over $B$}
We cover $Z$ by finitely many adapted charts $U_\alpha$, each relatively compact
in a larger chart meeting the same components of $D$. Take smooth cut-off functions
$0\le\chi_\alpha\le1$ supported in $U_\alpha$ such that $\max_\alpha\chi_\alpha=1$.
For simplicity, we omit the index $\alpha$ when working in a fixed chart.
Let $E_j$ denote the vector fields $y_{i,l}\partial_{y_{i,k}}$ and the
coordinate vector fields in the remaining variables. Set $y_i=1$ and
$e_i=0$ in charts disjoint from $D_i$. In applying the construction in \Cref{sec:fields}
to the ideal of $D_i$, we choose each function in the partition of unity to be
positive on the corresponding smaller chart. Then $r_i^2$ is locally the square
of a smooth Hermitian norm of $y_i$, and we have $C^{-1}|y_i|\le r_i\le C|y_i|$.

Outside $B$, we have $v=\pi^{-1}\circ f$. Put $\xi=v'$,
$Y(e)=d\pi(e)\wedge f'$ and $N^2=\sum_j\|Y(E_j)\|_{h_2}^2$.
For any $0<a\le1/2$ and $k>0$, set
\begin{equation}\label{nc:defXi}
 S=e^{k\chi}N^2+\sum_i r_i^{-2a}\|Y(e_i)\|_{h_2}^2,\qquad
 W=\prod_i e^{r_i^a}r_i^{2a},\qquad
\Xi_\alpha(f')^2=e^{c_X\varphi\circ f+2c\psi_\pi\circ v}WS .
\end{equation}
Define $\Xi(f')=\max_{\alpha:\,v(z)\in U_\alpha}\Xi_\alpha(f')$.
On the intersection of two charts, we have $N_\alpha\le CN_\beta$,
since the $E_j$ generate the vector fields tangent to all
the $D_i$. Applying $e_i^\alpha$ to the identity
$y_h^\beta=A_hy_h^\alpha$, we obtain
$e_i^\beta-e_i^\alpha\in(y_i^\alpha)\langle E_j^\alpha\rangle$.
Note that $e_i$ is a sum of the $E_j$. Hence, in passing from one chart to the other, the term
$r_i^{-2a}\|Y(e_i)\|^2$ changes by at most $Cr_i^{1-2a}N_\beta^2\le CN_\beta^2$. In particular,
when $\chi_\alpha=0$ and $\chi_\beta=1$, we have $S_\alpha\le S_\beta+(C-e^k)N_\beta^2$. If
we take $k=\log(1+C)$, we need not use a chart in taking the maximum near the boundary of
that chart. As $\dim X\ge2$, we know that $N>0$ for $f'\ne0$. Moreover, by $\|Y(e_i)\|\le Cr_i\|f'\|$,
we get a continuous extension of $\Xi$ by putting it equal to zero over $B$.

\proofstep{2}{The Levi form near $D$}
In order to estimate the Levi form, we may assume that we are at a point outside
$D$ where $f'\ne0$, and that $\|\xi\|_\Omega=1$. We shall apply \eqref{pre:subbundle}
to the line generated by $((Y(E_j))_j,(Y(e_i))_i)$. To do this, we multiply
the squared norms in the first group by $e^{k\chi}W$ and those in the second
group by $r_i^{-2a}W$, respectively. Note that each entry belongs to $V_z$.
Thus, as in the proof of \eqref{pl:direct}, we get the same curvature and
potential terms for all the entries. These terms together give
$4cf^*\omega_X+2c\ddc(\psi_\pi\circ v)=2c(f^*\omega_X+v^*\Omega)$, where we
have used \eqref{nc:omega} in the last equality. For the term containing
$\ddc\chi$, we get the coefficient $ke^{k\chi}N^2/S$. Note also that the exponent
of each $r_i$ is either $0$ or $2a$. Let $y_i'=(y_i\circ v)'$. By the formula
for the Hessian of the square of a Hermitian norm, we have $\ddc\log r_i^2\ge-C\Omega$
and $\ddc r_i^2[\xi]\ge C^{-1}|y_i'|^2-Cr_i^2$, which give
$\ddc r_i^a\ge(a^2/4)r_i^{a-2}\ddc r_i^2-Ca\Omega$. Set $J=\sum_i r_i^{a-2}|y_i'|^2$.
Combining the above estimates, we get, for some uniform constant $M\ge1$,
\begin{equation}\label{nc:levi}
 \ddc\log\Xi_\alpha(f')^2[\partial_z]\ge
 2c(\|f'\|^2+1)-Ma+\frac{a^2}M J-M\frac{N^2}S .
\end{equation}

Let $a=c/M$. We claim that the right-hand side of \eqref{nc:levi} cannot be less than or
equal to $2c\|f'\|^2$ along a sequence converging to a point $p\in D$. In fact, if this were
the case, we would have $J=O(1)$ and $S=O(N^2)$. By the definition of the first of these
quantities, for any $D_i$ containing $p$, we have $|y_i'|=O(r_i^{1-a/2})$. We first assume
that $p\in P$. In this case, we take a component $D_i\subset P$ containing $p$ and write
$\xi=(y_i'/y_i,b)$ in the logarithmic frame. By \eqref{nc:logjac} and \eqref{nc:defXi}, we get
\[
 |h||b|\le C\|Y(e_i)\|\le Cr_i^a N
          \le Cr_i^a |h|(|b|+r_i^{-a/2}).
\]
To see the first inequality, we only need to note that for any dual form $\beta$ with $\beta(e_i)=0$,
we have $(h\lambda\wedge\beta)(e_i,\xi)=h\lambda(e_i)\beta(\xi)$ and that $\lambda(e_i)$ is a
unit. We now consider the case $p\notin P$. Let $D_i$ be the only component containing $p$. In
view of local invertibility, by considering the mixed components $y_i b$ of $e_i\wedge\xi$,
we get the same inequalities for $\xi=(y_i',b)$ with $r_i$ in place of $|h|$. Thus in either
case we have $|b|=O(r_i^{a/2})$ and $y_i'\to0$, contradicting the assumption that $\|\xi\|_\Omega=1$.
Hence $\ddc\log\Xi_\alpha(f')^2\ge2cf^*\omega_X$ holds in a neighbourhood of $D$.

Multiplying $\Xi$ by a constant, we may assume that its maximum on the unit tangent
bundle is one. By properness, we know that the above inequality holds in a
neighbourhood of $B$. On the remaining compact set $K$, we have $v^*\Omega\le C\Xi(f')^2dA$
by local invertibility. Now by \eqref{nc:levi}, we see that \eqref{nc:speed}
holds for each $\log\Xi_\alpha(f')^2$ with $\Xi$ on the right-hand side, since
$N^2\le S$. On the parameter disc the right-hand side is locally bounded. We
subtract a continuous local potential of this right-hand side from each of the
functions and take the maximum. The subharmonic function so obtained extends by
$-\infty$ at the isolated points where the disc meets $B$ or $f'$ vanishes.
\end{proof}

\section{Jet differentials and foliations by curves}\label{jets:sec}

In order to prove \Cref{intro:obstruction}, we first construct a
foliation by curves on a modification of the Zariski closure of a
direction lift. For the case of surfaces, we refer to McQuillan
\cite[pp.~141--142]{McQ98} and Brunella \cite[Proposition~5.1]{Brn07}.

\subsection{The successive direction lifts}\label{pl:sec}

Suppose to the contrary that \Cref{intro:obstruction} fails. In case \textup{(i)},
we put $B=Z_\varphi\cup\mathscr C(X)$, and in case \textup{(ii)}, we put $B=\varnothing$.
Any nonconstant entire curve with one-dimensional closure is contained in
$\mathscr C(X)$, as is seen by passing to the normalization and applying \eqref{intro:curve}.
Hence there exists a nonconstant entire curve meeting $X\setminus B$, in view
of $\dim Z_\varphi\le1$ in \textup{(i)} and Brody's theorem in \textup{(ii)}.
We choose such a curve so that the dimension of its analytic Zariski
closure $W$ is as small as possible. Then $\dim W\ge2$ and
$W\not\subset Z_\varphi$. Our choice also shows that whenever a nonconstant
entire curve in $W$ meets $X\setminus B$, it must be Zariski dense in $W$.

Let $\iota\colon X_0\to W$ be a smooth projective modification given by \Cref{lem:modelbase}.
We shall use the Demailly--Semple tower (see \cite[(5.6)--(5.7), (6.2)--(6.7)]{Dem20}).
More precisely, we put $\mathcal D_0:=T^{1,0}X_0$ and define inductively, for any $i\ge0$,
\[
 \pi_{i+1}\colon X_{i+1}=\PP(\mathcal D_i)\to X_i,\qquad
 \lambda_i=\OO_{X_{i+1}}(-1),\qquad
 \mathcal D_{i+1}:=(d\pi_{i+1})^{-1}(\lambda_i).
\]
Here $\lambda_i$ is the tautological line in $\pi_{i+1}^*\mathcal D_i$. Note that each $X_i$
is projective and that $\mathcal D_i$ is algebraic of rank $\dim W$. For any nonconstant
holomorphic curve $f$ in $X_0$, we can lift it successively by putting $f_{[0]}=f$ and
$f_{[i+1]}=(f_{[i]},[f_{[i]}'])$. Here we cancel the common factors of the components of the
derivative at the critical points. Conversely, let us consider a germ tangent to $\mathcal D_i$
whose projection to $X_0$ is nonconstant. Since outside the critical points the derivative
determines the line at each step, we know that the germ is just the $i$-th lift of its projection.

Let $b$ be a nonconstant entire curve in $W$ meeting $X\setminus B$. Denote
by $b_0$ its lift to $X_0$ and by $Z_i(b)$ the Zariski closure of
$b_{0,[i]}:=(b_0)_{[i]}$. Then $Z_0(b)=X_0$. Put $r(b):=\min\{i\ge1:\dim Z_i(b)<\dim W+i\}$,
where we adopt the convention $\min\varnothing=\infty$.
If $\dim W=2$ and $i=r(b)$ is finite, then this is the first
level at which $Z_i(b)\ne X_i$. In this case, $Z_i(b)\to X_{i-1}$
is generically finite (see \cite[pp.~26--27]{Den16} and
\cite[pp.~1--2 and~7]{GHX26a}), and the induced directed
structure is of rank one by \cite[Observation~7.29]{Dem20}.
For the proof of \Cref{pl:terminal}\textup{(ii)}, we choose $b$ such that $r(b)$
is minimal. By a translation, we may assume that $b(0)\notin B$ and $b'(0)\ne0$.
Applying \Cref{nc:relative}\textup{(ii)} to $b(jz)$, $j\ge1$, we obtain an entire
curve $a$ satisfying \eqref{pl:normal} with $a(0)\in K\subset X\setminus B$.
In particular, $a$ is Zariski dense in $W$. Outside a discrete set, we have
$a'\ne0$ and $\iota$ is an isomorphism in a neighbourhood of $a(z)$. Thus the
locally uniform convergence implies the convergence of all the lifts there. It
follows that $Z_i:=Z_i(a)\subseteq Z_i(b)$ and, by minimality, $r(a)=r(b)$.

Note that each $Z_i$ is irreducible. By \Cref{lem:modelbase}, it admits a
smooth projective modification, which is algebraic by \cite[Proposition~15]{Serre56}.
For any $i\ge1$, the projection $\pi_i\colon Z_i\to Z_{i-1}$ is surjective
by properness. Denote by $U_i\subset (Z_i)_{\rm reg}$ the open set where
$\pi_i$ is a submersion with values in $(Z_{i-1})_{\rm reg}$. Put
$q_i=\dim Z_i-\dim Z_{i-1}$ and $S_i=T^{1,0}U_i\cap\mathcal D_i|_{U_i}$
(cf.~\cite[(7.27)--(7.28)]{Dem20}).
Since $a_{0,[i]}$ is Zariski dense, the line $\lambda_{i-1}$ is tangent to
$Z_{i-1}$ over $U_i$. Consequently, $d\pi_i(S_i)=\lambda_{i-1}$, and the
kernel is the relative tangent bundle. Moreover, since $a_{0,[i]}'\in S_i$
over $U_i$, we have $Z_{i+1}\cap\pi_{i+1}^{-1}(U_i)\subset\PP(S_i)$. Hence
\begin{equation}\label{pl:increments}
   \rk S_i=q_i+1,\qquad 0\le q_{i+1}\le q_i\le q_1\le\dim W-1 .
\end{equation}

Any holomorphic map of finite area from $\C$ or $\C^*$ to $X$ extends
to $\PP^1$ by \Cref{pre:sec}. Thus its image cannot be Zariski dense
in $W$. It follows that $A_a(r)\to\infty$ and, by integration,
$\log r=o(T_a(r))$. For $l\ge0$, denote by $a_M$ the curve $a_{0,[l]}$
if $M=X_l$, and its lift if $M\to Z_l$ is a smooth projective
modification. We claim that for any Hermitian metric on $M$, we have
\begin{equation}\label{pl:cur}
 T_{a_M}(r)=O_M(T_a(r)),\qquad A_{a_M}(r)=O_M(r^2).
\end{equation}
By \eqref{pl:normal}
and the inequality $A_{a_M}(r)\log2\le T_{a_M}(2r)$, we only need to prove the first estimate.
To do this, we apply \Cref{lem:meromorphic} to the inverses of $\iota$ and
$M\to Z_l$. This proves the initial case $X_0$ and reduces
the case of a modification to that of $X_l$. Suppose now that
\eqref{pl:cur} holds for $g=a_{0,[i]}$ with a Hermitian metric $\Omega_i$
on $X_i$. Endowing $\lambda_i$ with the induced metric, we have
$\Omega_{i+1}=C\pi_{i+1}^*\Omega_i-c_1(\lambda_i)>0$ for $C$ large
\cite[(5.15)]{Dem20}. For $\hat g=a_{0,[i+1]}$, applying
\eqref{pre:jensen} with $s=1$ to $\log\|g'\|^2_{\hat g^*\lambda_i}$
and using \eqref{pre:taylor} and \eqref{wt:derivative}, we obtain
\[
 T_{\hat g}(r)\le CT_g(r)+\log^+\frac{A_g(r+1)}r+O(1)=O(T_a(r)).
\]

\subsection{Reduction to a foliation by curves}\label{pl:degrees}

A \emph{holomorphic foliation by curves} on a complex manifold $X$ is given
by local holomorphic vector fields $V$ whose zero sets have codimension at
least two and which differ by units on the overlaps. The maximal connected
integral curves outside the zero sets are called the leaves. Let $f\colon U\to X$
be a holomorphic map between manifolds such that $df$ is generically
invertible. A local generator of the pullback foliation is obtained from
$(df)^{-1}(V\circ f)$ by clearing denominators and cancelling common factors.

By \eqref{pl:increments}, the sequence of nonnegative integers $q_i$ is
nonincreasing and hence eventually constant. We shall see that if its limit
were positive, then $T_a(r)=O(\log r)$, which contradicts $\log r=o(T_a(r))$.
\par\ifdim\pagegoal<\dimexpr\pagetotal+5\baselineskip\relax\newpage\fi
\begin{proposition}\label[proposition]{pl:terminal}
Let $a$ be as in \Cref{pl:sec}. Then $r=r(a)$ is
finite and $\dim Z_i=\dim Z_r$ for any $i\ge r$.

\textup{(i)} The line $S_r$ induces an algebraic foliation by curves on a
smooth projective modification $Y_0\to Z_r$. On any higher model
the induced foliation projects into $\mathcal D_r$.

\textup{(ii)} Let $c\colon\C\to Z_r$ be tangent to $\mathcal D_r$.
If its projection $b$ to $W$ is nonconstant and meets
$X\setminus B$, then $c=b_{0,[r]}$ is Zariski dense in $Z_r$.
Moreover, any lift of $c$ to a higher model is dense there and
is tangent to the induced foliation on its regular locus.
\end{proposition}

\begin{proof}
\proofstep{1}{The dimension increments}
Suppose that $q_i=q>0$ for all $i\ge l\ge1$. Take a smooth
projective modification $p\colon Y\to Z_l$. Shrinking $U_l$
if necessary, we may assume that the modification is an
isomorphism over this open set. Denote by $g\colon\C\to Y$ the
lift of $a_{0,[l]}$. Then this curve is tangent to $S=(dp)^{-1}S_l$
on $p^{-1}(U_l)$. Put $d=\dim Y$ and $s=\rk S=q+1$.

Take a rational full flag $0=E_0\subset\cdots\subset E_d=T^{1,0}Y$ such that $E_s=S$
generically. As in Appendix~\ref{sec:count}, for the dual flag
in $\Omega_Y^1$, we take the modification
$\mu\colon Y'\to Y$ and the divisor $H$. The line quotients on $Y'$ are
$F_j=(E_j/E_{j-1})^\vee$ for $j=d,\ldots,1$. We omit the pullbacks and compute
$T_g$ with respect to $c_1(H)>0$. By \eqref{pl:cur}, we may choose $1/\epsilon\in\Z_{>0}$
such that $2\epsilon T_g\le(c_X/2)T_a$ for all sufficiently large radii.

For $k$ sufficiently large, let $m,t,Q$ be as in \eqref{count:choice}
with $a_i=1$. Following Green and Griffiths \cite[pp.~44--45]{GG80},
for any $k$-jet $\gamma\colon(\C,0)\to Y$, we assign to
$[\zeta^i]\gamma$ the weight $i$. Denote by $\mathcal E$ the
bundle of polynomials of weight at most $m$ on these jets.

It is known that jet differentials with a negative ample twist vanish along
entire curves \cite[Theorem~0.4]{Dem11}. On the other hand, over each point
there may exist a regular jet on which all these differentials vanish
\cite[Corollary~4.1]{DR15}. In our case, a section with twist $tH-QK_Y$ may
vanish on all $S$-jets, i.e., the jets of germs tangent to $S$. In order to find
its first nonzero normal coefficient, we extend $S$ by $E_s$ over the regular
locus of the flag. With respect to the adapted algebraic frames $e=e'A$, the
velocity coordinates $u_i=(u_{ij})_{j=1}^d$ and $\widetilde u_i$ are given by
\begin{equation}\label{pl:variables}
 \gamma'=e(\gamma)u(\zeta),\qquad
 u(\zeta)=\sum_{i=1}^k i u_i\zeta^{i-1},\qquad
 \widetilde u(\zeta)=A(\gamma)u(\zeta)\pmod{\zeta^k}.
\end{equation}
It follows from the first equation with $\gamma(0)=x$ that
$[\zeta^i]\gamma=e(x)u_i$ up to terms of weight $i$ in $u_1,\ldots,u_{i-1}$.
Since the polynomial velocity $u$ can be prescribed arbitrarily, the
$S$-jets are precisely the jets satisfying $u_{ij}=0$ for $j>s$.

We order the normal variables before the tangential ones.
In each group we order them by increasing $i$ and, for each fixed first index, by decreasing $j$. Since the change of frame is upper triangular,
each term of $\widetilde u_{ij}$ other than $A_{jj}(x)u_{ij}$ contains
an earlier variable, which is necessarily normal if $j>s$. Consequently, the lexicographic filtration and the Green--Griffiths filtration \cite[pp.~45--46]{GG80} refined on
$Y'$ have the same line quotients $\sum_j s_jF_j$, $s_j=\sum_i\alpha_{ij}$,
one for each exponent $\alpha$ of weight at most $m$.

By \Cref{lem:lower}, there exists $0\ne\mathscr P\in H^0(Y,\mathcal E\otimes\OO(tH-QK_Y))$
such that its least exponent $\alpha$ in \eqref{pl:variables} satisfies
$\sum_j|s_j-Q|\le t$.
Let $B_\alpha$ be the coefficient of $\prod_{i=1}^k\prod_{j>s}u_{ij}^{\alpha_{ij}}$.
In view of the above ordering, only the diagonal terms in the change
of the normal variables contribute to this coefficient. In the
tangential variables it suffices to consider the restriction to $S$-jets.
It follows that $B_\alpha$ transforms by $\prod_{j>s}A_{jj}(x)^{s_j}$ from $e'$ to $e$
and is a nonzero polynomial on $S$-jets with values in
\begin{equation}\label{pl:coefficient}
  tH-QK_Y+\sum_{j>s}s_jF_j=Q\det S+tH+\sum_{j>s}(s_j-Q)F_j .
\end{equation}
Since $\sum_{j>s}|s_j-Q|\le t$, by taking products of sections of $\mu^*H$ and
$\mu^*H\pm F_j$ we obtain a nonzero section $\sigma$ of
$\mu^*(tH)-\sum_{j>s}(s_j-Q)F_j$. By \eqref{pl:coefficient}, $\sigma B_\alpha$ takes values in $Q\det S+2tH$.

On the open subset of $p^{-1}(U_l)$ where the flag is regular, the map
$\eta\mapsto(p\eta)_{[k]}(0)$ on $S$-jets with $\eta'(0)\ne0$ is
algebraic in \'etale coordinates by the graph formula $(x,F,F',\ldots,F^{(k)})$
in \cite[(6.7) and Theorem~7.11(i)]{Dem20}.
Suppose that $g(z)$ belongs to this open set and that $a'(z)\ne0$.
Then the jets of $\eta=g(z+\tau)$,
$\tau\in\zeta\C[\zeta]$, $\tau'(0)\ne0$, form a $k$-dimensional orbit
over $a_{0,[l+k]}(z)$. Since this lift is Zariski dense, the Zariski closure of the
union of these orbits is of dimension at least $\dim Z_{l+k}+k=d+ks$
and therefore coincides with the $S$-jet bundle by
\eqref{pl:variables}. We may thus fix $\tau$ with $\sigma B_\alpha(\eta)\not\equiv0$.

Along $a_{0,[l+1]}$ let $L=\lambda_l$ and
$v_i=a_{0,[i]}'\in\lambda_i$ for $0\le i\le l$. Set
$T_i=T^{1,0}_{X_i/X_{i-1}}=\Hom(\lambda_{i-1},\mathcal D_{i-1}/\lambda_{i-1})$.
For each $1\le i\le l$, we have the following holomorphic maps (cf.~\cite[(26)--(28)]{Dem22})
\[
 \bigwedge^2\mathcal D_i\longrightarrow
 \bigwedge^2\mathcal D_i/\bigwedge^2T_i
 \simeq\lambda_{i-1}\otimes T_i\simeq\mathcal D_{i-1}/\lambda_{i-1}
 \xrightarrow{\,v_{i-1}\wedge\,}\bigwedge^2\mathcal D_{i-1}.
\]
Here $\mathcal D_i/T_i=\lambda_{i-1}$ and $d\pi_i(v_i)=v_{i-1}$ even
at critical points. If $v_{i-1}\ne0$, the map
$v_i\wedge w\mapsto v_{i-1}\wedge w(v_{i-1})$, $w\in T_i$, identifies
$v_i\wedge\mathcal D_i=v_i\wedge T_i$ with $v_{i-1}\wedge\mathcal D_{i-1}$.
By iterating these maps and using $L\wedge S_l\simeq L\otimes(S_l/L)$,
we obtain, at a general point,
\begin{equation}\label{pl:wedge}
 \det S_l\otimes L^{q-1}\simeq\bigwedge^q(L\wedge S_l)
 \hookrightarrow\bigwedge^q(v_0\wedge\mathcal D_0).
\end{equation}
In $\sigma B_\alpha(\eta)$, we first apply $\bigwedge^s dp$ to each factor $\det S$. We
then insert $v_l^{q-1}$ in \eqref{pl:wedge} and compose with $\bigwedge^q(\bigwedge^2d\iota)$.
The generic injectivity of $d\iota$ ensures that the resulting map $P$ is nonzero.
It is of the form considered in \eqref{pl:direct} with $f=a$ and $D=g^*H^{-2t}$.

Now we give the estimate for the above map. To do this, we choose a local
frame $e$ adapted to the flag such that at $x=g(z)$ it is orthonormal with
respect to $c_1(H)$. In local coordinates we put
$\gamma=\eta+\sum_{i=1}^k\sum_{j>s}b_{ij}\zeta^i e_j(x)$. Since $\eta$ is
an $S$-jet, we know from \eqref{pl:variables} that $u_{ij}=b_{ij}$ for $j>s$
modulo terms involving the preceding $b$'s. It is for this reason that we
still get $B_\alpha(\eta)$ as the first normal coefficient. If $|b_{ij}|\le1$,
by \eqref{pre:taylor} we have $[\zeta^i]\gamma=O(\rho^{-i})$ with respect
to a fixed finite atlas, where $\rho$ is given in \eqref{wt:derivative}.
Taking into account the weight of the polynomial, we get
$\|\mathscr P(\gamma)\|=O(\rho^{-m})$. To estimate the first normal coefficient,
we only need to apply Cauchy's inequalities with respect to $b$. As $\sigma$
is bounded on $Y'$, this gives $\|\sigma B_\alpha(\eta)\|=O(\rho^{-m})$. By
compactness, all the fixed bundle maps used on the tower are bounded. We
also have $v_i=O(\rho^{-1})$, since the velocities are projections of $g'$.
Recall that in each tensor factor we have used $lq$ factors $v_{i-1}$ and
$q-1$ factors $v_l$. We thus get $\|P\|=O(\rho^{-m-Q(lq+q-1)})$. In
particular, as $\rho$ is positive and continuous, $P$ is locally bounded and
can be extended holomorphically across the isolated exceptional points.

By \eqref{pl:cur} and \eqref{wt:derivative}, we know that the circular mean of
$\log\|P\|_X$ is bounded from above by $C\log R$ for any sufficiently large $R$.
On the other hand, applying \eqref{pre:jensen} with initial radius one and using
\eqref{pl:direct}, we get the lower bound $Qq c_X T_a(R)-2t T_g(R)-C\ge(Qq c_X/2)T_a(R)-C$,
where we have used $t/Q=\epsilon$. This contradicts $\log R=o(T_a(R))$.

\proofstep{2}{The induced foliation}
Since $q_i=0$ for all sufficiently large $i$, the dimensions $\dim Z_i$ are bounded.
In particular, $r=r(a)<\infty$. Let $c$ and $b$ be as in \textup{(ii)}.
By \Cref{pl:sec}, $c=b_{0,[r]}$ and $r(b)\ge r$. Therefore,
\[
 \dim W+r-1\le\dim Z_{r-1}(b)\le\dim Z_r(b)
               \le\dim Z_r<\dim W+r .
\]
It follows from irreducibility that $Z_r(b)=Z_r$. By birationality, the lifts are likewise Zariski dense.
Taking $b=a$, we obtain $q_r=0$ and hence $q_i=0$ for $i\ge r$.
On a smooth projective modification $Y_0\to Z_r$ we clear denominators
and cancel common factors in a rational generator of $S_r$. The resulting
algebraic generators differ by units, since regular local rings are
factorial \cite[Theorem~5]{AB59}. Over the isomorphism locus
in $U_r$ the foliation projects into $\mathcal D_r$ and the lifts of $c$
are tangent to the foliation. By continuity, both inclusions hold on the regular locus.
\end{proof}

\subsection{Singularities of the foliation}\label{tm:sec}

Let $Y_0$ be as in \Cref{pl:terminal}. We fix a projective embedding of $Y_0$ and put $d=\dim Y_0$.
A quotient chart is said to be \emph{small} if the nonfree locus has
codimension at least two.

For the proof of \Cref{tm:discrete}, we need the following proposition. We
shall use both the algebraic charts and the condition on the eigenvalues
to construct sections vanishing to high order along integral germs
through zeros of the local generators or nonfree points.

\begin{proposition}\label[proposition]{tm:model}
Under the assumption \hyperlink{assumption.RF}{\textup{(RF)}}, there exists a
proper modification $U\to Y_0$ covered by finitely many small abelian quotient
charts cut out of smooth affine varieties generically finite over $Y_0$. In each
of these charts, a local generator $V$ of the pullback foliation satisfies
\begin{equation}\label{tm:elementary}
 V(p)=0\quad\Longrightarrow\quad dV_p\ \text{has a nonzero eigenvalue}.
\end{equation}
Moreover, on an irreducible component of $\{V=0\}$ of codimension $c$, the
spectrum at a general point cannot be of the following form with the $e_i$ fixed.
\begin{equation}\label{tm:euler}
 (0^{d-c},\lambda e_1,\ldots,\lambda e_c),
 \qquad\lambda\ne0,\quad e_i\in\Z_{>0},\quad\gcd(e_i)=1 .
\end{equation}
\end{proposition}
\begin{proof}
By \hyperlink{assumption.RF}{\textup{(RF)}}, we have a proper modification of
$Y_0$. We first show that we can take small charts. For this purpose, at each
step we take the quotient by the subgroup generated by reflections. By averaging
and simultaneous diagonalization we may assume, in suitable local coordinates,
that the effective abelian stabilizers $G_p$ act diagonally. Let
$(x,y)\mapsto(u,y)=(x^e,y)$, $e>1$, be the quotient by a reflection. For a
local generator $(A,B)$ on the quotient, we get by pulling back and saturating
\begin{equation}\label{tm:reflection}
 V=(xA_1/e,B)\quad\text{if }A=uA_1,\qquad
 V=(A,e\,x^{e-1}B)\quad\text{if }u\nmid A,
\end{equation}
where we evaluate the coefficients at $(x^e,y)$. In fact, the quotient map is \'etale off
$x=0$ and the components have no common factor $x$ in \eqref{tm:reflection}. Suppose we are
over a zero of $(A,B)$ on $u=0$. In the second case we would have $(dV)^2=0$, as the image
of $dV$ lies in the $x$-axis and the restriction to this axis is zero. In the first case
the zero set pulls back, and in taking the quotient we multiply the normal eigenvalue by
$e$ and leave the other eigenvalues unchanged. Hence \eqref{tm:elementary} still holds.

Since there are no branch divisors in a small chart, changes of charts on
invariant balls lift to local biholomorphisms which are unique up to the group
actions \cite[Lemmas~7--8 and p.~886]{GK07}. These lifts conjugate the
stabilizers and identify the generators up to units. In particular, comparing with a trivial chart at a smooth
point, we see that the singular locus is the image of the nonfree locus.

On each component as in \eqref{tm:euler}, the characteristic polynomial
identity extends with $\lambda=\tr(dV)/\sum_i e_i\ne0$ by
\eqref{tm:elementary}. Since $\rk dV\ge c$, the common zero set of suitably chosen
$c$ components of $V$ is smooth and contains the component in question
as a germ of the same dimension. Thus these two germs coincide.
We now blow up the covers along these disjoint smooth centers. The changes of charts lift to the blowups,
and the quotients can be glued together to give a proper modification.

We now consider the lifted vector field on the exceptional divisor. Let $A$ be the
endomorphism induced by $dV$ on the normal bundle $N$ of the center. Since the lifted
flow on $\PP(N)$ is given by $[\exp(tA)]$, we know that before saturation the lifted
vector field vanishes on the exceptional divisor precisely at the eigenlines. Let
$L\subset N_p$ be such a line with eigenvalue $\lambda e_j$. In order to compute the
spectrum there, we only need to consider the tangent directions of the center, the
normal line $L$ and the vertical tangent space $\Hom(L,N_p/L)$. We get, respectively,
\[
 0^{d-c},\quad\lambda e_j,\quad\lambda(e_i-e_j)\quad(i\ne j),
\]
which holds also in the case of nontrivial Jordan blocks. Note that the normal eigenvalue
is nonzero. Hence any exceptional factor has multiplicity one. If there is such a factor,
after dividing it out we get a vector field transverse to the exceptional divisor. This
proves \eqref{tm:elementary} for the new charts. To see that we need only finitely many
steps, note that any new center lies over an old one. Moreover, the stabilizer in the
new small chart is a quotient of $\operatorname{Stab}_{G_p}(L)$. If its order is still
$|G_p|$, we know that no reflection has been removed at $L$. In this case, by
\eqref{tm:euler} we have $e_j=\min_i e_i$, so that the sum of the weights decreases by
$(c-1)e_j>0$. Thus, if we order the pairs $(|G_p|,\sum_i e_i)$ lexicographically, the
maximum over all the centers strictly decreases at each step. Since this maximum is
finite by compactness and local finiteness, we get $U\to Y_0$ in finitely many steps.

Since $U$ is Moishezon, $U\to Y_0$ can be algebraized as a morphism
of proper algebraic spaces \cite[Theorem~7.3]{Art70}. Let $P\to U$
be an affine \'etale neighbourhood of a point with linearized
stabilizer $G$. The analytic germ of $P$ at the chosen lift is
isomorphic to that of $\mathbb A^d/G$ at the origin. Hence the
corresponding completed local rings are isomorphic by
\cite[Proposition~3]{Serre56}. It follows that $P$ and $\mathbb A^d/G$
admit a common affine \'etale neighbourhood $T$ \cite[Corollary~2.6]{Art69}.
Put $W'=T\times_{\mathbb A^d/G}\mathbb A^d$ as in \cite[p.~330]{Nam17}.
By flat base change, we have $W'/G=T$. Since $W'\to\mathbb A^d$
is \'etale, $W'$ is smooth and the action is small.

Since $W'\to T$ is finite and the fiber over the chosen point consists of only
one point, we may shrink $T$ to a principal open set such that $W'$ is irreducible,
lies over $L\ne0$ for some homogeneous coordinate $L$ and admits a regular generator
$V$ as in the proof of \Cref{pl:terminal}. The zero set of this generator still
has analytic codimension at least two. Thus the lifted changes of charts identify
the generators up to units, and both assertions on the spectrum follow. By
compactness, it suffices to take finitely many relatively compact patches.
\end{proof}

\subsection{Polynomials vanishing along integral germs}

We shall apply \Cref{tm:discrete}\textup{(i)} in \Cref{co:law} to exclude
lifts passing through zeros of $V$ or nonfree points, and \textup{(ii)}
in \Cref{tm:averages} to estimate the time differential of $V$.

On each $W'$, let $\mathcal F\to T^{1,0}W'$ be the map taking a frame of the
tangent line bundle of the foliation to $V$. In the \'etale coordinates, we use
standard affine flag charts with adapted algebraic frames. Denote by $\Bbbk\subset\C$
the algebraic closure of the field generated over $\mathbb Q$ by the coefficients
of these data and of the group actions. Note that this field is countable.
Denote by $\Bbbk[W']$ the coordinate ring over $\Bbbk$ and by $V^j$ the
iterates of $V$, where $V^0$ is the identity. Let $h_{\fs}$ be the
Fubini--Study metric on $\OO_{Y_0}(1)$. For simplicity, we omit the pullbacks.
\par\ifdim\pagegoal<\dimexpr\pagetotal+4\baselineskip\relax\newpage\fi
\begin{lemma}\label[lemma]{tm:discrete}
There exist nonzero sections $s_i$ of $\OO_{Y_0}(n_i)$ defined
over $\Bbbk$, $n_i\ge1$, $i\ge1$, such that $\|s_i\|_{\fs}\le1$
and the following assertions hold for $N_i=2^i n_i$.
\begin{enumerate}
\renewcommand{\labelenumi}{(\roman{enumi})}
\item Let $g$ be a nonconstant holomorphic germ in a chart
passing through a zero or a nonfree point. If the germ
is tangent to $V$ and $V(g(t))\ne0$ for $t\ne0$, then
$\ord_0(g^*s_i)\ge N_i$ for all sufficiently large $i$.
\item In each analytic chart, $s_i/L^{n_i}$ can be written locally as
a holomorphic linear combination of products $\prod_\nu V^{j_\nu}f_\nu$
with $f_\nu\in\Bbbk[W']$, $j_\nu\ge1$ and $\sum_\nu j_\nu=N_i$.
\end{enumerate}
\end{lemma}
\begin{proof}
Denote by $F(\zeta)$ the characteristic polynomial of the Jacobian of $V$
in the \'etale coordinates on each $W'$. We also consider the components of
the affine charts $F^{(b-1)}(\zeta)=0$, $F^{(b)}(\zeta)\ne0$, $1\le b\le d$.
These charts are \'etale over $W'$ and contain the roots of multiplicity
$b$. We still denote the lifted vector field by $V$. In each coordinate
ring $R$ over $\Bbbk$, denote by $B_n$ the space of polynomials of degree
$\le n$ in a fixed set of generators containing the coordinate ratios with
denominator $L$. For $\beta,f\in R$, $j\ge1$ and $N=1,2,4,\ldots$, put
\begin{equation}\label{tm:recurrence}
 P_0:=f,\quad P_j:=(V-j\beta)P_{j-1},\qquad
 A_1:=0,\quad A_{2N}:=B_dA_N^2+P_{2N}B_N ,
\end{equation}
where we take the linear span whenever we multiply two spaces. Note that any
element of $A_N$ is an $R$-linear combination of the products $\prod_\nu P_{j_\nu}$
with $\sum_\nu j_\nu=N$. We shall choose $u\in B_N$ satisfying the linear condition
$uP_{2N}\in B_dA_N^2$. Let us first see what we get from this condition at a
point where $d(P_{2N})\ne0$. In this case we may use $P_{2N}$ as one of the local
coordinates. Since in each product defining $B_dA_N^2$ we have two factors in
$A_N$, by differentiating with respect to this coordinate we get
$u+P_{2N}\partial_{P_{2N}}u\in(A_N)$. In particular, we have $u\in(A_N,P_{2N})$ locally.

We now estimate the number of linear conditions. As the degree increases by
at most a fixed constant under differentiation by $V$, by induction we have
$\deg P_j=O(j)$ and $A_N\subset B_{cN-d}$ for a sufficiently large constant
$c$. Let $x_1,\ldots,x_d$ be local coordinates obtained by subtracting from
suitable generators their values at a $\Bbbk$-point. We consider the Taylor
expansions in these coordinates with respect to the graded lexicographic
order. By Gaussian elimination we can choose a basis of $A_N$ such that the
first Taylor exponents $\alpha$ are distinct. Note that when $a$ runs
through this basis, the products $x^\epsilon a^2$ with $\epsilon\in\{0,1\}^d$
have distinct first exponents $2\alpha+\epsilon$. Hence $\dim A_N/N^d$ is
nondecreasing. By the Hilbert polynomial, we know that it is also bounded
and thus converges. Consequently, the number of linear conditions is
\[
 \dim A_{2N}-\dim B_dA_N^2\le\dim A_{2N}-2^d\dim A_N=o(N^d).
\]

For any fixed $i$, let $n=N/2^i$ for $N\ge2^i$. We apply what we have just proved to $u=s/L^n$,
where $s$ is a homogeneous polynomial of degree $n$ on $Y_0$. Having enumerated the pairs
over all the charts, we impose the above conditions for the first $i$ pairs $(\beta,f)$.
Moreover, on each $W'$ we impose the same conditions for $\beta=0$ and any generator $f$.
On the nonfree locus $D$, we also require that $(V^ju)|_D=0$ for $0\le j<N$. This gives only
$O(N^{d-1})$ more conditions, since $\deg V^ju=O(N)$ and $\dim D\le d-2$. Thus for $N$ large
enough we have only $o(n^d)$ conditions, and we can find a nonzero section $s_i$ satisfying
all of them by the Hilbert polynomial of $Y_0$. We take $n_i=n$. To get the norm bound,
we only need to multiply the section by a sufficiently small positive rational number.

Note that for any zero $p$ of $V$, if $\beta\equiv0$ or
$f(p)=0$, we get by differentiating \eqref{tm:recurrence}
\[
 d(P_j)_p=df_p\prod_{h=1}^j(dV_p-h\beta(p)I).
\]
We prove \textup{(ii)} first. Take $\beta=0$ and $N=N_i$. For every zero $p$, we know that
$(dV_p)^{2N}\ne0$ by \eqref{tm:elementary}. As the differentials of the generators span the
cotangent space, the preceding formula allows us to choose a generator $f$ with $d(P_{2N})_p\ne0$.
We may thus use the local inclusion $u\in(A_N,P_{2N})\OO_p$, which gives the desired
expression since $P_{2N}=V^N(V^Nf)$. Away from the zeros, some $(Vf)^N$ is a unit.

Now we give the proof of \textup{(i)}. Let $p=g(0)$. When $V(p)\ne0$,
we only need to expand the local expression of the section in a Taylor
series along the flow through $p\in D$. We may therefore assume that
the vector field vanishes at this point. Write $V(g)=\alpha g'$ and
let $\ell=\ord_0(g-p)$. Since $\ord_0V(g)\ge\ell=1+\ord_0g'$, we have
$\alpha(0)=0$. Comparing the terms of order $\ell$ on both sides, we
know that $\ell\alpha'(0)$ is an eigenvalue of $dV_p$. We lift $p,g$
to the chart corresponding to the multiplicity of this eigenvalue in
such a way that $\zeta(p)=\ell\alpha'(0)$. Let $\beta=\zeta/\ell$.

Denote by $C$ the Zariski closure of the lifted point $p$ over $\Bbbk$. Note
that the singular locus is a proper closed subset defined over the same field.
By the definition of the Zariski closure, $p$ must be a smooth point of
$C\subset\{V=0\}$. Since $dV_p$ vanishes on $T_p^{1,0}C$, we can consider the
endomorphism it induces on the normal space. Suppose that all its eigenvalues
belong to $\beta(p)\Z_{>0}$. Then we have $\beta(p)\ne0$ by \eqref{tm:elementary}
and $\rk dV_p=\operatorname{codim}C$. Hence $C$ is a component of $\{V=0\}$. As
the identity for the characteristic polynomial is defined over $\Bbbk$, we know
that it holds on $C$. Dividing the weights by their greatest common divisor,
we get \eqref{tm:euler}, which is impossible even after \'etale pullback.

Thus we can choose a $\Bbbk$-equation $f$ of $C$ such that its differential
does not vanish on a normal eigenvector whose eigenvalue is outside
$\beta(p)\Z_{>0}$. In fact, the differentials of the defining equations
span the conormal space. For this choice we have $d(P_j)_p\ne0$ for
any $j$. On the other hand, along $g$ the operator $\alpha\,d/dt-j\beta(g)$
maps $(t^j)$ into $(t^{j+1})$, as $\beta(p)=\alpha'(0)$. Hence we get
$\ord_0(P_j\circ g)\ge j+1$. For all sufficiently large indices, we
have already taken the above pair into account in choosing the
section. Now by $u\in(A_{N_i},P_{2N_i})\OO_p$, we get \textup{(i)}.
\end{proof}

Denote by $S\subset U$ the image of the zero sets of the generators. Under a
change of charts $\Phi$ as in \Cref{tm:model}, the generators are related by
$V_2\circ\Phi=h\,d\Phi(V_1)$, where $h$ is a holomorphic unit. Fix a compact
subset in each of two charts. The pairs of points of these subsets which have the
same image in $U$ form a compact set. Near any such pair the lifts are unique up
to the actions of the finite groups. Compactness therefore gives uniform bounds
for $\Phi,\Phi^{-1},h,1/h$ and their derivatives up to any prescribed order.
By averaging and using a partition of unity, we obtain compatible
metrics which are smooth on the covers. Note that the Chern connection
of a metric remains unchanged if we multiply the metric by a
positive constant. We first rescale the tangent metric $\omega_{\rm chart}$
with Chern curvature $R$ so that, with $\omega=\tfrac12\omega_{\rm chart}$
and $I$ denoting the identity on the tangent bundle, we have
$-\omega I\le(\sqrt{-1}/2\pi)R\le\omega I$ and
$\pm c_1(\mathcal F)\le\omega$. We then rescale the metric of
$\mathcal F$ so that the upper bound in \eqref{gr:chartbound} holds.

\section{Transverse measures and parallel flags}\label{measure:sec}

In this section, we construct a holonomy invariant transverse measure
from lifted discs. To compare the growth in different normal directions, we
choose a parallel flag on the universal cover of almost every leaf.

\subsection{Construction of the transverse measure}\label{co:sec}
Let $b\colon Y\to U$ be a smooth projective modification as in
\Cref{lem:modelbase}. Denote by $\mu$ the composition $U\to Y_0\to Z_r$ and
put $\pi_X=\iota\pi_1\cdots\pi_r\mu$. Since the lift $g\colon\C\to Y$ of
$a_{0,[r]}$ is Zariski dense and $a=\pi_Xbg$ is nonconstant, there exists
a nonempty Zariski open set $G\subset U^\circ=U_{\rm reg}\setminus S$ such
that $\mu(G)\subset U_r$, $\pi_X(G)\subset X\setminus B$ and
$d\pi_X|_{\mathcal F}\ne0$ on $G$, where $B$ is as in \Cref{pl:sec}. We may assume
that $b,\mu,\iota$ are isomorphisms over $G,\mu(G),\pi_X(G)$, respectively.

In order to exclude branches passing through $U\setminus U^\circ$, we count
the zeros of $s_i$ in \Cref{tm:discrete} when choosing the
discs. For an integral K\"ahler form $\omega_Y\ge(\pi_X b)^*\omega_X$, put
\begin{equation}\label{co:counting}
 \eta_j:=g^*\omega_Y+\sum_{i=1}^j\frac i{N_i}[g^*s_i=0],
 \qquad \theta=c_1(\OO_{Y_0}(1),h_{\fs}),
\end{equation}
where we omit the pullbacks to $Y$ and count zeros with multiplicity. Denote by $A_K,T_K$
the quantities $A_a,T_a$ computed with respect to $\mathbf1_K\omega_X$ and by $\ell(t)$
the length of $g|_{\partial D_t}$. Note that $\theta\le C\omega_Y$, $\sum_{i\ge1}i n_i/N_i=2$
and $\ell(t)^2\le2\pi t A_g'(t)$. We apply Jensen's formula with initial radius one and use the inequality
$\|s_i\|_{\fs}\le1$. Combining this with \eqref{pl:cur} and \eqref{pl:normal}, we get
\[
 \int_1^R\big(\eta_j(D_{2t})+\ell(t)^2\big)\frac{dt}t
 \le C T_g(2R)+O_j(1)\le C' T_K(2R)+O_j(1).
\]
There exist arbitrarily large $R$ such that $T_K(2R)\le8T_K(R)$, since $T_K(R)=O(R^2)$. As
$\log R=o(T_K(R))$, we have $A_K(t)\to\infty$. Comparing the above integral with
the one defining $T_K(R)$, we may choose, for each $j$, a radius $t_j>j$ such that
\begin{equation}\label{co:radii}
 \eta_j(D_{2t_j})+\ell(t_j)^2\le C A_j,\qquad A_j=A_K(t_j).
\end{equation}
Let $\mathscr T$ be a subsequential limit of $g_*[D_{t_j}]/A_j$. Then this current
is positive and, by Stokes's formula, closed. Put $\beta=b_*(\mathscr T\wedge(\pi_X b)^*\omega_X)$.
We have $\beta(\pi_X^{-1}K)\ge1$, since $\pi_X^{-1}K$ is closed.

Let $\Disc\times T$ be a relatively compact flow box in $U^\circ$ and
put $P_t=\Disc\times\{t\}$. For any test two-form $\alpha$ such that
$\alpha|_{P_t}=0$ for all $t$, we have $(bg)^*\alpha=0$ by tangency.
Passing to the limit, we obtain $(b_*\mathscr T)(\alpha)=0$. Hence
$b_*\mathscr T$ is an integral of plaques by \cite[Theorem~I.12]{Sul76}.
Any plaque meeting $G$ lies in $G$ outside a discrete set. These
plaques give rise to a transverse measure $\nu_0$ such that
\begin{equation}\label{co:plaques}
 \mathbf1_G(b_*\mathscr T)=\int_T[P_t]\,d\nu_0(t),\qquad
 d\mathfrak m_0=\omega\,d\nu_0,\qquad
 \mathbf1_G\,d\beta=\pi_X^*\omega_X\,d\nu_0.
\end{equation}
By uniqueness on the overlaps, $\nu_0$ is holonomy invariant.
We use the second equality to define $\mathfrak m_0$.

Let $P$ denote the average of the squared coordinate norm over the group of a
quotient chart. By removability, the continuous function $P\circ b$ is
plurisubharmonic across $b^{-1}(U\setminus G)$. Using local convolution and the
closedness of the current, we see that $b_*\ddc((P\circ b)\mathscr T)$ is a
positive measure. On smaller charts, this measure dominates $c\mathfrak m_0$ on
$G$ by \eqref{co:plaques}. Taking a finite covering, we obtain
$\mathfrak m_0(U^\circ)=\mathfrak m_0(G)<\infty$. By almost every leaf we mean the leaf
passing through $\nu_0$-almost every point of each transversal in a countable atlas.

\subsection{Universal coverings of the regular leaves}\label{co:law}

In order to choose the coverings by $\C$ measurably, we prescribe the $\omega_{\rm chart}$-unit
tangent by normalizing the plaque coordinate vector in the first flow box containing
the given point. Let $\Omega$ be a complete Hermitian metric on $U^\circ$. Its
restriction to any leaf is complete. Indeed, a path of finite length in the leaf
converges and eventually stays in one plaque. By the path lifting property, a
holomorphic immersion $y\colon\C\to U^\circ$ tangent to $\mathcal F$ covers its
leaf if and only if $\operatorname{dist}_{y^*\Omega}(0,\partial D_n)\to\infty$.

Restricting holomorphic maps $\C\to U^\circ$ to closed discs, we identify the space of these
maps with a closed subset of the Polish space $\prod_{n\ge1}C(\overline D_n,U^\circ)$
\cite[Theorem~4.19]{Kec95}. To compute each of the distances above, we take the infimum of the
lengths of fixed piecewise smooth paths. In particular, each distance is upper semicontinuous.
The coverings for which we have prescribed $y'(0)$ thus form a Borel set. Since the automorphisms
of $\C$ are affine, a covering in this set is determined by its value at zero. By
\cite[Corollary~15.2]{Kec95}, the image of the evaluation map and its inverse are both Borel.

It remains to prove that almost every leaf admits a covering by $\C$. For this purpose, fix any compact subset
$J\subset\pi_X^{-1}(X\setminus B)$ such that $\beta(J)>0$. By weak convergence, we can let $\epsilon_j\downarrow0$
sufficiently slowly so that, for the $\epsilon_j$-neighbourhoods $V_j$ of $J$ in a fixed metric, we have
\[
 d\rho_j:=\mathbf1_{D_{t_j}\cap(bg)^{-1}V_j}\,a^*\omega_X,\qquad
 \rho_j(\C)\ge\tfrac12\beta(J)A_j.
\]
We now use $A_j,\rho_j$ and the measure $\eta_j$ defined in \eqref{co:counting} in
place of $a_n,\mu_n$ and the area measure, respectively, in the argument of Duval
\cite[\S\S1--3]{Duv08}. Since every circle has $\rho_j$-measure zero, by Besicovitch's
lemma we can select at least $cA_j$ pairwise disjoint discs, each of marked area one
and with center in $D_{t_j}$. Fix $L>1$. There are at most $(L+1)^2$ discs of radius
$\ge t_j/L$. All the other discs, even after their radii are multiplied by $L$, lie in
$D_{2t_j}$. If along a subsequence there are $c'A_j$ disjoint doubles in $D_{2t_j}$, we know
that at least half of them have $\eta_j$-mass $\le2C/c'$ by \eqref{co:radii}. We can now apply
the same argument to the doubles satisfying this estimate. In case we can repeat this procedure
indefinitely, we take a diagonal subsequence and normalize the initial discs to $\Disc$.

We next consider the case where the procedure stops. We apply Duval's \S3 to those discs $D$
in the last family for which $4D\subset D_{2t_j}$. Taking every six consecutive edges as
one, we get $o(A_j)$ chains having altogether at least $c''A_j$ links. Let $\Delta_i$ be
the discs of a chain and $d_i$ their radii. Then $2\Delta_{i+1}\subset\tfrac34\Delta_i$ and
$\rho_j(E_{i,0})\ge1$, where $E_{i,k}=\Delta_{i-k}\setminus\overline{2\Delta_{i+1+k}}$.

Note that for any fixed $k\ge0$, at most $2k+1$ annuli can contain a given point, even
if it is an atom. In fact, in the same chain two annuli are disjoint whenever the
difference of their indices exceeds $2k$. If they are in different chains and their
outer discs intersect, one of the outer discs is an ancestor of the other. In this case
the smaller disc is contained in the doubled inner disc of the other annulus. Summing
over all the extensions for which the annuli are defined, we get
$\sum_{i,k}2^{-k}\eta_j(E_{i,k})\le6CA_j$. Hence for at least half of the links we have the
sum over $k$ bounded by $12C/c''$. Since there are only $o(A_j)$ links within any fixed
distance of the ends, we may choose such a link with both distances tending to infinity.

Let us take the center of the last disc in this chain as the
origin. If we put $r=d_{i+1}$ and $R=2d_i$, we have
$E_{i,0}\subset\{r<|z|<R\}$. Moreover, we have
$E_{i,k}\supset\{3d_{i+1+k}<|z|<d_{i-k}/4\}\supset\{r/L<|z|<LR\}$ provided that $(8/3)^k>8L$.

We take an integer $N$ greater than twice the bound for the $g$-area of $r<|z|<R$ and divide this annulus into
$3N$ concentric annuli with the same marked area $\ge1/(3N)$. We divide them into groups of three consecutive
annuli. By our choice, at least one group has $g$-area $<1/2$. Suppose that the moduli of the first and the third
annuli in this group both tend to infinity along a subsequence. By the length-area inequality we can choose a
circle in each of them such that the length of its image is $o(1)$. Note that the annulus bounded by these two
circles contains the middle annulus, so its $g$-area is in $[1/(3N),1/2)$. In coordinate balls we cap the two
images by cones of area $o(1)$. In this way we get a closed chain, contradicting the integrality of $[\omega_Y]$.
Thus the smaller modulus is bounded. We normalize the corresponding annulus to have outer radius one and precompose
with $\exp$, which covers the annulus from a fixed rectangle and has bounded multiplicity on compact sets.

In either case we get reparametrizations $\tau_j$ defined on expanding discs, with
locally bounded masses $\tau_j^*\eta_j$ and $\liminf_j(\tau_j^*\rho_j)(P)>0$ for some
compact subset $P$. We show that the densities of $\tau_j^*\rho_j$ are uniformly
bounded on $P$. If not, by passing to a subsequence we may assume that
$\|(a\circ\tau_j)'(z_j)\|\to\infty$ for some marked points $z_j\in P$. Note that
$(a\circ\tau_j)(z_j)$ approaches $\pi_X(J)\subset X\setminus B$. Hence we can apply
\Cref{nc:relative}\textup{(ii)} to the unit discs centered at $z_j$ to get a nonconstant
entire curve in $W$ meeting $X\setminus B$. Since $\tau_j^*a^*\omega_X\le\tau_j^*\eta_j$,
we know that the area of this curve is finite. This contradicts \Cref{pl:sec}.

Now by the compactness theorem in Duval's \S1, we may assume that
$g_j:=g\circ\tau_j\to f\colon\C\to Y$ locally uniformly off a discrete
set. Let $c=\pi_Xbf$. By the reverse Fatou inequality we get
\[
 \int_{P\cap(bf)^{-1}J}c^*\omega_X
 \ge\limsup_j(\tau_j^*\rho_j)(P)>0.
\]
Indeed, outside the discrete set, the derivatives also converge. Moreover,
$bg_j(z)\notin V_j$ for all sufficiently large indices whenever $bf(z)\notin J$.
Thus $c$ is nonconstant and meets $X\setminus B$. Since $\mu bg_j$ is
tangent to $\mathcal D_r$, so is $\mu bf$. Applying \Cref{pl:terminal}\textup{(ii)}
to $\mu bf\colon\C\to Z_r$ with projection $c$ to $W$, we see that $f$
is Zariski dense in $Y$ and $bf$ is tangent to $\mathcal F$ over
$U^\circ$. Since $(bf)^{-1}(U\setminus G)$ is discrete, the positivity
of the above integral implies $bf(\C)\cap J\cap G\ne\varnothing$.

Suppose that $p=bf(z_0)\notin U^\circ$. Take a disc $D$ centered at $z_0$
such that $bf(D\setminus\{z_0\})\subset G$ and $f^*L$ is nowhere zero on
$\overline D$ for some homogeneous coordinate $L$ on $Y_0$. We may choose
$\partial D$ disjoint from the exceptional set and the zeros of all $f^*s_i$.
For any fixed $i$, it follows from uniform convergence that the winding
number of $(s_i/L^{n_i})\circ g_j$ on $\partial D$ eventually coincides with
the corresponding winding number for $f$. Since the zeros of the denominator
are counted negatively, letting $j\to\infty$ with $j\ge i$, we obtain
\[
 \frac i{N_i}\ord_{z_0}(f^*s_i)
 \le\liminf_{j\to\infty}\frac i{N_i}\int_D[g_j^*s_i=0]
 \le\liminf_j(\tau_j^*\eta_j)(D)<\infty.
\]
In a quotient chart $\widetilde O/\Gamma$ at $p$, the map $bf(z_0+z^{|\Gamma|})$
has trivial monodromy and hence admits a lift outside the origin. Since the
lift is bounded, it extends through a zero of $V$ or a nonfree point. By
\Cref{tm:discrete}\textup{(i)}, the left-hand side is at least $i/|\Gamma|$
for all sufficiently large $i$, which contradicts the uniform bound.

Hence $bf$ maps $\C$ into a regular leaf meeting $J\cap G$. The universal
cover of this leaf is $\C$. Indeed, a lift to $\Disc$ would be constant by
Liouville's theorem. Moreover, the leaf cannot be a sphere or a torus, since
the projection is nonconstant and meets $X\setminus B$. As $J$ is arbitrary,
it follows from inner regularity that $\beta$-almost every point over
$X\setminus B$ belongs to $G$ and lies on a leaf covered by $\C$. In particular,
$\beta(G)\ge1$. Since both area forms in \eqref{co:plaques} are positive
on $G$, we have $\mathfrak m_0\ne0$, and almost every leaf $L$ admits a
universal covering $y\colon\C\to L$. Since every fixed-point-free affine
map is a translation, $L\simeq\C$ or $\C^*$. Applying \Cref{pl:terminal}\textup{(i), (ii)}
to $\mu y$, we see that $y(\C)$ is Zariski dense in $U$.

Suppose that $\nu_0$ has an atom of mass $m>0$. By holonomy invariance, each
return of the corresponding leaf to a transversal gives an atom of mass $m$.
For this leaf $L$, it follows from \Cref{pl:sec} that $\pi_X|_L$ has infinite
area. Thus, by \eqref{co:plaques}, we would have $\beta(G)=\infty$, a
contradiction. Since $\pi_X^*\omega_X\le C\omega$, on the covering plane we have
\[
 \omega=\tfrac12y^*\omega_{\rm chart}=v^2dA,\qquad
 v=\|y'\|_{\omega_{\rm chart}},\qquad \omega(\C)=\infty .
\]

\subsection{Integration along the leaves}\label{ra:sec}
Let $\varpi\colon\mathscr B\to U^\circ$ denote either the identity or the projection
of the full flag bundle of $N=T^{1,0}U^\circ/\mathcal F$. By a \emph{parallel lift}
we mean a measure $\mathfrak m$ on $\mathscr B$ such that $\varpi_*\mathfrak m=\mathfrak m_0$
and locally $d\mathfrak m=\varpi^*\omega\,d\nu$ for some holonomy invariant
measure $\nu$. We shall use the identity map in the proof of \Cref{fl:ordered}.

The differential of holonomy transports flags as explained in \Cref{gr:sec}.
Thus each leaf in the flag bundle covers the leaf below it. Let $u$ lie over
a leaf as in \Cref{co:law}. Lift the normalized covering $y$ based at
$\varpi(u)$ to a map $x\mapsto u_x$ passing through $u$. Applying the argument
of \Cref{co:law} to the lifted initial tangent, we see that $(u,x)\mapsto u_x$
is Borel. Write $d\omega_u=v^2dA$, with $v(0)=1$. To normalize anew at
$u_x$, make the change of variable $z=x+\tau_x\zeta$, choosing $\tau_x y'(x)$
to be the prescribed unit tangent. This gives $(u_x)_\zeta=u_{x+\tau_x\zeta}$
and $|\tau_x|=1/v(x)$. We shall show that the involution
\begin{equation}\label{ra:swap}
 (u,x)\longmapsto (u_x,-x/\tau_x)
 \quad\text{preserves}\quad d\mathfrak m(u)\,d\omega_u(x).
\end{equation}
To verify this assertion, we partition the pairs according to the first closed disc
$D\ni x$ with rational center and radius whose image under $y$ lies in a flow box. The
partition is Borel. Since the plaque is simply connected, $y|_D$ is
injective. Thus, by \Cref{co:law}, the two endpoints $(u,u_x)$ serve as Borel coordinates
on each piece. We further distinguish the pieces according to the first holonomy graph
$h$ joining the endpoints along a finite chain in a countable atlas, and refine the
partition also by the reversed pieces. On the two plaques $P_t,Q_{h(t)}$ we can write
the measure as $d\nu(t)\,dA_{P_t}(u)\,dA_{Q_{h(t)}}(u_x)$, where $dA_P=(\varpi^*\omega)|_P$.
Interchanging the endpoints merely interchanges the area factors, since by holonomy
invariance $\nu$ is preserved. In this argument we count distinct lifts separately.

We call a function \emph{invariant} if it is essentially constant on almost every plaque,
and apply the same terminology to a set when its characteristic function has this property.
By the countability of the atlas and holonomy invariance, the constants on the plaques
agree along almost every leaf. To recover the constant, it suffices to take the average
over $D_1$. Let $f$ be a measurable function. We put $\sigma=f\omega$ and $d\sigma_u(x)=f(u_x)d\omega_u(x)$.
By \eqref{ra:swap}, we know that for any set of measure zero, its inverse image has measure
zero on almost every plane. If $f\in L^1(\mathfrak m)$, then $\sigma$ has finite absolute
mean. Its mean and the corresponding invariant function $[\sigma]$ are given by
\begin{equation}\label{ra:means}
 \langle\sigma\rangle:=\int_{\mathscr B}f\,d\mathfrak m,\qquad
 \int_A[\sigma]\,d\mathfrak m=\int_A f\,d\mathfrak m
 \quad(A\text{ invariant}).
\end{equation}
By the Radon--Nikodym theorem on invariant sets, we know that $f\mapsto[\sigma]$ is a positive
contraction. Moreover, it commutes with multiplication by any bounded invariant function.

We now show how to approximate $\sigma-[\sigma]\omega$. To do this, we first give
a variant of Garnett's criterion \cite[Theorem~2.2(2) and Corollary~2.4]{Ghy88}.
Let $\rho$ be a finite positive measure satisfying $\varpi_*\rho\ll\mathfrak m_0$
and $\int_{\mathscr B}(\ddc a/\omega)\,d\rho=0$ for any $a\in C_c^\infty(\mathscr B)$,
where $\ddc$ is taken along the plaques. In each flow box $\Disc\times T$ of a
countable atlas, we disintegrate the measure as $d\rho=d\rho_t\,d\nu_\rho(t)$ over
$T$, with $\rho_t(\Disc)=1$. Write $\omega=h\,dA$. Taking $a(z,t)=\phi(z)\psi(t)$
in the above integral and varying the second factor, we get $\int(\Delta\phi/h)\,d\rho_t=0$
for almost every $t$. Note that this equality holds simultaneously for a
countable family of $\phi$ dense in $C^2$ on compact subdiscs. Hence by Weyl's
lemma, we have $d\rho_t=H\omega$ for some positive harmonic function $H$.

On the intersection of two flow boxes, the transverse measures are equivalent and the two
densities differ by a constant factor on each plaque. Hence, discarding the exceptional plaques
along all finite chains, we get a well-defined closed form $d\log H$ on almost every leaf.
Since $\varpi_*\rho\ll\mathfrak m_0$, we know that almost every such leaf is covered by
$\C$. On this plane, we have $d\log H=dF$, so that $e^F$ is locally proportional to $H$.
Being positive and harmonic on the plane, it must be constant. Thus we only need to include
the constants on the plaques in $\nu_\rho$ to get a holonomy invariant transverse measure.

Suppose that a real function $g\in L^\infty(\mathfrak m)$ annihilates all the functions
$\ddc a/\omega$. By the holonomy invariance, so does $g+C$. Applying the preceding
argument to $\rho=(g+C)\mathfrak m$ with $C>\|g\|_\infty$, we know that $g$ is
invariant. Thus $g$ annihilates $f-[\sigma]$ by \eqref{ra:means}.
Now we apply the Hahn--Banach theorem to the real and imaginary parts separately and get
\begin{equation}\label{ra:dirichlet}
 \sigma-[\sigma]\omega=\ddc U_j+e_j\omega,\qquad
 U_j\in C_c^\infty(\mathscr B),\qquad \sum_j4^j\|e_j\|_1<\infty ,
\end{equation}
where we choose the errors in $L^1(\mathfrak m)$ to be at most $8^{-j}$. For an
invariant subset the same argument applies upon extending the annihilator by zero.

\subsection{Comparison of the areas}

On the plane $\mathfrak p$ at $u$, we apply \eqref{ra:dirichlet} to compare
$\sigma$ with $[\sigma]\omega$. For simplicity, we omit $u$ in the notation.
Put $M(t)=M_u(t)=\omega(D_t)=\tfrac12 A_y(t)$ and $T(t)=\int_0^t M(s)\,ds/s=\tfrac12 T_y(t)$
with respect to $\omega_{\rm chart}$. By almost every plane we mean
the plane corresponding to $\mathfrak m$-almost every $u$. For a measure
on $\C$, we write $\lambda(R\,\cdot)(E)=\lambda(RE)$ for any $R>0$
and any Borel set $E$. Thus $f\,dA$ becomes $R^2f(R\,\cdot)\,dA$.
\par\ifdim\pagegoal<\dimexpr\pagetotal+6\baselineskip\relax\pagebreak[4]\fi
\begin{proposition}\label[proposition]{ra:ratio}
Let $\sigma=f\omega$ range over a countable family of densities of finite
absolute mean. Then on almost every covering plane $\mathfrak p$, we have
\begin{align}
   |\sigma|(D_t)&\le C_{\mathfrak p} M(t)\qquad(t>0),\label{gr:max}\\
\int_{\C}\vartheta(z/R)(d\sigma-[\sigma]\,d\omega)
        &=o(M(R))\qquad(\vartheta\in C_c(D_1)),\label{ra:ratioeq}\\
   \int_{D_R}\log\frac R{|z|}\,d\sigma
        &=[\sigma]T(R)+o(T(R)).\label{gr:greenmean}
\end{align}
Here the constant $C_{\mathfrak p}>0$ may depend on $\sigma$, and both limits are taken as $R\to\infty$.
Moreover,
\begin{equation}\label{gr:liminf}
                      \liminf_{t\to\infty}M(t)/t^2<\infty .
\end{equation}
If $R_i\to\infty$, $B_i>0$ and $M(CR_i)=O_C(B_i)$ for each $C\ge1$,
then the error in \eqref{ra:ratioeq} at $R_i$
is $o(B_i)$ for any $\vartheta\in C_c(\C)$.

For any measurable set $P\subset\mathscr B$, put
$\omega_P=\mathbf1_P\omega$, so that $d\omega_{P,u}(x)=\mathbf1_P(u_x)d\omega_u(x)$.
Then for almost every $u\in P$, we have $0<[\omega_P](u)\le1$
and $\omega_{P,u}(\C)=\infty$. Moreover, if
$\omega_u(R_i\,\cdot)/B_i\to\mu$ vaguely as above, then every
$z\in\supp\mu$ is a limit of $x_i/R_i$ with $u_{x_i}\in P$.
\end{proposition}

\begin{proof}
For any $D>0$, define $l_x=l_x(u)$ by $\omega_u(D(x,l_x))=D$. This
radius is measurable, since $\{l_x<t\}=\{\omega_u(D(x,t))>D\}$, and
is $1$-Lipschitz in $x$ by inclusion of discs. Since $l_0(u_x)=v(x)l_x$
and $|x/\tau_x|=v(x)|x|$, it follows from \eqref{ra:swap} that
for any Borel function $b\ge0$ and $1/4\le s\le1/2$, we have
\begin{equation}\label{gr:transfer}
I_s(b):=\int_{\mathscr B}\frac1{l_0^2}\int_{D_{s l_0}}b(u_x)\,d\omega_u(x)\,d\mathfrak m(u)
 =\int_{\mathscr B}b(u)\int_{|x|<s l_x}\frac{dA(x)}{l_x^2}\,d\mathfrak m(u).
\end{equation}
The inner integral on the right-hand side of \eqref{gr:transfer} belongs
to $[\pi/36,9\pi/4]$. Indeed, we have $D_{l_0/5}\subset\{|x|<s l_x\}\subset D_{l_0}$.
Moreover, $l_x\le6l_0/5$ on the smaller disc and $l_0\le(1+s)l_x$ on
the whole domain of integration. Taking $b=1+|f|$, we see that $|\sigma|$
is locally finite. Applying Fatou's lemma to $M_u(l_0/4)/l_0^2$ as
$D\to\infty$ through the integers, we obtain \eqref{gr:liminf}.

For $a>0$, set $B_D=\{u:|\sigma_u|(D_t)>aM_u(t)\text{ for some }0<t<l_0(u)/5\}$.
By continuity from below, it suffices to consider rational $t$. If
$|x|<l_0/4$ and $u_x\in B_D$, then the disc centered at $x$ is contained
in $D_{l_0/2}$, since its radius is $t/v(x)<l_x/5\le l_0/4$. Applying the
centered maximal inequality \cite[Theorem~2.5 and Corollary~3.4]{Ald21} to
$\mathbf1_{D_{l_0/2}}|f(u_\cdot)|$ with respect to $\omega$, we obtain
\begin{equation}\label{gr:transferbounds}
 \frac{\pi}{36}\mathfrak m(B_D)\le I_{1/4}(\mathbf1_{B_D})\le
             \frac5a I_{1/2}(|f|)\le\frac{45\pi}{4a}\|f\|_1 .
\end{equation}
In \eqref{gr:transferbounds}, letting first $D\to\infty$ to include all
$t>0$ and then $a\to\infty$, we obtain \eqref{gr:max}. Applying this
estimate to $(\sum_j4^j|e_j|)\omega$ in \eqref{ra:dirichlet}, we have
\begin{equation}\label{ra:error}
 \int_{D_s}|e_j|\,d\omega\le C_{\mathfrak p}4^{-j}M(s)\qquad(j\ge1,\ s>0).
\end{equation}
We now integrate \eqref{ra:dirichlet} against $\phi(\cdot/R)$, where
$\phi\in C_c^\infty(D_1)$ or $\phi(z)=\log^+(1/|z|)$. Integrating by
parts, we obtain the bound $O_{\phi,j}(1)$ for the term involving
$\ddc U_j$, since the total variation of $\ddc\phi$ is finite and
invariant under dilation. By \eqref{ra:error}, which we integrate
with respect to $ds/s$ in the case of the logarithmic weight, the
errors divided by $M(R)$ and $T(R)$, respectively, are
$O_{\mathfrak p,\phi}(4^{-j})$. We first let $R\to\infty$ and then
$j\to\infty$. By \eqref{gr:max} and uniform approximation, the same
conclusion holds for continuous test functions. If $\supp\vartheta\subset D_C$,
we apply the result to $\vartheta(C\,\cdot)$ with radius $CR_i$.

By \eqref{ra:means}, we have $0<[\omega_P]\le1$ almost everywhere on
$P$. Since $T(R)\ge M(\sqrt R)\log R/2$, if $\omega_{P,u}(\C)$ were
finite, the logarithmic integral would be $O(\log R)=o(T(R))$, which
contradicts \eqref{gr:greenmean}. It follows from \eqref{ra:ratioeq} that
$\omega_{P,u}(R_i\,\cdot)/B_i\to[\omega_P](u)\mu$. Hence for any
neighbourhood of $z\in\supp\mu$ and all sufficiently large indices, we can
find a point $x_i/R_i$ in this neighbourhood such that $u_{x_i}\in P$.
\end{proof}

Under the change of coordinates $z=c\zeta$, $c\ne0$, we need only replace the radii in \Cref{ra:ratio}
by their multiples by $|c|$ and rotate the test functions.

By \eqref{gr:liminf} and the inequality $T(r)\le T(1)+M(r)\log r$ for $r\ge1$, we have $\liminf_{r\to\infty}T(r)/r^3=0$.
This shows that the set $\mathcal R=\{r\ge1:T(8r)\le8^3T(r)\}$ is unbounded, since otherwise by iteration we
would get $T(r)\ge c_0r^3$ for all sufficiently large radii. Note that for any $r\in\mathcal R$, we have
\begin{equation}\label{ra:doubling}
           (\log2)M(4r)\le T(8r)\le8^3T(r).
\end{equation}
In particular, we get $T(r+1)-T(r)\le M(4r)/r=o(T(r))$ as the radius tends to infinity in $\mathcal R$.
\subsection{The time of a local vector field}\label{tm:averages}

In this subsection, let $y\colon\C\to U^\circ$ be any holomorphic immersion tangent to
$\mathcal F$. As before, we put $M=A_y/2$ and $T=T_y/2$ with respect to $\omega_{\rm chart}$,
but we do not fix the value of $v(0)$. By Zariski density we mean Zariski density in $U$.
Let $e$ be a local frame mapped to $V$. We write $y'=hV$, so that $y'_{\mathcal F}=he$
and $w=\|y'_{\mathcal F}\|=|h|\|e\|$. For the vector field $V$ the time differential is
$h\,dz$, and we have $C^{-1}|h|\le w\le C|h|$ on compact subsets of the charts. Near
a zero of $V$, it may happen that $v=|h|\|V\|$ is small while $w$ is large. To estimate
the normal transport in \Cref{gr:sec}, we shall need the following bound for $w$.
\par\ifdim\pagegoal<\dimexpr\pagetotal+3\baselineskip\relax\newpage\fi
\begin{proposition}\label[proposition]{tm:disc}
Let $y\colon\C\to U^\circ$ be a Zariski dense holomorphic immersion
tangent to $\mathcal F$. Then there exists a continuous function
$\ell\colon\C\to(0,1/2]$ such that
\begin{equation}\label{tm:radius}
 \ell(z)\sup_{D(z,\ell(z))}w\le1,\qquad
 \av_{|z|=r}\log(1/\ell)=o(T(2r))
\end{equation}
for any choice of the origin, where $\omega=v^2dA$. In particular, we have
\begin{equation}\label{tm:logspeed}
 \av_{|z|=r}\log(1+w)=o(T(2r)),
\end{equation}
and the same estimate holds for the mean over $D_r$.
\end{proposition}

\begin{proof}
Let $\rho$ be as in \eqref{wt:derivative} for $y$, where $a$ is taken sufficiently
small for \eqref{pre:taylor}. Put $R=\rho(z)/2$ and $\ell(z)^{-1}=\max\{4/R,\sup_{\overline D(z,R/4)}w\}$.
Then $\ell$ is continuous. We lift $y(z+R\zeta)$ to $g\colon\Disc\to W'$ in a
compact subset of a chart. Write $g'=HV$, where $H(\zeta)=Rh(z+R\zeta)$. Since $g$
is an immersion, $H$ admits a nonvanishing holomorphic square root $u$. For any
$f\in\Bbbk[W']$, put $G_j:=u^j((V^jf)\circ g)$. By differentiation, we obtain
\[
 uG_{j+1}=(j+1)G_j'-ju^{-1}(uG_j)'\qquad(j\ge0).
\]
For any fixed $j\ge1$, both $G_j$ and $uG_j$ are uniformly bounded on compact
subdiscs. Indeed, for $|u|\le1$, this follows from the boundedness of
$V^jf$. For $|u|\ge1$, we start with $uG_1=G_0'$ and apply the above
identity inductively, using Cauchy's estimates on slightly larger subdiscs.

Since $\sum_\nu j_\nu=N_i$, it follows from \Cref{tm:discrete}\textup{(ii)} that for $L\ne0$,
we have $\log|(s_i/L^{n_i})\circ g|+(N_i/2)\log^+|H|\le C_i$ on $\partial D_{3/4}$. We apply
the submean inequality at the origin to the first term. For the second term, we use the
bound $2$ for the Poisson kernel on $D_{1/4}$. Since $\|L\|_{\fs}$ is bounded, we obtain
\begin{equation}\label{tm:time}
 \log\frac{\rho(z)}{\ell(z)}\le C+\sup_{D_{1/4}}\log^+|H|
       \le C_i-\frac4{N_i}\log\|s_i(y(z))\|_{\fs}.
\end{equation}
By Zariski density, we have $y^*s_i\not\equiv0$. Note that $c_1(\OO_{Y_0}(1),h_{\fs})\le C\omega$
and $n_i/N_i=2^{-i}$. Hence by applying Jensen's formula with initial radius one, we get an
upper bound for the circular mean in \eqref{tm:time}, namely $C2^{-i}T(r)+O_{y,i}(1)$. On the
other hand, by \eqref{wt:derivative} and $M(r+1)\log(2r/(r+1))\le T(2r)$, we know that the
mean of $\log(1/\rho)$ is $o(T(2r))$. Now we only need to let $r$ tend to infinity and then
let $i$ tend to infinity to get \eqref{tm:radius}. As $1+w\le2/\ell$, we get \eqref{tm:logspeed}.
Integrating in polar coordinates gives the same estimate for the mean over the disc.
\end{proof}

\subsection{The velocity line and normal transport}\label{gr:sec}
Let $y\colon\C\to U^\circ$ be a covering plane. We endow the normal bundle with the metric induced by
$\omega_{\rm chart}$ on the quotient $N=T^{1,0}U^\circ/\mathcal F$ of rank $m=d-1$. Recall that the Bott
derivative of a section $b$ along $V$ is $[V,\widetilde b]\bmod\mathcal F$, where we can take any lifting
$\widetilde b$ of the given section \cite[\S6]{Bot72}. Note that the transverse coordinate vector fields are
parallel with respect to this connection. Hence Bott transport agrees with the differential of the holonomy
map. Since the covering plane is simply connected, we know that $y^*N$ has a parallel holomorphic frame.

We now compare the Bott connection with the Chern connection of the tangent bundle.
To do this, we write $\nabla=d+\Gamma$ in holomorphic coordinates on $W'$ and
let $\theta_e=\partial\log\|e\|^2$. For a local $(1,0)$ vector field $b$, we set
\begin{equation}\label{gr:operator}
 A_e b=\nabla_V b-[V,b]-\theta_e(b)V
      =dV(b)+\Gamma(V)b-\theta_e(b)V,\qquad \mathcal A_z=hA_e .
\end{equation}
Here $dV$ denotes the Jacobian matrix. If we multiply the local frame by
a holomorphic unit $\alpha$, then by $\theta_{\alpha e}=\theta_e+d\log\alpha$
we have $A_{\alpha e}=\alpha A_e$. At the same time, $h$ is replaced
by $h/\alpha$. Hence the form $\mathcal A_z\,dz$ is independent of the
choice of $e$. Note also that by the holomorphy of $V$, both $A_e-dV$
and $\bar\partial A_e$ are $O(|V|)$ on compact subsets of the chart.

On the full flag bundle of $T^{1,0}W'$, we denote by $\Pi_j$ the
orthogonal projection onto the tautological subbundle $S_j$ of rank $j+1$.
We use the convention $\Pi_{-1}=0$ and set $J_j=\Pi_j-\Pi_{j-1}$ and
\begin{equation}\label{gr:flagmetric}
 \Theta_j=(j+1)\omega-c_1(S_j),\qquad
 \Omega_{\rm fl}=2\pi\left(k\omega+\sum_{j=0}^m\Theta_j\right),
 \qquad k=m(m+1)/2 .
\end{equation}
For any $(1,0)$ vector $\zeta$ projecting to $b$, we know from the
holomorphy of the tautological subbundle that $\nabla_\zeta\Pi_j=\mathrm{II}_{S_j}(\zeta)\Pi_j$.
Taking traces in \eqref{pre:subbundle}, we get
\[
 2\pi\Theta_j[\zeta]\ge\|\nabla_\zeta\Pi_j\|_{\rm HS}^2,\qquad
 \Omega_{\rm fl}[\zeta]\ge\|b\|^2+\sum_j\|\nabla_\zeta\Pi_j\|_{\rm HS}^2
\]
where we use the Hilbert--Schmidt norm. The differentials of
the Grassmannian projections separate vertical vectors. Hence
$\Omega_{\rm fl}$ defines a Hermitian norm $\|\cdot\|_{\rm fl}$.

Denote by $\widetilde V$ the vector field on flags induced by the local flow
$\Phi_t$ of $V$ via $d\Phi_t$. On compact subsets of each chart, we have
\begin{equation}\label{gr:chartbound}
 c\|e\|^2\le\|\widetilde V\|_{\rm fl}^2+\sum_j|\tr(J_jA_e)|^2
 \le\|\widetilde V\|_{\rm fl}^2+\|A_e\|_{\rm HS}^2\le\|e\|^2 .
\end{equation}
The upper bound follows directly from the rescaling at the end of \Cref{jets:sec}.
To prove the lower bound, observe that if $\widetilde V=0$, then $V=0$ and $A_e=dV$
preserves the flag. In this case, the eigenvalues are given by $\tr(J_jA_e)$.
The desired estimate now follows from \eqref{tm:elementary} and compactness.

Given a parallel flag $0=P_0\subset\cdots\subset P_m=y^*N$, $\rk P_j=j$, the inverse
images $S_j$ define a map $Y\colon\C\to\mathscr B$ into the bundle of flags beginning with
$L=S_0=\mathcal F$. We identify these flags with the flags of $N$. By Bott transport,
$Y'=h\widetilde V(Y)$ and $Y(x)=u_x$ for normalized $y$
with $u=Y(0)$. We set $v_{\rm fl}=\|Y'\|_{\rm fl}$.

We use the metric induced by $\omega_{\rm chart}$ on $L$ and the
rescaled metric on $\mathcal F$. We set $\phi_0=\log(w/v)=\log(\|e\|/\|V\|)\ge0$,
where the inequality follows from \eqref{gr:chartbound}.
Let $\eta_i$ be a parallel frame of $\det P_i$
for $1\le i\le m$ and set $\eta_0=1$. For any
$1\le i\le m$ and $0\le j\le m$, we define
\begin{equation}\label{gr:fields}
 H_0=-2\partial_z\phi_0,\quad H_i=2\partial_z\log\frac{\|\eta_i\|}{\|\eta_{i-1}\|},
 \quad \xi_j=\pi^{-1}\partial_{\bar z}H_j\,dA,\quad b_j=[\xi_j].
\end{equation}
Note that $\eta_i/\eta_{i-1}$ is a parallel frame of $P_i/P_{i-1}=S_i/S_{i-1}$.
Thus, by the curvature formula for line bundles, we have
\[
 \xi_0=-2\ddc\phi_0=c_1(\mathcal F)-c_1(L),\qquad
 \xi_i=-c_1(P_i/P_{i-1})=\Theta_i-\Theta_{i-1}-\omega .
\]
Since $|\xi_0|\le2\omega+\Theta_0$, it follows from \eqref{gr:flagmetric} that
\begin{equation}\label{gr:control}
             |\xi_j|\le2v_{\rm fl}^2\,dA\qquad(0\le j\le m).
\end{equation}
Therefore, the $b_j$ are well defined for any parallel lift $\mathfrak m$
whose mean flag area is finite, i.e.,
$\langle v_{\rm fl}^2dA\rangle=\int_{\mathscr B}(v_{\rm fl}^2/v^2)\,d\mathfrak m<\infty$.

Denote by $\nabla_z$ the pullback Chern derivative. By \eqref{gr:operator},
$\nabla_z-\mathcal A_z$ maps $V$ to $\theta_e(y')V$ and induces the
Bott derivative on $N$. In particular, each $S_j$ is preserved.
We now compare the induced derivatives on the quotient line bundles
with the corresponding Chern derivatives in the frames $V,\eta_i/\eta_{i-1}$.
Using $H_0=\partial_z\log\|V\|^2-\theta_e(y')$, we obtain
\begin{equation}\label{gr:blocks}
 H_j=\tr(J_j\mathcal A_z),\qquad
 \nabla_z\Pi_j=(1-\Pi_j)\mathcal A_z\Pi_j,\qquad
 \|\nabla_z\Pi_j\|_{\rm HS}\le v_{\rm fl}.
\end{equation}
Multiplying \eqref{gr:chartbound} by $|h|^2$, we get
\begin{equation}\label{gr:pointwise}
 c w^2\le v_{\rm fl}^2+\sum_j|H_j|^2\le w^2 .
\end{equation}

In a flag chart, let $B=(B_j)$ be a holomorphic frame of the pullback
of $T^{1,0}W'$ adapted to $S_\bullet=(S_j)$. Then the matrix
$B(d\Phi_t S_\bullet)^{-1}d\Phi_t B(S_\bullet)$ is upper triangular. Denote
its derivative at zero by $T_B$. It follows from \eqref{gr:operator} that
\begin{equation}\label{gr:triangular}
 T_B=B^{-1}\big(dV B-\widetilde V(B)\big),\qquad
 \mathcal A_z B-hBT_B=\nabla_z B-y'\theta_e(B),
\end{equation}
where $\theta_e(B)=(\theta_e(B_j))_j$ is a row vector. By upper
triangularity, $t_j:=(T_B)_{jj}=\tr(J_jBT_BB^{-1})$. It follows from
\eqref{gr:blocks} that $H_j-ht_j$ is linear in $Y'$ with smooth coefficients.

\subsection{The choice of a parallel flag}\label{fl:sec}

In \Cref{sl:section}, we shall need the inequality $b_0+b_i>0$ for
each $i>0$. To this end, we first prove that $b_0+b_1>0$ for any
parallel lift of finite mean flag area. We then choose such a lift
satisfying $b_1\le\cdots\le b_m$ (see also \cite[Theorem~11.5]{GHX26a}).

\begin{proposition}\label[proposition]{fl:ordered}
The measure $\mathfrak m_0$ in \eqref{co:plaques} admits
a parallel lift to the flag bundle of $N$ whose mean flag
area is finite and for which we have almost everywhere
\begin{equation}\label{fl:strictformula}
                   0\le-b_0<b_1\le\cdots\le b_m .
\end{equation}
\end{proposition}
\begin{proof}
\proofstep{1}{The first normal line}
In this step the parallel lift can be chosen arbitrarily, provided its mean flag
area is finite. Let $f=\pi_X y$. As $f'\wedge d\pi_X$ vanishes on $L$, it gives
rise to a map $s\colon P_1=S_1/L\to f^*\bigwedge^2T^{1,0}X$. We use the fact that
$d\pi_X|_{\mathcal F}\ne0$ to choose a flow box in $G$ in which
$\pi_X(x,\zeta)=(x,F(x,\zeta))$. By Bott transport, we can arrange the transverse coordinates
in such a way that $\eta_1=\partial_{\zeta_1}\bmod L$ along the plaque $\zeta=0$.
Suppose now that $s\equiv0$. Then $\partial_{\zeta_1}F(x,0)\equiv0$. As $\iota$
is an isomorphism over $\pi_X(G)$, the variation also vanishes in $X_0$.
Differentiating with respect to $x$ as in the graph formula in \Cref{pl:degrees}
would give $d\mu(\partial_{\zeta_1})=0$, which is impossible on $G$.

Since $f$ is Zariski dense in $W\not\subset Z_\varphi$, we can take
$P=s$, $D=P_1$ and $q=Q=1$ in \eqref{pl:direct}. Taking orthogonal lifts
of unit vectors in $P_1$, we obtain $\|s\|_X\le Cv=Cwe^{-\phi_0}$. Thus
\begin{align}
 \ddc(-2\phi_0)&=\xi_0, & -2\phi_0&\le0,\label{gr:zeroMean}\\
 \ddc(\log\|s\|_X^2+2\phi_0)&\ge c_X f^*\omega_X-\xi_0-\xi_1, &
 \log\|s\|_X^2+2\phi_0&\le C+2\log^+w.\label{fl:positive}
\end{align}
Applying \eqref{pre:jensen} with initial radius one to \eqref{gr:zeroMean}
and \eqref{fl:positive} along $r\in\mathcal R$ and combining the resulting
inequalities with \eqref{ra:doubling}, \eqref{tm:logspeed} and
\eqref{gr:greenmean}, we obtain $b_0\le0$ and $b_0+b_1\ge c_X[f^*\omega_X]>0$.
Here the strict inequality follows from \eqref{ra:means},
since $\pi_X^*\omega_X$ is positive along $\mathcal F$
on $G$ and $\mathfrak m_0$ is concentrated on $G$.

\proofstep{2}{A frame orthonormal on the boundary}
In \textbf{Steps~2--4}, we let $t\to\infty$ in $\mathcal R$ on a base plane as in
\Cref{ra:ratio} and set $r=t+1$. We first estimate the growth of $\det P_j$ from
below, uniformly with respect to the initial flag. In a parallel frame of $y^*N$,
let $h_\Phi=e^\Phi h_N$, where $h_N$ denotes the normal metric and $\Phi$ is a
smooth real-valued function in a neighbourhood of $\overline D_r$ satisfying
\[
 \ddc\Phi=\Omega_0:=2\omega+(2/m)\Theta_0\ge2\omega .
\]
On $\partial D_r$, we have $h_\Phi^{1/2}=\mathcal U_r R^{-1}$ by
\cite[Theorem~8.1.1]{PS86} after rescaling to $\T$. Here $\mathcal U_r$
is unitary and $R=(R_1,\ldots,R_m)$ is a holomorphic frame which
is smooth up to the boundary and satisfies $R^*h_\Phi R=I$ there.
Making a constant unitary change of frame, we may assume that the
$R_i(0)$ are mutually orthogonal with respect to $h_\Phi(0)$ and have
lengths $s_1\ge\cdots\ge s_m$. It follows that
$c_{j,r}:=-T(r)^{-1}\log(s_1\cdots s_j)$ is convex in $0\le j\le m$ and $c_{0,r}=0$.

For any given parallel flag, we choose $\eta_j$ in such a way that $\|\eta_j\|_{h_\Phi(0)}=1$.
Note that if we take the Euclidean metric on the domain and $h_\Phi(0)$ on the range, then
we have $\|\bigwedge^j R(0)\|=s_1\cdots s_j$ for the operator norm. Applying the submean
inequality to $\log\|(\bigwedge^j R)^{-1}\eta_j\|$ and then using Jensen's formula, we get
\begin{equation}\label{fl:sv}
 c_{j,r}T(r)\le\av_{|q|=r}\log\|\eta_j\|_{h_\Phi(q)}
 =\int_{D_r}\log\frac r{|q|}
       \left(j\Omega_0+\sum_{i=1}^j\xi_i\right).
\end{equation}
Let us consider in particular the case $j=m$. In this case the form in parentheses
is $m\omega+\Theta_m+\Theta_0\le(3m+4)\omega-2\ddc\phi_0$. Here we have used
the inequality $\Theta_m\le2(m+1)\omega$ and the identity
$\Theta_0=\omega-c_1(\mathcal F)-2\ddc\phi_0$. Thus we get $c_{m,r}\le3m+4+\phi_0(0)/T(r)$.

For any $p,q\in D_r$, we define a flag $Y(p,q)$ over $y(p)$ by taking, in the parallel
frame, $P_j(p,q)=\operatorname{span}\{R_1(q),\ldots,R_j(q)\}$. We denote by
$S_j(p,q)$ the inverse images of these subspaces in $T^{1,0}_{y(p)}U^\circ$ and put
\[
\Psi(p,q)=\sum_{j=1}^m\log\|R_1(q)\wedge\cdots\wedge R_j(q)\|_{h_\Phi(p)}^2 .
\]
Recall that $\det S_j=L\otimes\det P_j$ and $2k/m=m+1$. Applying the curvature
formula for line bundles to the terms in the above sum, we get on the bidisc
\begin{equation}\label{fl:trace}
 \ddc\Psi=\sum_{j=1}^m\big(j\Omega_0+c_1(L)-c_1(S_j)\big)
         =k\omega+\sum_{j=0}^m\Theta_j=Y^*\Omega_{\rm fl}/(2\pi).
\end{equation}
We first restrict the plurisubharmonic function $\Psi$ to the diagonal. Since
$\Psi(q,q)=0$ on $\partial D_r$, the maximum principle implies that $\Psi(q,q)\le0$
for all points of $D_r$. We next fix $q$, so that the flag $Y(\cdot,q)$ is
parallel. With the notation $v_{\rm fl}=\|\partial_pY\|_{\rm fl}$, the
formulas \eqref{gr:fields}, \eqref{gr:pointwise} and \eqref{fl:trace} give
\begin{equation}\label{fl:area}
 \mathscr L_p\Psi=v_{\rm fl}^2\ge v^2,\qquad
 |\partial_p(\Psi-k\Phi)|=\left|\sum_{i=1}^m(m-i+1)H_i\right|\le kw .
\end{equation}

\proofstep{3}{Testing the projection and harmonicity}
Set $\mathcal E=\|\widetilde V\|_{\rm fl}^2/\|V\|^2$ on $\mathscr B$. Then
$\mathcal E=v_{\rm fl}^2/v^2\ge1$ along any parallel flag. By \Cref{ra:sec}, for a
finite positive measure $\lambda$ to be a parallel lift, it suffices to show that
\[
 \int_{\mathscr B}F\,d\lambda=\int_{U^\circ}\chi\,d\mathfrak m_0,\qquad
 F=\chi\circ\varpi-\pi\ddc a/\omega
\]
for any real-valued $\chi\in C_c^\infty(U^\circ)$ and
$a\in C_c^\infty(\mathscr B)$, where $\ddc$ acts along parallel flags.
We claim that for each such pair, on almost every base plane we have
\begin{equation}\label{fl:test}
 F<\mathcal E\ \text{on }\mathscr B\quad\Longrightarrow\quad
 [\chi\omega]\le\pi\liminf_t\sum_{j=1}^m c_{j,r}.
\end{equation}

Assume that $F<\mathcal E$ and put $J=\Psi+a\circ Y$ and $K=\supp\chi\cup\varpi(\supp a)$.
By compactness we have, in a neighbourhood of $y^{-1}K$, the estimate $v_{\rm fl}\le w\le Cv$.
We can therefore use \eqref{fl:area} to get $|\partial_p(J-k\Phi)|\le Cv$ uniformly
in $q,r$. Note that $\mathcal E\ge1$ and that the support of $F$ is compact.
Thus we may take $\epsilon=C^{-2}\inf_{\mathscr B}(\mathcal E-F)>0$. For each
holomorphic function $g$ on $D_r$ normalized by $\|g\|_{L^2(D_r)}=1$, define
\[
 I_g(p)=\int_{D_r}|g(q)|^2e^{-\epsilon J(p,q)}dA_q,\qquad
 A(p)=\epsilon^{-1}\log\sup_g\frac{\pi r^2|g(p)|^2}{I_g(p)} .
\]
Since $J$ is continuous on the closed bidisc, we know that the functions $I_g$ are
equicontinuous and have a common positive lower bound. By Cauchy's estimates and
by taking a constant as test function, we see that $A$ is finite and continuous.

We first work in a neighbourhood of $y^{-1}K$. Applying the inequality $\mathscr L\log b\le(\mathscr L b)/b$
to $b=e^{\epsilon k\Phi}I_g$ and noticing that $\mathscr L_pJ=(\chi\circ y+(\mathcal E-F)\circ Y)v^2$, we get
\begin{equation}\label{fl:epsilon}
 -\epsilon^{-1}\mathscr L\log I_g\ge
 \inf_{q\in D_r}\big(\mathscr L_pJ-\epsilon|\partial_p(J-k\Phi)|^2\big)
 \ge(\chi\circ y)v^2 .
\end{equation}
To pass from \eqref{fl:epsilon} to the supremum, we use the subharmonicity
of $\log|g|^2$. In fact, after subtracting a local potential of
$(\chi\circ y)v^2$, we can take the supremum in the submean inequality. In
this way, we get $\mathscr L A\ge(\chi\circ y)v^2$ in the sense of
distributions. Outside $y^{-1}K$ we only need to apply \cite[Theorem~1.1]{Ber06}
to the Bergman kernel with weight $\epsilon\Psi(p,q)$ and take $q=p$.
It remains to estimate the value at zero. To do this, we let $p=0$ and replace $J(0,q)$ by
$\Psi(0,\tau q)$. By the same theorem, we get a subharmonic function of $\tau\in\Disc$ which
is continuous up to the boundary. Its value at the origin is $\Psi(0,0)$ by the mean value
property. For $|\tau|=1$, the function is bounded above by $A(0)+\|a\|_\infty$, as we
see by a rotation of the variable $q$. We conclude that $A(0)\ge\Psi(0,0)-\|a\|_\infty$.

For $|p|=t$, put $D=D(p,\ell(p))\subset D_r$. Take any $q\in D$. Integrating
\eqref{fl:area} from $q$ to $p$ with $R(q)$ fixed and using \eqref{tm:radius}
and the fact that $\Psi(q,q)\le0$, we get $\Psi(p,q)\le2k+k(\Phi(p)-\Phi(q))$.
By the concavity of $\log$ and the subharmonicity
of both $\log|g|^2$ and $\Phi$, we have
\[
 A(p)-\frac2\epsilon\log\frac r{\ell(p)}
 \le\av_D J(p,\cdot)\le2k+\|a\|_\infty.
\]
Thus $\av_{|p|=t}\max\{A,0\}=o(T(t))$ by \eqref{tm:radius} and
\eqref{ra:doubling}. Since $\Psi(0,0)=-2T(r)\sum_j c_{j,r}$ and $T(r)/T(t)\to1$,
Jensen's formula together with \eqref{gr:greenmean} gives \eqref{fl:test}.

\proofstep{4}{The parallel lift}
Let $B_*=\sup_{F<\mathcal E}\int_{U^\circ}\chi\,d\mathfrak m_0$.
Taking $a=0$, we see that $B_*>0$. Moreover, by convexity, we have
$c_{j,r}\le(j/m)c_{m,r}$. Combining \eqref{fl:test} and
\eqref{ra:means}, we get $B_*\le\pi(k/m)(3m+4)\mathfrak m_0(U^\circ)$.

Since $\varpi$ is proper, we have $F/\mathcal E\in C_c(\mathscr B,\R)$. By scaling,
the functional $F/\mathcal E\mapsto\int_{U^\circ}\chi\,d\mathfrak m_0$ is bounded
above by $B_*\max\{0,\sup(F/\mathcal E)\}$. Considering both signs when $F=0$, we see
that this functional is well defined. By the Hahn--Banach theorem, it extends to
$C_c(\mathscr B,\R)$ with the same bound. The extension is positive and has norm
at most $B_*$. By the Riesz representation theorem and \textbf{Step~3}, the
representing measure is $\mathcal E\,d\lambda$ for some parallel lift $\lambda$.

By \eqref{gr:flagmetric}, $\Omega_0$ has finite absolute mean with respect
to this lift. It follows from \eqref{fl:sv} and \eqref{gr:greenmean} that
$\limsup_t c_{j,r}\le d_j:=j[\Omega_0]+\sum_{i=1}^j b_i$, where $d_0=0$.
Choose a sequence of test pairs $(\chi_n,a_n)$ such that
$F_n<\mathcal E$ and $\int\chi_n\,d\mathfrak m_0\to B_*$. Combining
\eqref{fl:test} and \eqref{fl:trace}, we obtain almost everywhere
\[
 \sup_n[\chi_n\omega]\circ\varpi\le\pi\liminf_t\sum_{j=1}^m c_{j,r}
 \le\pi\sum_{j=1}^m d_j=[v_{\rm fl}^2dA].
\]
Since $\varpi_*\lambda=\mathfrak m_0$, it follows from \eqref{ra:means} that
the integral of the left-hand side is at least $B_*$, whereas that of the
right-hand side is at most $B_*$. Hence equality holds almost everywhere.
Since $\limsup_t c_{j,r}\le d_j$ for each $j$, we conclude that
$c_{j,r}\to d_j$. By convexity in $j$, we obtain $b_j\le b_{j+1}$.
\end{proof}

\section{The order of the area on a covering plane}\label{sl:section}

\subsection{The upper bound}\label{ra:signed}

Fix the parallel lift $\mathfrak m$ given by \Cref{fl:ordered}.
For $u\in\mathscr B$, set $M(r)=\omega_u(D_r)$ as in
\Cref{ra:ratio}. The upper order $\rho:=\limsup_{r\to\infty}\log M(r)/\log r$
is invariant under affine changes of coordinates.
We say that a form $F\,dz$ is intrinsic if it depends measurably on $u$
and its coefficient transforms into $cF(x+c\zeta)$ under the change of
coordinates $z=x+c\zeta$ for any $x\in\C$ and $c\in\C\setminus\{0\}$.
For a locally finite complex measure $\lambda$, we denote by
$|\lambda|$ its total variation measure and set $\|\lambda\|=|\lambda|(\C)$.
If $\int_{|\zeta|>1}|\zeta|^{-1}d|\lambda|(\zeta)<\infty$,
the Cauchy integral is locally integrable and is given by
\begin{equation}\label{gr:cauchy}
 \mathcal C\lambda(z):=\int_\C\frac{d\lambda(\zeta)}{z-\zeta},
 \qquad \partial_{\bar z}\mathcal C\lambda=\pi\lambda
\end{equation}
where the second equality holds in the sense of distributions.

By \eqref{gr:liminf}, we have $M(R)=O(R^2)$ along a sequence
$R\to\infty$. We now use $b_1>0$ to estimate $M$ at intermediate radii.

\begin{proposition}\label[proposition]{gr:order}
On almost every covering plane, the upper order
$\rho$ of the area $M(r)$ does not exceed two.
\end{proposition}
\begin{proof}
It follows from \eqref{gr:fields}, \eqref{gr:control}, \eqref{gr:pointwise} and
\Cref{fl:ordered} that $H=H_1$ and $\xi=\xi_1$ satisfy $\partial_{\bar z}H\,dA=\pi\xi$
and $|H|\le w$. Moreover, $\xi$ has finite absolute mean and $[\xi]=b_1>0$.
Throughout \Crefrange{sl:section}{se:section}, we fix a radial
function $\psi\in C_c^\infty(D_2)$ which is identically one
on $D_1$ and satisfies $0\le\psi\le1$ and $|\nabla\psi|\le2$.

Let $q(t)=1+\log(1+t)$ and $\eta(t)=1-q(t)/q(3t)$ for $t\ge0$.
Note that $\eta$ is Lipschitz and is positive for $t>0$. We set
\[
 Q_x(r):=(\omega+|\xi|)(D(x,6r))+\av_{D(x,6r)}\log(1+r|H|).
\]
For $B\ge2$ and $r=|x|>0$, consider the integral
\begin{equation}\label{gr:test}
 I_B(u):=\int_{Q_x(r)\le B}
 \eta\left(\frac1B\left|xH(0)+\int_\C\psi(z/(2r))\,d\xi(z)\right|\right)
 \frac{d\omega(x)}{r^2}.
\end{equation}
In applying \eqref{ra:swap} we write $x'=-x/\tau_x$ and
indicate the marked point by a superscript. In this notation,
$Q^{u_x}_{x'}(|x'|)=Q^u_0(r)$ and $x'H^{u_x}(0)=-xH^u(x)$.
Since $|x'|=rv(x)$, the weight occurring in $\int_{\mathscr B}I_B\,d\mathfrak m$
reduces to $d\omega_u(x)/|x'|^2=dA_x/r^2$ on the set $Q_0(r)\le B$. The function
$Q_0$ is continuous with limits $0$ and $\infty$. By a dilation we can thus take the
largest admissible radius to be one. Put $\lambda=\xi|_{D_6}/B$. We have $\|\lambda\|\le1$,
and the difference $h=H/B-\mathcal C\lambda$ is holomorphic in $D_6$. Using the
fact that the cutoff is radial, we can write the argument of $\eta$ in the form
\[
 \frac1B\left|-xH(x)+\int_\C\psi((z-x)/(2r))\,d\xi(z)\right|
 =\left|-xh(x)+\int_\C K(z/x)\,d\lambda(z)\right|,
\]
where $K(s)=\psi((s-1)/2)-1/(1-s)$. Note that $K$ vanishes at the origin, has a simple
pole at one and is $O(1/|s|)$ at infinity. In particular, $\int_\C|K(s)|\,dA_s/|s|^2<\infty$.
Now we use the Lipschitz estimate and apply Fubini's theorem with $s=z/x$. We
see that replacing the integrand by $\eta(r|h|)$ changes the integral by $O(1)$.

To estimate the integral so obtained, we set $D(r)=\max_{|z|=r}q(3r|h|)$ for $0<r\le1$. By the
submean inequality, the equality $Q_0(1)=B$ and the local integrability of $1/z$, we know that
$D(1)\le CB$. We apply Poisson's inequality to $q(r|h|)$ at a point of $|z|=r/3$ where the function
takes its maximum value $D(r/3)$. Note that on $\partial D_r$ the function is bounded above by
$D(r)(1-\eta(r|h|))$ and that the normalized Poisson kernel is at least $1/2$. Hence we have
\[
 \av_{\partial D_r}\eta(r|h|)\le2(1-D(r/3)/D(r))\le2\log(D(r)/D(r/3)).
\]
We integrate the last inequality, making use of the monotonicity of $D$ and the equality $D(0+)=1$.
Integration with respect to $dr/r$ gives the upper bound $2\int_{1/3}^1\log D(r)\,dr/r\le2\log3\log D(1)$.
This proves that $\int_{\mathscr B}I_B\,d\mathfrak m\le C\log B$. Finally, we sum $I_B/\log^3B$ over
dyadic $B\ge2$ to obtain $I_B=O_{\mathfrak p}(\log^3B)$ for all such $B$ on almost every plane.

Suppose that $2<a<\rho$. For the radii in \eqref{gr:liminf} with $M(R)=O(R^2)$, let $t$ be a point where $M(s)/s^a$ attains its
maximum on $[1,R]$. By the definition of the upper order, this maximum tends to infinity. Thus $t\to\infty$ and eventually
$t^a\le A:=M(t)\le M(R)$. It follows that $t=o(R)$ and $M(s)\le(s/t)^a A$ on $[1,16t]$. In particular, $M(16t)+T(16t)=O_a(A)$.

For $t/2<r=|x|<t$, we know that $Q_x(r)\le C_0A$ by \eqref{gr:max} and
\eqref{tm:logspeed}. Here we have used the facts that $D(x,6r)\subset D_{8t}$,
$(8t/(6r))^2<8$ and $\log(1+r|H|)\le\log(1+t)+\log(1+w)$.
Choose the smallest dyadic $B\ge C_0A$. Since $\psi(z/(2r))=1$ on $D_t$, it follows
from \eqref{ra:ratioeq} at $4r$ that $\int_\C\psi(z/(2r))\,d\xi\ge b_1A-o(A)$.
By \eqref{gr:max} and the fact that $t=o(A)$, the argument of $\eta$ in \eqref{gr:test} lies in a compact
subinterval of $(0,\infty)$. On this subinterval, $\eta$ is bounded below by a positive constant. Since
$M(t/2)\le2^{-a}A$, we get $A^{1-2/a}\le A/t^2\le C_{\mathfrak p,a}I_B=O_{\mathfrak p,a}(\log^3 A)$, a contradiction.
\end{proof}

\subsection{Radial averages and the Cauchy integral}

The equation $\partial_{\bar z}H_j\,dA=\pi\xi_j$ determines $H_j$ only up
to an entire function. To estimate the latter, we regularize the Cauchy
kernel as in \cite[p.~111]{Tol03}. We write $\partial=\partial_z$ and
$\bar\partial=\partial_{\bar z}$, and denote by $*$ convolution on $\C$.
For $t>0$, $F\in L^1_{\rm loc}(\C)$ and $\psi$ as in \Cref{ra:signed}, we set
\begin{equation}\label{gr:radial}
 \vartheta=\frac{\psi(2\,\cdot)}{\int_\C\psi(2z)\,dA(z)},\qquad
 \vartheta_t=t^{-2}\vartheta(\cdot/t),\qquad
 A_tF=F*\vartheta_t,\qquad K_t=A_t(1/z).
\end{equation}
Then $\supp\vartheta\subset D_1$, $\|\vartheta\|_\infty\le4/\pi$ and
$\|\nabla\vartheta\|_\infty\le16/\pi$. By the mean value property, $K_t=1/z$
outside $D_t$. Hence $1/z-K_t$ has compact support. Convolving
$\bar\partial(1/z-K_t)=\pi(\delta_0-\vartheta_t)$ with $F\in C^\infty(\C)$, we obtain
\begin{equation}\label{gr:subtract}
           F-A_tF=(1/z-K_t)*\xi,\qquad \xi=\pi^{-1}\bar\partial F\,dA.
\end{equation}

If $\rho\ge1$, the Cauchy integral of $\xi$ need not converge at infinity. We therefore
subtract from the kernel a polynomial in $z$ of degree $<k$, where $k+1>\rho$.
\par\ifdim\pagegoal<\dimexpr\pagetotal+3\baselineskip\relax\pagebreak[4]\fi

\begin{lemma}\label[lemma]{gr:common}
Consider a countable family of smooth intrinsic forms $F\,dz$ satisfying
$|F|\le C_{\mathfrak p}w$ such that the corresponding measures $\xi$ in
\eqref{gr:subtract} have finite absolute mean. Then on almost every plane,
for $k=0,1,2$ satisfying $\rho<k+1$, the following assertions hold.

\textup{(i)} If $k=0$, then $F=J+\mathcal C\xi$ for some constant
$J$. Set $J=0$ if $k>0$. For any $\max(k,\rho)<\alpha<k+1$, we have
$\av_{D_t}|F-J|=O_{\mathfrak p,\alpha}(t^{\alpha-1})$ for $t\ge1$.

\textup{(ii)} Let $R\to\infty$, $B=B(R)>0$ and $\mu_R=\omega(R\,\cdot)/B$.
Suppose that the estimates $\mu_R(D_t)\le Ct^s$ for $t\ge1$
with $s<k+1$ and, if $k=2$, $\mu_R(D_t)\le Ct^a$ for $0<t\le1$
with $a>1$ hold uniformly. For $k=0,1,2$, respectively, set
\[
       P_RF=0,\qquad P_RF=(A_RF)(0),\qquad
       (P_RF)(z)=F(0)+z(\partial A_RF)(0).
\]
Then there exist functions $G_R$ independent of
$F$ and bounded in $L^1_{\rm loc}(\C)$ such that
\begin{equation}\label{gr:kernel-limit}
 \frac R B (F-J-P_RF)(R\,\cdot)=[\xi]G_R+o(1)
                     \quad\text{in }L^1_{\rm loc}.
\end{equation}
If $\mu_R\to\mu$ vaguely, then $G_R\to G$ in $L^1_{\rm loc}$ and
$\bar\partial G=\pi\mu$. In the case $k=0$, we have $G_R=\mathcal C\mu_R$
and $G=\mathcal C\mu$. If $k=2$, then $RF(0)/B\to0$.
\end{lemma}
\begin{proof}
Let $e_\zeta(z)=1/(z-\zeta)$ and set
\[
 E_\zeta=(1-P_1)e_\zeta,\qquad W\lambda=\int_\C E_\zeta\,d\lambda(\zeta),
\]
where we exclude $\zeta=0$ in the case $k=2$. To estimate the mean, we split the integral over
the disc at $|z-\zeta|=t$. In this way we get $\av_{D_t}|e_\zeta|\le3/t$. For $|\zeta|>2t$ the
mean is even bounded by $2/|\zeta|$. Now by radiality we know that for $|\zeta|>1$,
$E_\zeta=(z/\zeta)^ke_\zeta$ holds. We thus get $\av_{D_t}|E_\zeta|\le6t^{\alpha-1}/|\zeta|^\alpha$
for any $t\ge1$ and $k<\alpha\le k+1$. Near zero, among the coefficients of $P_1e_\zeta$, only
$-1/\zeta$ is unbounded and this occurs for $k=2$. Hence $\av_{D_t}|W\xi|=O_{\mathfrak p,\alpha}(t^{\alpha-1})$
for $\alpha$ as in \textup{(i)}, by the smoothness of $\xi$ and the estimate \eqref{gr:max}.

Since $\bar\partial W\xi=\pi\xi$, we know that $h=F-W\xi$ is an entire function. Under
the change of variables $\tau(z)=x+cz$ with $c\ne0$, we have $c\,e_{\tau(\zeta)}\circ\tau=e_\zeta$.
We claim that $W(\tau^*\xi)=(1-P_1)(c(W\xi)\circ\tau)$. In fact, if we first integrate
over a bounded set, all the polynomial terms cancel, since $P_1$ acts as the identity
on polynomials of degree $<k$. We can then pass to the limit as the tails converge
locally uniformly. In particular, $J=h^{(k)}$ changes to $c^{k+1}J\circ\tau$.

For any $t\in\mathcal R$, by the submean inequality and Cauchy's estimates we get
$\log^+\sup_{D_t}(|J|+|J'|)\le C\av_{D_{4t}}\log(1+|h|)=o(T(t))$. Here we use the
estimate for $W\xi$, \eqref{tm:logspeed} and \eqref{ra:doubling} to get the last equality.
In the case $J\not\equiv0$, we consider the map $[J^{k+2}:(J')^{k+1}]$. The two
homogeneous coordinates have the same weight, so this map is intrinsic. Denote by $\eta$
the pullback of the Fubini--Study form. Note that cancelling the common zeros only
subtracts a nonnegative measure. Thus we have $\eta\le\ddc\log|(J^{k+2},(J')^{k+1})|^2$.
We set $\eta=0$ if $J\equiv0$. Applying Jensen's formula with initial radius one, we get $[\min(\eta,\omega)]=0$ in view of
\eqref{gr:greenmean}. By \eqref{ra:means}, the map is constant on almost every plane on which it is defined. If $J$ were nonconstant,
the ratio of the two homogeneous coordinates would be a nonzero constant. Thus a branch of $J^{-1/(k+1)}$ would have a constant nonzero
derivative and hence would be of the form $az+b$ with $a\ne0$ on a disc where $JJ'\ne0$. This contradicts the fact that $J$ is entire.

We now consider the case $k>0$. For $\alpha$ as in \textup{(i)}, radiality and the preceding
bound on $W\xi$ give $A_tF(x)=Jx^k/k!+O_{\mathfrak p,\alpha}(t^{\alpha-1})$ for $|x|\le t$. If
$\{J\ne0\}$ has positive measure, we may impose the normalization $|J|=1$ there. In particular,
on a set $P$ of positive measure we have $|A_tF(0)|\le t^k/4$ for every $t\ge j$ with a fixed $j$.
By \Cref{ra:ratio}, we can find $u\in P$ and let $|x|\to\infty$ in such a way that $u_x\in P$.
With our choice of normalization, a change of origin involves only a translation and a
rotation. We take $t=|x|$ and compare the above estimate with the one at the new origin.
This would give $1/k!\le1/4+o(1)$, a contradiction. The proof of \textup{(i)} is complete.

We next let $\tau(z)=Rz$. Note that $(P_RF)\circ\tau=P_1(F\circ\tau)$. As
$P_1$ leaves $(h-J)\circ\tau$ unchanged, the expression on the left of
\eqref{gr:kernel-limit} reduces to $W\xi_R$, where $\xi_R=\tau^*\xi/B$. We take
$G_R=W\mu_R$. Recall from \Cref{ra:ratio} that $\xi_R-[\xi]\mu_R\to0$ vaguely.
For the two measures $\xi_R,\mu_R$ we apply the estimate with $\alpha=k+1$. Summing over
dyadic annuli and using \eqref{gr:max}, we get the bound $O_{\mathfrak p}(L^{s-k-1})$ for
the part beyond $L$ in local $L^1$. When $k=2$, we also have to consider small discs. Applying
the estimate for such discs at the reciprocal radius, we get $R/B\le CR^{1-a}/M(1)$. On
the other hand, by \eqref{gr:max} we know that $\lambda(D_t)=O_{\mathfrak p}(t^a)$ for
$\lambda=|\xi_R|+\mu_R$ and $0<t\le1$. Hence, by integration in the radial variable, we have
\[
 \int_{D_\epsilon}\frac{d\lambda(\zeta)}{|\zeta|}
 =\frac{\lambda(D_\epsilon)}{\epsilon}
  +\int_0^\epsilon\frac{\lambda(D_t)}{t^2}\,dt
 =O_{\mathfrak p}(\epsilon^{a-1})\qquad(0<\epsilon\le1).
\]
Suppose that $\mu_R\to\mu$ vaguely. Then the same estimates hold for $\mu$, since
$\mu(D_t)\le\liminf_R\mu_R(D_t)$. Outside the regions just considered we only need to note that
$\zeta\mapsto E_\zeta$ is continuous in local $L^1$ by the continuity of translations. Taking
continuous cutoff functions and a partition of unity, we get \textup{(ii)} with $G=W\mu$.
\end{proof}

\subsection{Normalized forms near the singular set}\label{sl:lower}

In order to prove $\rho\ge1$ and the results in \Cref{li:sec}, we shall
construct finitely many forms $G_\alpha\,dz$ with the following
properties. On almost every plane we have $[\pi^{-1}\bar\partial G_\alpha\,dA]=1$
and $\min_\alpha|G_\alpha|/w\to0$ as $v_{\rm fl}/w\to0$. For this
purpose, we write $y'=hV$ as in \Cref{tm:averages}. By \eqref{gr:blocks}
and \eqref{fl:strictformula} we know that $H_\Sigma:=\sum_{j=0}^m H_j=h\tr A_e$
and $b_\Sigma:=\sum_{j=0}^m b_j\ge b_0+b_1>0$.

Let us first consider an isolated zero with $\tr dV\ne0$. We count the
eigenvalues of $dV/\tr dV$ with nonpositive real part, taking into account
their multiplicities. We call the zero marked if there is at most one such
eigenvalue. By algebraicity, all the eigenvalues counted in this way at the
unmarked zeros, together with zero, constitute a finite set $\Theta\subset\Bbbk$.
Recall that we have $A_e=dV$ at a zero. Thus, about each marked zero we can choose an
invariant ball in a chart such that $\tr A_e\ne0$ in the ball and the ball contains no other
zero. We take these balls to be mutually disjoint. In each ball we take a smooth invariant
cutoff function $0\le\chi\le1$ supported in the ball and equal to one near its center. Let
\[
 \widehat H=(1-\sum\chi)H_\Sigma,\qquad
       \beta=[\pi^{-1}\bar\partial\widehat H\,dA].
\]
Note that $w/v$ is bounded on $\supp d\chi$. Thus, by \eqref{gr:operator},
we have $\bar\partial(\chi H_\Sigma)=O(v^2)$. This shows that
$\beta$ is well defined. Now we claim that $\Re\beta\ge b_\Sigma$.

By \eqref{ra:means} we only need to prove the corresponding integral inequality on each invariant set $A$.
Note that the transverse measure associated with $\varpi_*(\mathbf1_A\mathfrak m)$ is dominated by $\nu_0$.
We lift this transverse measure to the chart and denote by $\nu_A$ the measure so obtained divided by the
degree of the covering. As $A_{\alpha e}=\alpha A_e$, we know that the real flow $\Phi_t$ of $V/\tr A_e$ is
equivariant and preserves the free regular locus. In the coordinates on a plaque we have $\dot z=1/H_\Sigma$.

We first show that $\omega\,d\nu_A$-almost every point will leave the ball in
positive time. To do this, we take coordinates $(x,s)$ in the generalized eigenspaces
of $dV/\tr dV$ corresponding to eigenvalues with positive and nonpositive real
parts, respectively. For sufficiently large $T$, $d\Phi_T(0)$ expands $x$ by a factor
of at least four. On the other hand it does not expand $s$, since $\dim_\C s\le1$.
We take the ball so small that $\|d\Phi_T-d\Phi_T(0)\|<1$ in the maximum norm.
Consider two points satisfying $|\Delta x|>|\Delta s|$. Their images under the time map still
satisfy this inequality and the value of $|\Delta x|$ more than doubles. Hence the two points
cannot both stay in the ball under iteration. This shows that the points which never leave the ball
lie on a Lipschitz graph over $s$ of finite two-dimensional Hausdorff measure. In each flow box,
only countably many plaques can meet the graph in positive area, whereas $\nu_A$ has no atoms.

Denote by $E_N$ the set of points which leave the ball by time $N$. Since
this set is disjoint from a neighbourhood of the center, $|H_\Sigma|/v$
is bounded on $E_N$. For sufficiently small $t>0$, we have
$\Phi_t(E_N)\cap\supp\chi\subset E_N$, since short backward segments
starting in $\supp\chi$ stay in the ball. Thus the integral below does not
exceed its value at zero. Pulling the integral back to $E_N$ by holonomy
invariance and using $|H_\Sigma|^2\dot z=\overline{H_\Sigma}$, we obtain
\[
 0\ge\left.\frac d{dt}\right|_{0+}
 \int_{\Phi_t(E_N)}\chi|H_\Sigma|^2\,dA\,d\nu_A
 =2\int_{E_N}\Re\bar\partial(\chi H_\Sigma)\,dA\,d\nu_A .
\]
Now let $N\to\infty$. By the dominated convergence theorem we can pass to the limit in
the integral. Summing over the balls, we get $\Re\beta\ge b_\Sigma$ by \eqref{ra:means}.

We are now in a position to define the desired forms. Let
$\mathcal J=(\{1,\ldots,m\}\times\Theta)\cup\{\Sigma,\widehat\Sigma\}$ and set
\begin{equation}\label{li:list}
 G_{i,\theta}=\frac{H_i-\theta H_\Sigma}{b_i-\theta b_\Sigma},
 \qquad G_\Sigma=\frac{H_\Sigma}{b_\Sigma},\qquad
 G_{\widehat\Sigma}=\frac{\widehat H}{\beta}.
\end{equation}
For simplicity we identify $(i,0)$ with $i$. Note that by $\Re\theta\le0$,
$\Re\beta\ge b_\Sigma$ and \eqref{fl:strictformula}, the real part of each denominator
is at least $b_0+b_1>0$. On each of the invariant sets $\{b_0+b_1\ge1/j\}$, $j\ge1$,
which we shall also consider in \Cref{li:sec}, the reciprocals of these denominators
are bounded and invariant. Hence we know that each $\sigma_\alpha=\pi^{-1}\bar\partial G_\alpha\,dA$
has finite absolute mean and satisfies $[\sigma_\alpha]=1$. We claim that
for some constants $0<\eta<1$ and $C>0$ independent of the plane we have
\begin{equation}\label{li:power}
          \widehat H=0\quad\text{or}\quad
          \min_{\alpha\ne\widehat\Sigma}|G_\alpha|
                  \le C w^{1-\eta}v_{\rm fl}^\eta/(b_0+b_1).
\end{equation}

To prove our claim, we denote by $Z$ the Zariski closure of $\{V\ne0,\ S_0=\C V\}$ in a flag chart. On
$Z\cap\{\widetilde V=0\}$ we have $V=0$ and $T_B=B^{-1}dV B$ by \eqref{gr:triangular}. Assume first that
the zero is not isolated. We show that in this case some $t_i$ with $i>0$ vanishes over the zero. If
this were not the case, $dV$ would induce an isomorphism on the quotient by $S_0$. In coordinates with
$S_0$ as the first axis, the last $m$ components of $V$ would define a smooth curve. The zero being
nonisolated, $V_1$ vanishes on this curve and hence belongs to the ideal generated by the last components.
We would get $|V_1|\le C\sum_{j=2}^d|V_j|$ locally. In particular, $S_0$ could not be a limit of $[V]$.

We next consider an unmarked isolated zero with nonzero trace.
By the choice of the marked zeros, $t_j/\tr T_B$ belongs to
$\Theta$ for at least two indices and one of them satisfies $j>0$.
Taking into account the case $\tr T_B=0$ as well, we know that
$P=\tr T_B\prod_{i=1}^m\prod_{\theta\in\Theta}(t_i-\theta\tr T_B)$
vanishes on $Z\cap\{\widetilde V=0\}$ outside the marked fibres.
Applying the analytic Nullstellensatz on $Z$ and using compactness away from
the neighbourhoods where $\chi=1$, we get $|P|^N\le C\|\widetilde V\|_{\rm fl}$
for some $N\ge2$. Among the $l=1+m\#\Theta$ factors, at least one has modulus
no greater than $|P|^{1/l}$. Thus, by $H_j=ht_j+O(v_{\rm fl})$, we have
$(b_0+b_1)\min_{\alpha\ne\widehat\Sigma}|G_\alpha|
\le |h||P|^{1/l}+Cv_{\rm fl}$.
Now we only need to use $|h|\le Cw$ and $v_{\rm fl}=|h|\|\widetilde V\|_{\rm fl}\le w$
in the above inequality to get \eqref{li:power} with $\eta=1/(Nl)$.

\subsection{The lower bound for the order}

For any $s>\rho$, $x\in\C$ and $r>0$, we let $m_x(r)=\omega(D(x,r))$ and set
\begin{equation}\label{sl:envelope}
  M_x^*(r)=\max_{t\ge r}(r/t)^s m_x(t),\qquad M^*=M_0^* .
\end{equation}
Note that the maximum in the above definition is attained, since
$m_x(t)\le M(t+|x|)=o(t^s)$. If we make the change of coordinates $z=x+c\zeta$
with $c\ne0$, then $M(r),M^*(r)$ are replaced by $m_x(|c|r),M_x^*(|c|r)$,
respectively. Since $m_x$ is strictly increasing, we have
$M_x^*(r)<M_x^*(vr)\le v^s M_x^*(r)$ for any $v>1$. In particular, $M_x^*$ is
continuous. For any $t$ at which the maximum is attained, we know that
$M_x^*(t)=m_x(t)$. Thus the set where equality holds is closed and unbounded. We
call each interval in the complement a gap. On each gap, $M_x^*(r)/r^s$ is constant.

On almost every plane with $\rho<1$, let $s=(1+\rho)/2$. For
$R\to\infty$ such that $M^*(R)\le8M(R)$, we write $M=M(R)$ and define
\begin{equation}\label{sl:scale}
 a=M/R,\qquad \mu_R=\omega(R\,\cdot)/M,\qquad
 G_R=\mathcal C\mu_R .
\end{equation}
In this case $M\to\infty$, $a\to0$ and $\mu_R(D_t)\le8t^s$ for
$t\ge1$. To get the nonzero limits in \eqref{sl:pairlimit}, we shall
estimate $|G_R|$ and $|\partial G_R|$ from below at the same points.
\par\ifdim\pagegoal<\dimexpr\pagetotal+3\baselineskip\relax\pagebreak[4]\fi
\begin{lemma}\label[lemma]{sl:contact}
There is a constant $A=A_s>2$ such that the subset of $K=\{1\le|z|\le A\}$
on which $|G_R|,|\partial G_R|\in[1/A^2,2]$ holds has area
at least $\pi/(16A^2)$ for any $R$ as in \eqref{sl:scale}.
\end{lemma}
\begin{proof}
Let $U(z)=\int_\C\log\big(|z-y|/\max(1,|y|)\big)\,d\mu_R(y)$.
Then $2\partial U=G_R$ and $\Delta U=2\pi\mu_R\ge0$.
For $r=|z|\ge1$, we obtain from the circular mean formula that
$\av_{\partial D_r}U\ge\mu_R(D_1)\log r=\log r$. On the other
hand, using $|z-y|\le r+\max(1,|y|)$ and Fubini's theorem, we
get $U(z)\le r\int_1^\infty\mu_R(D_t)\,dt/(t(t+r))=O_s(r^s)$.

Set $\phi(r)=r/\log A-r^2/A^2$. For any $|\lambda|\le1/(2A)$, the circular
mean of $U-\phi+\Re(\lambda z)$ at $r=\log A$ is at least $\log\log A-1$.
For sufficiently large $A$, this lower bound is greater than the maximum
of the function on $\partial K$ since $s<1$. Thus at any maximum point
in $K$, we have $1/(2A)\le\phi'-|\lambda|\le|\nabla U|=|G_R|\le2$.
Since $D^2U\le D^2\phi$ and $\Delta U\ge0$, the eigenvalues
$\gamma_-\le\gamma_+$ of $D^2U$ satisfy
\[
  2/A^2=-\phi''\le-\gamma_-\le|\partial G_R|
  =(\gamma_+-\gamma_-)/2\le\gamma_+\le\phi'/r\le1 .
\]
At these points, we have $0\le D^2(\phi-U)\le2I$ and the image
under $\nabla(\phi-U)$ contains $D_{1/(2A)}$. The assertion now
follows from the area formula \cite[\S3.3.2, Theorem~1]{EG92}.
\end{proof}

\subsection{Estimates on the annulus}\label{sl:annulus}

Let $K$ be as in \Cref{sl:contact}. We write $H=(H_i)_{i=0}^m$,
$b=(b_i)_{i=0}^m$ and denote by $c=(c_i)_{i=0}^m,\widehat c$ the constants
associated with $H,\widehat H$ in \Cref{gr:common}\textup{(i)} for
$k=0$. Taking $B=M$ in \textup{(ii)}, we obtain in $L^1_{\rm loc}(\C)$
\begin{equation}\label{sl:diag}
       (H(Rz)-c)/a=bG_R(z)+o(1),\qquad
       (\widehat H(Rz)-\widehat c)/a=\beta G_R(z)+o(1).
\end{equation}
Here $\beta$ is as in \Cref{sl:lower} and $c_i=H_i(0)-\mathcal C\xi_i(0)$ is measurable.
Since $c$ transforms as a one-form, we may normalize $|c|=1$ whenever $c\ne0$.

Let $u$ be a regular function over $\Bbbk$ on one of the flag charts chosen
before \Cref{tm:discrete}. On each local lift, we write $u(x)=u(Y(x))$
and use a prime to denote $\partial_x$. We can choose radii as in
\eqref{sl:scale} satisfying $\log M/\log R\to\rho$ such that, in measure on $K$,
\begin{align}
 (R/a)H'(Rz)&=b\,\partial G_R(z)+o(1),\label{sl:der}\\
 |Y'(Rz)|&=o(\sqrt M/R),\qquad |Y''(Rz)|=o(M/R^2),\label{sl:disc}\\
 |u'(Rz)|&=o(a)(|u(Rz)|+R^{-n})\label{sl:log}
\end{align}
for all lifts in each compact part $K'$ of a chart. The choice of the radii is independent
of $u$ and of the integer $n\ge1$. We first prove \eqref{sl:disc} and \eqref{sl:log}.

For $r\to\infty$ such that $\log M(r)/\log r\to\rho$, let $R_0=e^t$ be a
radius at which the maximum in \eqref{sl:envelope} is attained for $x=0$.
Then $N=M(R_0)=M^*(R_0)\ge(R_0/r)^s M(r)$, which implies $\log N/t\to\rho$.
If $N\ge t^2$, which holds eventually when $\rho>0$, we take $\ell=\log A_s$.
Otherwise, we take $\ell=t$ provided that $M^*(R_0^2)\le8N$. If neither choice
is possible, we replace $R_0$ by a maximizing radius $R_1=e^{t_1}$ for
$R_0^2$. Since $r^s/\log^2r$ is eventually increasing, we have
$M(R_1)/t_1^2\ge M^*(R_0^2)/(4t^2)>2N/t^2$. The ratio more than doubles at each
step, so this procedure terminates. In either case, we have $M(2e^{t+\ell})=O_s(N)$.

On $\{\rho<1\}$, the function $M_x^*$ increases from zero to infinity. Indeed,
$m_x(r)=O_x(r^2)$ near zero, $s<2$ and $\omega(\C)=\infty$. Thus we can
define $l_j(x)$ uniquely by the equality $M_x^*(l_j(x))=j$. Put
$\sigma=v_{\rm fl}^2dA$ and $d\gamma_j(x)=d\sigma(x)/(1+m_x(l_j(x)))$. It is
clear from \eqref{sl:envelope} that these densities are intrinsic and measurable.
We define them to be zero elsewhere. As $m_x(l_j(x))\uparrow\infty$, we deduce
from \eqref{ra:means} and \Cref{fl:ordered} that $[\gamma_j]\downarrow0$.

We shall average with respect to area on the cylinder
$I=\{t<\Re\zeta<t+\ell\}$ modulo $2\pi\sqrt{-1}$. Fix $P\ge1$ and let
\[
 d=P\max(\sqrt N,t)/N=o(\ell),\qquad B_i=\exp D(\zeta,8id)\quad(i=1,2).
\]
We remove a strip of width $16d$ from either end of the cylinder and denote the remaining part
by $I'$. If $\zeta\in I'$ and $x\in B_1$, the inclusion of discs gives $m_x(2|x|)\ge N$. In
particular, $l_j(x)\le2j|x|/N$ for any fixed $j$, in view of \eqref{sl:envelope} and $s<1$.
The inclusion $D(x,l_j(x))\subset B_2$ therefore holds eventually, since $Nd\to\infty$. It
follows from the definition of the density that $\sigma(B_1)\le(1+\omega(B_2))\gamma_j(B_1)$.
For a given point, the set of centers for which $x\in B_2$ has area
$O(\min(d,d^2))=O_{P,s}(\ell/N)$ on the cylinder. Here each center is counted
only once. We apply the Cauchy--Schwarz inequality and Fubini's theorem,
and use \eqref{ra:ratioeq} at $2e^{t+\ell}$ with $\psi(2\,\cdot)$ to obtain
\[
 (\av_{I'}\sqrt{\sigma(B_1)})^2
 \le\av_{I'}(1+\omega(B_2))\av_{I'}\gamma_j(B_1)
 \le C_{P,s}([\gamma_j]+o(1)).
\]
We let $t\to\infty$ and subsequently $j\to\infty$. Then
$\sigma(B_1)=o(1)$ except on a set of relative area $o(1)$ in $I$.
We include the two strips removed above in this exceptional set.

At each of the remaining centers, make the change of variables $x=\exp(\zeta+d\tau)$.
Recall that $Y^*\Omega_{\rm fl}=2\sigma$ and that the curvature is bounded.
Applying \Cref{nc:small-area} to the injective discs of radius $\min(1,1/d)$,
we get $\|\partial_\tau Y(x)\|_{\rm fl}=o(1)\max(1,d)$ on $D_5$. We show that
any lift meeting $K'$ on $D_1$ extends to $D_2$ and stays in a fixed compact
subset of the chart, as in the argument preceding \eqref{pre:taylor}. When
$d\le1$, we need only integrate the derivative estimate along line segments.
Now we consider the case $d>1$. Note that on each vertical line in $|\Re\tau|<2$
we can take a segment of one full period $2\pi\sqrt{-1}/d$ lying in $D_5$. Its
image has length $o(1)$. We take a local holomorphic embedding of a quotient
chart around the initial image. Before the first exit from the chart, the mean
of each coordinate over a period is constant, by the holomorphy and periodicity
of the coordinate functions. Hence the images of the segments are all within
$o(1)$ of the initial image. In particular, there is no first exit. As $Y$
takes values in the free locus, we can lift it on the simply connected disc.

On such a lift we write $F(\tau)=u(x)$ and $B=1+\log(1+e^{4nt}|F|^2)=O_{u,n,K'}(t)$.
By Cauchy's inequalities we know that the first two $\tau$-derivatives of $Y(x)$
are uniformly bounded on $D_1$. We next multiply the inequality
$2|\partial_\tau F|^2/(|F|^2+e^{-4nt})\le\mathscr L_\tau(B^2)$ by $\psi$ and
integrate by parts to transfer the Laplacian to the cutoff function. Note that for
holomorphic functions we have $\partial_\tau=d\,x\partial_x$ and
$\partial_\tau^2=d^2(x^2\partial_x^2+x\partial_x)$. Thus, by $d\sqrt N\ge P$ and $dN\ge Pt$, we get
\[
 \av_{\tau\in D_1}\left(\sum_{j=1}^2\frac{|x^jY^{(j)}(x)|^2}{N^j}
       +\frac{|xu'(x)|^2}{N^2(|u(x)|^2+e^{-4nt})}\right)\le C_{u,n,K'}/P^2 .
\]
We now take the maximum of the integrand over all the lifts in $K'$ and truncate it at one.
If there is no such lift, we take the value zero. By Fubini's theorem and the boundedness
of the number of lifts, the mean of this function over $I$ is at most $C_{u,n,K'}/P^2+o(1)$.
Here we have used the fact that a translation by $d\tau$ changes the mean by $O(d/\ell)$,
since only the strips at the two ends contribute and the function is bounded by one.
Letting first $t\to\infty$ and then $P\to\infty$, we see that the mean tends to zero. By
taking compact exhaustions we can enumerate the tests. We add the corresponding truncated
functions with weights $2^{-l}$. The mean of the sum is $o(1)$ by dominated convergence.
We can cover at least half the interval by disjoint subintervals of length $\log A_s$
contained in $[t,t+\ell]$. For one such subinterval $[\log R,\log(RA_s)]$ the mean is
therefore $o(1)$. In the coordinates $x=Rz$ the area element of the cylinder is
$dA(z)/|z|^2$ on $K$. Using $M^*(R)\le8N\le8M$ and $R^{-n}\ge e^{-2nt}$, we obtain the
two estimates \eqref{sl:disc} and \eqref{sl:log}. Observe that when $\ell=\log A_s$,
we have $R=R_0$. When $\rho=0$, any sequence $R\to\infty$ realizes the upper order.

For any two discs $D\Subset D'$ and any functions $F,U$ smooth in a neighbourhood of $\overline{D'}$, we have
\begin{equation}\label{sl:local}
 \|\partial F-\partial^2 U\|_{L^{1/2}(D)}
 \le C_{D,D'}\big(\|F\|_{L^1(D')}+\|U\|_{L^1(D')}+
      \|\bar\partial(F-\partial U)\|_{L^1(D')}\big).
\end{equation}
To see this, we apply \eqref{gr:subtract} to $F-\partial U$ with
$0<t<\operatorname{dist}(D,\partial D')$ and differentiate on
the smaller disc. The derivatives of $\vartheta_t$ and $K_t$ are
bounded. For $\partial(1/z)=-\mathrm{p.v.}\,(1/z^2)$, we apply
\cite[Ch.~II, Theorem~2]{CZ52} with exponent $1/2$ to the density
restricted to $D'$, since the angular factor has mean zero.

Let $K\subset D$ and set $F=(H_i(R\,\cdot)-c_i)/a-b_iG_R$ and $U=(U_{i,n}\circ Y)(R\,\cdot)/M$
as in \eqref{ra:dirichlet} for $\xi_i$. For each fixed $n$, it follows from
\eqref{sl:diag} and the boundedness of $U_{i,n}$ that $F,U\to0$ in $L^1(D')$.
Moreover, by \eqref{sl:disc}, we have $\partial^2 U\to0$ in measure on $K$.
We also have $\|\bar\partial(F-\partial U)\|_{L^1(D')}=O_{\mathfrak p,D'}(4^{-n})$
by \eqref{ra:error}. Letting first $R\to\infty$
and then $n\to\infty$, we obtain \eqref{sl:der}.

\par\ifdim\pagegoal<\dimexpr\pagetotal+6\baselineskip\relax\newpage\fi
\subsection{Two rational functions of the vector field}

\begin{theorem}\label[theorem]{sl:no-slow}
On almost every covering plane, we have $\rho\ge1$.
\end{theorem}
\begin{proof}
Suppose that $\{\rho<1\}$ has positive $\mathfrak m$-measure.
On almost every such covering plane, we choose the radii $R$
as in \Cref{sl:annulus}. By countability and compact exhaustion,
we may pass to a subsequence such that \eqref{sl:diag}--\eqref{sl:log}
hold simultaneously almost everywhere on $K$.
Denote by $E_R$ the set in \Cref{sl:contact}. Applying Fatou's lemma to
$\mathbf1_{K\setminus E_R}$, we see that $\limsup E_R$ has positive area. Fix
a point $z$ in this limsup at which all four estimates hold. By the estimates
on $E_R$, we can pass to a further subsequence with $z\in E_R$ such that
\[
       G_R(z)\to U_1,\qquad \partial G_R(z)\to U_2,\qquad U_1U_2\ne0 .
\]

In \textbf{Steps~1 and~2}, we use only the above estimates and limits at the
point $z$. A ratio of consecutive coefficients and triangular elimination
are also used by Guo, Hou and Xie \cite[(14.2)--(14.3), Lemma~14.4]{GHX26a}.

\proofstep{1}{A ratio of consecutive coefficients}
At $Rz$, by \eqref{sl:diag}--\eqref{sl:disc}, we know that
$(H-c)/a\to bU_1$, $RH'/a\to bU_2$ and $v_{\rm fl}=o(a)$.
Moreover, $\widehat H\ne0$ eventually since $\beta U_1\ne0$.
If $c=0$, then $w=O(a)$ by \eqref{gr:pointwise} and $G_\alpha/a\to U_1$
for each $\alpha\ne\widehat\Sigma$ by \eqref{li:list}. This
contradicts \eqref{li:power}. Hence $c\ne0$ and $w$ is bounded above
and bounded away from zero. We identify $H,b,c$ with the corresponding
diagonal matrices. For any $(m+1)\times(m+1)$ matrix $A$, set
\begin{equation}\label{sl:polynomial}
 \sum_j Q_j(A)t^j=\prod_{\theta\in\Theta}
 \big((t+\tr A)\det(tI+A-\theta(\tr A)I)\big).
\end{equation}
At $A=c$, some but not all of the linear factors in \eqref{sl:polynomial}
vanish at $t=0$, by \eqref{li:power} and $c\ne0$. Denote by $j_0$ the number
of vanishing factors and set $Q=Q_{j_0}$, $q=\deg Q=(m+2)\#\Theta-j_0>0$ and
$\delta=Q_{j_0-1}/Q$. Then $Q(c)\ne0$ and $\delta$ is homogeneous of degree
one with $\delta(c)=0$. Differentiating the vanishing factors, we obtain
\begin{equation}\label{sl:slope}
 b_*:=d\delta_c(b)=\#\Theta\,\mathbf1_{\{\tr c=0\}} b_\Sigma+
       \sum_{\theta\in\Theta}\ \sum_{c_i=\theta\tr c}(b_i-\theta b_\Sigma).
\end{equation}
If $\tr c\ne0$, the sum contains at least one term with $i>0$ and at most
one term with $i=0$. If $\tr c=c_0=0$, then $m\ge2$ and $b_\Sigma>b_1$. Hence
$\Re b_*\ge b_0+b_1>0$ by $\Re\theta\le0$ and \eqref{fl:strictformula}.

Passing to a subsequence, we may assume that the lifts over $Rz$
converge in a compact subset of a flag chart with an adapted algebraic
frame $B$ over $\Bbbk$. Since $w=|h|\|e\|$, $|h|$ is also bounded above
and away from zero. Thus, for $c_j\ne0$, $h=H_j/\tr(J_jA_e)$ is smooth
in $Y$ and linear in $H_j$ near the limit by \eqref{gr:blocks}.

By \eqref{gr:triangular}, we have $B^{-1}(h\,dV)B=hT_B+B^{-1}dB(Y')$.
Since $hT_B$ is upper triangular and $H_i-ht_i$ is linear in $Y'$,
it follows that $Q(h\,dV)\to Q(c)\ne0$. For $P=Q,\delta$, factoring
out $Y'=h\widetilde V(Y)$, we may write $P(h\,dV)-P(H)=L_P(Y,H)Y'$,
where $L_P$ is smooth in $Y$ and holomorphic in $H$.
Consequently, $P(h\,dV)-P(H)=o(a)$ and its derivative is $O(|Y''|+|Y'|^2+|H'||Y'|)=o(a/R)$
by \eqref{sl:der} and \eqref{sl:disc}. For simplicity, we write $\delta$
for $\delta(dV)$. By \eqref{sl:slope} and homogeneity, we obtain
\begin{equation}\label{sl:coefficients}
 Q(h\,dV)\to Q(c),\qquad (Q(h\,dV))'=O(a/R),\qquad
 \frac{h\delta}{a}\to b_* U_1,\qquad
 \frac{(h\delta)'}{a/R}\to b_* U_2 .
\end{equation}
To eliminate $h$, we introduce two rational functions on $W'$ by setting
\begin{equation}\label{sl:pair}
             f=\delta^q/Q(dV),\qquad g=Vf/(qf\delta).
\end{equation}
Along the lift, we have $f=(h\delta)^q/Q(h\,dV)$ and
$f'/f=qh\delta g$. Taking the logarithmic derivative of the
first identity and making use of \eqref{sl:coefficients}, we get
\begin{equation}\label{sl:pairlimit}
       \frac{f}{a^q}\to\frac{(b_* U_1)^q}{Q(c)},\qquad
       Mg=\frac{M(h\delta)'}{(h\delta)^2}+O(a)
                        \to\frac{U_2}{b_* U_1^2}.
\end{equation}

\proofstep{2}{Comparison by residues}
In order to compare $M$ and $R$, we claim that we can find two
relatively prime positive integers $p,d$ such that, along a subsequence,
\begin{equation}\label{sl:power}
                       g^d/f^p\to c_*\in\Bbbk^\times .
\end{equation}
We work in the flag chart of \textbf{Step~1}. For each regular function over $\Bbbk$ whose modulus at the
chosen lifts is eventually bounded below by $R^{-l}$ for some $l>0$, we adjoin its reciprocal. Note that
the localization $\mathscr A$ so obtained can only become larger when we pass to a subsequence. Since the
regular functions are bounded on the compact set, a quotient in $\mathscr A$ is a unit if and only if its
modulus admits such a lower bound. Equivalently, we only need to check this condition for its numerator.
By \eqref{sl:coefficients}--\eqref{sl:pairlimit} we know that the moduli of
$Q(dV),\delta,f,g$ are bounded from below by positive multiples of $1,a,a^q,1/M$,
respectively. For sufficiently large radii we have $1\le M<R$. Hence all
four functions are units in the localization. By the quotient rule,
$D=\widetilde V/\delta$ preserves $\mathscr A$. Let $u$ be any unit. Applying
\eqref{sl:log} to the numerator and the denominator with $n$ greater than the
exponents occurring in both lower bounds, we get $Du/u=u'/(uh\delta)=o(1)$.

After passing to a subsequence, one and the same component of $(Df/f,Dg/g)$ has maximal
modulus at every chosen lift. This modulus is, by \eqref{sl:pair}, at least $|Df/f|=q|g|$.
The component is therefore a unit in the localization. We divide both components by this
unit and obtain a bounded pair $\alpha\in\mathscr A^2$ having one component equal to one.
In this chart, all the lifts lie in $Z^\circ=\{V\ne0,\ S_0=\C V\}$,
which is an open subset of the flag bundle of $T^{1,0}W'/\C V$ over
$\{V\ne0\}$ and is invariant under $\widetilde V$. Since each denominator
is eventually nonzero at the chosen lifts, the elements of $\mathscr A$
restrict to rational functions on $Z^\circ$. We claim that
\begin{equation}\label{sl:residue}
 r:=\alpha_1\,d\log g-\alpha_2\,d\log f=\sum_l e_l\,d\log u_l,\quad
 e_l\in\mathscr A,\quad e_l=o(1),\quad u_l\in\mathscr A^\times .
\end{equation}
By construction, the row $r$ in the base differentials
annihilates $V$. For any such $r=\sum_l a_l\,d\log u_l$ with
bounded $a_l\in\mathscr A$ and $u_l\in\mathscr A^\times$, the row
\[
 \widetilde r:=dr(D,\cdot)=Dr+r\,dV/\delta
       =\sum_l\big((Da_l)d\log u_l-(Du_l/u_l)da_l\big)
\]
also annihilates $V$. The middle equality follows from $d(rV)=0$ on $Z^\circ$,
since $D$ projects to $V/\delta$. For sufficiently large $j$, $a_l+j$ is a
unit. Thus $Da_l=o(1)$ and $da_l=(a_l+j)d\log(a_l+j)$. It follows that
$\widetilde r$ has the form given on the right-hand side of \eqref{sl:residue}.

Set $v=rB$. Then $v_0=0$ and $\widetilde rB=Dv+vT_B/\delta$ by
\eqref{gr:triangular}. Suppose that $v_j=0$ for $j<i$, where $1\le i\le m$.
Passing to a subsequence, we may assume that $|v_i+n|\ge1$ for some
fixed $n=\pm1$. It follows that $\epsilon=Dv_i/(v_i+n)=o(1)$ and
\[
 (\widetilde rB)_i=(t_i/\delta+\epsilon)v_i+n\epsilon,\qquad
 \frac{t_i}{\delta}=\frac{c_i/a+b_iU_1+o(1)}{b_*U_1+o(1)}
\]
by \eqref{sl:diag} and \eqref{sl:coefficients}. Note that $b_i>0$, so the ratio
stays away from zero. Consequently, $(t_i/\delta+\epsilon)^{-1}$ is a bounded
element of $\mathscr A$. We can now subtract $(\widetilde r-n\epsilon(B^{-1})_{i,\cdot})/(t_i/\delta+\epsilon)$
from $r$. This row is of the required form, since $B^{-1}$ is bounded and
we can write $dx_l=(x_l+j)d\log(x_l+j)$ for large $j$. The subtraction
makes $v_i$ vanish and leaves all the preceding zeros unchanged. Repeating
the same procedure for the successive components gives \eqref{sl:residue}.

We now consider the graph of $(\alpha,(e_l),f,g)$ over $\Bbbk$ and take its closure
on a projective compactification of $Z^\circ$, with values in a product of projective
lines. Let $(\alpha_*,0,0,0)$ be a subsequential limit of the above coordinates.
Through an arbitrary point of the fiber over this limit, we take general hyperplane
sections to get a curve. Normalizing a branch of the curve at this point, we get a
disc whose punctured image lies in the open graph on which $f,g,u_l$ are finite and
nonzero. Taking residues in \eqref{sl:residue} at the center of this disc, we have
\[
 \alpha_{1*}\ord_0 g=\alpha_{2*}\ord_0 f.
\]
Note that both orders are positive and that $\alpha_{i*}=1$ for one of the two
indices. Thus we know that $\alpha_*\in\mathbb Q^2$ and we can write
$\alpha_{2*}/\alpha_{1*}=p/d>0$ in lowest terms. We now add $g^d/f^p$ to the above
coordinates and take the graph closure again. For any point of the new fiber, we
can take a disc through this point as before. On this disc we have $d\ord_0g=p\ord_0f$.
Hence the last coordinate takes neither of the values $0,\infty$ on the fiber.
The image of the fiber under the last projection is closed in $\PP^1$ and defined over
$\Bbbk$. Thus it is a finite subset of $\Bbbk^\times$. Passing to a further subsequence,
we get \eqref{sl:power} by compactness. Combining this with \eqref{sl:pairlimit}, we have
\begin{equation}\label{sl:rate}
 \frac M{R^{pq/(d+pq)}}\to L\in(0,\infty),\qquad
 \frac{U_2^d}{U_1^{2d+pq}}=c_*L^{d+pq}b_*^{d+pq} Q(c)^{-p}.
\end{equation}

\proofstep{3}{The area and the limiting period}
Taking logarithms in \eqref{sl:rate} along the sequence realizing the upper order,
we get $\rho=pq/(d+pq)>0$. Put $F(r)=M^*(r)/r^\rho$. Then $\limsup F>0$. Now let us
consider any sequence $R\to\infty$ satisfying $M(R)=M^*(R)$ and $\log M(R)/\log R\to\rho$.
In this case we know that $M(R)\ge(\log R)^2$ eventually. Hence we can take $R_0=R$
in the first case of the preceding subsection, and \eqref{sl:diag}--\eqref{sl:log}
hold at these radii. Applying \textbf{Steps~1 and~2} to this sequence, we see
that $F(R)$ converges to a finite positive number along some subsequence.

Note that $F$ is increasing on every gap. To calculate the limsup we may therefore replace any radius
belonging to a gap by the right endpoint of that gap. If the limsup were infinite, we could choose
a sequence as above such that $F(R)\to\infty$, a contradiction. On the other hand, suppose that
$\liminf F=0$. For any sufficiently large $j$ we take $r>e^j$ with $F(r)>1/j$. Let $R>r$ be the first
radius for which $F(R)=1/j$. By the monotonicity on the gaps, this radius cannot lie in a gap. Thus
$M^*(R)=M(R)$ and $\log M(R)/\log R=\rho-(\log j)/\log R\to\rho$. We again get a contradiction.
Thus $0<\liminf F\le\limsup F<\infty$. For any maximizing radius $v$ in \eqref{sl:envelope} with
$x=0$, we have $(v/r)^{s-\rho}=F(v)/F(r)=O(1)$. Hence $M(Cr)\ge M^*(r)$ for sufficiently large $r$.

With the normalization $|c|=1$, choose a set $P\subset\{\rho<1\}$ of positive
measure on which $M(t)\ge t^\rho/j$ for $t\ge j$ with $j$ fixed. For $u\in P$
as in \Cref{ra:ratio}, we take $R\to\infty$ such that $M=M(R)=M^*(R)$,
$M/R^\rho\to L>0$ and $\mu_R\to\mu$ vaguely. Then $\mu(\overline D_1)\ge1$.
For any $z\in\supp\mu$, we can take $u_x\in P$ such that $x/R\to z$. Fix any
$t>0$. Then $D(x/R,t)\subset D(z,2t)$ for all sufficiently large indices. Since the
change of coordinates consists of a translation and a rotation, we have
\[
 \mu(\overline D(z,2t))\ge\limsup_R m_x(tR)/M\ge t^\rho/(jL).
\]
If every circle $|z|=r$ with $1<r<2$ meets $\supp\mu$, then by taking
$r=1+k/n$, $1\le k<n$ and $t=1/(5n)$, we get pairwise disjoint discs in $D_3$.
Thus $(n-1)t^\rho\le jL\mu(D_3)$, which contradicts the assumption that $\rho<1$.
It follows that on an annulus in $K\setminus\supp\mu$ about some circle $|z|=r$
with $1<r<2$, the function $G=\mathcal C\mu$ is holomorphic and nonconstant, since
\begin{equation}\label{sl:period}
                   \int_{|z|=r}G\,dz=2\pi\sqrt{-1}\mu(D_r)\ne0 .
\end{equation}
By \Cref{gr:common}, $G_R\to G$ in local $L^1$. For any discs $D\Subset D'$
with $\overline{D'}$ contained in this annulus, we have $\mu_R(D')\to0$. Applying
\eqref{sl:local} with $F=G_R-G$ and $U=0$, we get $\partial G_R\to G'$ in measure on $D$.
Passing to a common subsequence, we may assume that both limits and
\eqref{sl:diag}--\eqref{sl:log} hold almost everywhere on $D$. For each such $z$ with
$GG'\ne0$, we apply \eqref{sl:rate} with $(U_1,U_2)=(G(z),G'(z))$. Although the further
subsequence may depend on the point, the limit of the normalized area remains unchanged.
As $q$ is fixed, the relation $p/d=\rho/(q(1-\rho))$ determines the same pair of
coprime integers $p,d$ at every such point. Now \eqref{sl:rate} shows that the
meromorphic function $(G')^d/G^{2d+pq}$ takes its values in the countable set
$(Lb_*)^{d+pq}Q(c)^{-p}\Bbbk^\times$ almost everywhere on $D$. One of these values
must be assumed on a set of positive area. By the identity theorem, the function
has this value throughout the annulus. Taking its logarithmic derivative gives
\[
             \left(-\frac d{pq}\frac{G^2}{G'}\right)'=G .
\]
The derivative on the left is holomorphic throughout the annulus. Hence
$G^2/G'$ cannot have a pole there. The expression in parentheses thus
furnishes a single-valued primitive, in contradiction to \eqref{sl:period}.
\end{proof}

\section{From the order to linear growth}\label{li:sec}

We have seen in \Cref{gr:order,sl:no-slow} that $1\le\rho\le2$ on almost every
covering plane. By varying the center we shall first show that $\rho>1$ is impossible.
We then study the quotient $M(r)/r$ and prove that it tends to a positive limit.
We also give the estimates on sectors which will be used in \Cref{se:section}.

\subsection{The possible orders}

On each of the invariant sets introduced after \eqref{li:list}, set
$n=\lceil\rho\rceil$ and let $a$ be the midpoint of $\max\{n-1,\rho(1-\eta/2)\}$
and $\rho$, where $\eta$ is as in \eqref{li:power}. On any fixed disc, we
have $\|v_{\rm fl}(r\,\cdot)\|_2\le r^{\rho/2-1+o(1)}$ by \eqref{gr:max}.
Applying \Cref{gr:common}\textup{(i)} to the $H_j$ with $k=\lfloor\rho\rfloor$
and letting $\alpha\downarrow\rho$, we obtain $\|w(r\,\cdot)\|_1\le r^{\rho-1+o(1)}$
by \eqref{gr:pointwise}. Since $G_{\widehat\Sigma}=0$ wherever $\widehat H=0$,
it follows from \eqref{li:power} and H\"older's inequality that
\begin{equation}\label{li:min}
  \|\min_{i\in\mathcal J}|G_i(r\,\cdot)|\|_1
   \le r^{\rho(1-\eta/2)-1+o(1)}=o(r^{a-1}).
\end{equation}
We take $s=n+1/2$ in \eqref{sl:envelope}. With $A_r$ as in \eqref{gr:radial}, set
\begin{equation}\label{li:B}
  p_x(r)=M_x^*(r)/r^n,\qquad p=p_0,\qquad
  a_i(x,r)=\partial^{n-1} A_rG_i(x)\quad(i\in\mathcal J).
\end{equation}

We begin with a sequence $r\to\infty$ satisfying $M^*(r)\ge r^a$ and
$M(tr)\le(2t)^aM^*(r)$ for $0<t\le1$. Write $B=r^n b$, where $b=b(r)>0$ and
$p(r)=O(b)$. The estimate $M(tr)\le t^sM^*(r)$ for $t\ge1$ allows us to pass to
a subsequence on which $\omega(r\,\cdot)/B\to\mu$ vaguely and each of the quotients
$a_i(0,r)/b$ converges in $\C\cup\{\infty\}$. Recall that $[\sigma_i]=1$. We
can thus apply \Cref{gr:common}\textup{(ii)} with $k=n$ to get, for every $i$,
\begin{equation}\label{li:common}
 \frac{G_i(rz)-(rz)^{n-1}a_i(0,r)}{r^{n-1}b}
    \longrightarrow G(z)\quad\text{in }L^1_{\rm loc}(\C),\qquad
 \bar\partial G=\pi\mu .
\end{equation}
In the case $n=2$, we have $a>1$, whence $rG_i(0)/B\to0$. We now
compare \eqref{li:min} with \eqref{li:common}. As $r^a=O(B)$, we
obtain $\min_i|G(z)+z^{n-1}a_i(0,r)/b|\to0$ in $L^1_{\rm loc}$.
Since the index set $\mathcal J$ is finite, Fatou's lemma gives
\begin{equation}\label{li:gradient}
 G(z)/z^{n-1}\in S:=\{-\lim (a_i(0,r)/b):i\in\mathcal J\}\cap\C
 \quad\text{a.e.}
\end{equation}

The fact that $\bar\partial G$ is real implies that $\Re(G\,dz)$ is closed on $\C$.
Moreover, this form is locally bounded by \eqref{li:gradient}. We mollify the form and
take primitives normalized at zero. These primitives are locally equi-Lipschitz, and a
locally uniform limit $\phi$ satisfies $d\phi=\Re(G\,dz)$ and $\Delta\phi=2\pi\mu$. Away
from the origin, we can use $\zeta=z^n/n$ as a local coordinate. In this coordinate
$\phi$ is again subharmonic and $2\partial_\zeta\phi=G/z^{n-1}\in S$ almost everywhere.
We can now work on any coordinate disc, or globally in the case $n=1$. By
\cite[Corollary~2 and proof of Lemma~4]{BR02} we know that
$\phi=\max_{\lambda\in\Lambda}(d_\lambda+\Re(\lambda\zeta))$ for some $\Lambda\subseteq S$
and $d_\lambda\in\R$. Away from the origin, integration by parts shows that $\mu$
gives no mass to the vertices and has density $|\lambda-\lambda'|\,|z|^{n-1}/(2\pi)$
with respect to arclength on each edge separating the two slopes $\lambda,\lambda'$.
Note that the edges are straight in the coordinate $\zeta$. Thus $\mu(\partial D_t)=0$
for any $t>0$. Restricting to a ray $z=t\xi$ with $\xi\in\T$, we see that $\phi(t\xi)$
is convex in $t^n/n$ since $\zeta=(t^n/n)\xi^n$. Now by Jensen's formula we get
\begin{equation}\label{li:monotone}
 H(t):=\frac{\mu(D_t)}{t^n}=t^{1-n}\frac d{dt}\av_{|z|=t}\phi(z)
 \quad\text{is nondecreasing}.
\end{equation}

Let $r$ be a point at which $M^*(t)/t^a$ attains its maximum on $(0,L]$. Such a point
exists since, by smoothness and \eqref{sl:envelope}, the quotient tends to zero at the
origin as $a<\min(s,2)$. The maximum tends to infinity with $L$ since $a<\rho$, and
consequently $r\to\infty$. Suppose that $2r\le L$ along a subsequence. Then $M^*(r)=M(r)$,
for the quotient is increasing on each gap. Taking $b=p(r)$ gives $\mu(D_1)=1$. We
would thus have $2^n\le\mu(D_2)\le2^a$ by \eqref{li:monotone} and the maximality of
the quotient, a contradiction. We conclude that $r>L/2$ eventually. In particular,
\begin{equation}\label{li:inward}
 M^*(t)\le(2t/L)^aM^*(L)\quad(0<t\le L),\qquad M^*(L)/L^a\to\infty .
\end{equation}
This shows that, provided $p(r)=O(b)$, we can start with any sequence $r\to\infty$
and extract a subsequence satisfying \eqref{li:common}--\eqref{li:gradient}.
\begin{lemma}\label[lemma]{li:one}
The equality $\rho=1$ holds on almost every covering plane.
\end{lemma}
\begin{proof}
If this were not the case, we could find a set $P\subset\{\rho>1\}$ of
positive measure on which \eqref{li:inward} holds whenever $M^*(L)\ge j$,
with $j$ fixed. Choose $u\in P$ as in \Cref{ra:ratio} and let $R\to\infty$
with $M=M(R)=M^*(R)$. Taking the limit for $b=p(R)$, we get $\mu(D_1)=1$.
For any $z\in\supp\mu\cap D_1$, we can choose $u_x\in P$ with $x/R\to z$.
By the inclusion of discs, $2^{-s}M\le M_x^*(R)\le2^sM$ for all sufficiently
large radii. Hence we can apply \eqref{li:inward} at $u_x$ with $L=Rv(x)$,
where $M^*(L)$ is equal to $M_x^*(R)$. For any fixed $t>0$, we have
$D(Rz,tR)\subset D(x,2tR)$ eventually. Thus, by vague convergence, we obtain
\[
 \mu(D(z,t))\le\liminf_R M_x^*(2tR)/M\le2^s(4t)^a
 \qquad(0<t<1/2).
\]
Since $a>1$, there can be neither an atom at zero nor an
edge away from zero in $D_1$. This contradicts $\mu(D_1)=1$.
\end{proof}

\subsection{Changing the center}\label{li:move}

By \Cref{li:one}, we have $n=1$ and $s=3/2$. It follows from \eqref{li:B} that
$p_x(r)=M_x^*(r)/r$ and $a_i(x,r)=(G_i*\vartheta_r)(x)$.
We set $U_{ij}(x,r)=a_i(x,r)-a_j(x,r)$ for $i,j\in\mathcal J$ and
endow $U=(U_{ij})$ with the maximum norm. We often omit $(0,r)$.
We claim that there is a constant $C=C(u)\ge1$ such that, for all sufficiently large $r$,
\begin{equation}\label{li:dom}
 \min_i |a_i|\le Cp,\qquad
 M^*<16M\quad\Longrightarrow\quad
p/C\le\max_{|a_i|,|a_j|\le Cp}|U_{ij}|\le2Cp .
\end{equation}
Otherwise, there would exist $C_\ell,r_\ell\to\infty$ for which \eqref{li:dom} fails.
By \eqref{li:gradient} with $b=p(r_\ell)$, passing to a
subsequence, we may assume that some $a_i/p$ has a finite limit. If $M^*<16M$ along this subsequence,
then $\mu(\overline D_1)\ge1/16$. Hence $G$ is nonconstant and at least two of the finite
limits are distinct, contradicting the choice of $C_\ell,r_\ell$.

We shall show that, on almost every plane,
\begin{equation}\label{li:nonzero}
 U(0,r)\text{ converges},\qquad p(r)\not\longrightarrow0,\qquad
 p(r)+\max_i|a_i(0,r)|=O(1).
\end{equation}
By means of analytic capacity we shall choose a point $y$ at which the errors in \eqref{ra:dirichlet}
are small for all the radii under consideration. The term in $a_i(y,t)-a_i(y,R)$
which is independent of the index drops out in $U_{ij}(y,t)-U_{ij}(y,R)$.

For $x\in\C$, $t>0$ and a locally finite complex measure $\sigma$
satisfying $\int_{|z|>1}|z|^{-1}d|\sigma|(z)<\infty$, we set
\begin{equation}\label{se:tolsa}
 m_\sigma(x,t):=\max\left\{|(K_t*\sigma)(x)|,\frac{|\sigma|(D(x,t))}{t}\right\},
 \qquad \mathcal M\sigma(x):=\sup_{t>0}m_\sigma(x,t).
\end{equation}
Taking the average over circles in \eqref{gr:radial}, we get
\begin{equation}\label{li:radial}
 zK_t(z)=\int_{|w|<|z|}\vartheta_t(w)\,dA(w),\qquad
 |zK_t(z)|\le\min(1,4|z|^2/t^2),\quad |K_t|\le2/t.
\end{equation}
For any $t>0$, $A\ge2$ and $|x-y|\le At/2$, we have
\begin{equation}\label{li:kcompare}
 m_\sigma(y,t)\le(2A+5)N,\qquad N=\sup_{s\ge At}m_\sigma(x,s).
\end{equation}
In fact, $D(y,t)\subset D(x,At)$. In the difference $(K_t*\sigma)(y)-(K_{At}*\sigma)(x)$,
the integral over $D(x,At)$ is bounded in absolute value by $(2A+2)N$.
On the complement of this disc the difference of the kernels is bounded by
$At/|x-z|^2=\int_{|x-z|}^\infty 2At\,ds/s^3$. Hence the remaining integral is bounded in absolute value by $2N$.

Let $\alpha,\beta$ be two finite complex measures with compact support.
Given a bounded open set $\Omega\subset\C$ and a finite family of locally
finite complex measures $\sigma$ on $\C$, we set $\nu=\sum_\sigma|\sigma|$ and
$E=\bigcup\{D(y,10t):m_{\sigma|_\Omega}(y,t)\ge T \text{ for some }\sigma\}$,
where $y\in\C$, $t>0$ and $T>0$ is fixed.
If $|\alpha|(E^c)=0$ and $\liminf_{s\downarrow0}\Im(K_s*(\alpha+\beta))\ge-L$
on $E^c$ for some $L>0$, then
\begin{equation}\label{li:mass}
 |\alpha(\C)|\le5C_0\left(\frac LT\nu(\Omega)+\|\beta\|\right)
\end{equation}
where $C_0$ is an absolute constant. In fact, by inner regularity, we may assume that
$\supp\alpha\subset E$ by adding to $\beta$ a measure of arbitrarily small total variation.
Outside $E'=E\cup\{\mathcal M\beta>L\}$, we have $w=\mathcal C\alpha=K_s*\alpha$
for sufficiently small $s$. It follows that $\Im w\ge-2L$. Thus $f=w/(w+5\sqrt{-1}L)$ has
modulus $<1$ there and hence on $\PP^1\setminus K$ for some compact subset $K\subset E'$.
Taking the supremum over all holomorphic maps $g\colon\PP^1\setminus K\to\Disc$
satisfying $g(\infty)=0$, we have, by the definition of the analytic capacity $\gamma(K)$,
\[
 \frac{|\alpha(\C)|}{5L}=\left|\lim_{z\to\infty}zf(z)\right|
 \le\gamma(K):=\sup_g\left|\lim_{z\to\infty}zg(z)\right|
 \le C_0\left(\frac{\nu(\Omega)}T+\frac{\|\beta\|}L\right).
\]
To prove the last inequality, we take a positive measure $\lambda_K$ on $K$ as in
\cite[(1.5) and the proofs of Proposition~2.1 and (3.4)]{Tol02}.
Then $\lambda_K(D(x,s))\le s$, the truncated Cauchy operators are uniformly bounded on $L^2(\lambda_K)$,
and $\gamma(K)\le C_1\lambda_K(K)$ by \cite[Theorem~1.1]{Tol03}.
Applying the two weak type estimates in the cited proofs to a finite complex measure $\mu$
and $|\mu|$, respectively, we obtain $\lambda_K\{\mathcal M\mu>a\}\le C_2\|\mu\|/a$ for any $a>0$.
Indeed, by \eqref{li:radial},
\[
 m_\mu(x,t)\le\left|\int_{|x-z|\ge t}\frac{d\mu(z)}{x-z}\right|
                  +2|\mu|(D(x,t))/t .
\]
For rational $s\uparrow t$, we have $\{|x-z|>s\}\downarrow\{|x-z|\ge t\}$
and $D(x,s)\uparrow D(x,t)$. Hence both suprema are Borel measurable.
It follows from \eqref{li:kcompare} with $A=20$ that $E\subset\bigcup_\sigma
\{\mathcal M(\sigma|_\Omega)>T/50\}$. Adding the estimates for $(\mu,a)=(\beta,L)$
and $(\sigma|_\Omega,T/50)$, we see that we may take $C_0=50C_1C_2$.

\begin{proof}[Proof of \eqref{li:nonzero}]
We first claim that if \eqref{li:nonzero} fails on a plane, there is a constant $c>0$ such that
for any integer $L\ge1$ and all sufficiently large $R$ depending on $L$,
\begin{equation}\label{li:failure}
  M^*(R)<16M(R)\quad\Longrightarrow\quad
  \operatorname{osc}_{0<t\le R,\ M^*(t)\ge L} U(0,t)\ge c p(R).
\end{equation}
Otherwise, for any $c>0$ we could fix $L$ and find arbitrarily large $R$ such that
$M^*(R)<16M(R)$ and the oscillation (diameter) is $<cp(R)$. Take $c=1/(2C)$ and fix $t$
such that $M^*(t)\ge L$. Applying \eqref{li:dom} at the outer radius and passing to a subsequence,
we obtain, for a fixed pair of indices,
\[
       0<p(R)/(2C)<|U_{ij}(0,t)|<3Cp(R).
\]
It follows that along this subsequence $p(R)$ is bounded above and bounded away from zero.
By the estimate for the oscillation, $U$ is bounded for all sufficiently large radii. By \eqref{li:dom}, $p$ is bounded
wherever $M=M^*$ and hence for all sufficiently large radii, since $p$ increases on the gaps. Moreover,
$\max_i|a_i|\le Cp+\|U\|$. Letting $c\downarrow0$, we see that $U$ is Cauchy, a contradiction.

Assume that the set of planes on which \eqref{li:nonzero} fails has positive measure.
On a subset of positive measure we can take the same constants $c,C$ and the same
threshold for $M^*$ in \eqref{li:dom}. We now do the same for the other estimate.
For each $L$ we discard at most a fraction $2^{-L-1}$ of the set in order to fix a threshold
$\Lambda_L>L$ for $M^*(R)$ in \eqref{li:failure}. The set $P$ left after all these choices still has positive measure.
In making these choices we need only consider rational radii, in view of continuity, the strict increase of $M^*$ and
the strict inequality $M^*<16M$. We see from \eqref{ra:swap} that on almost every plane we can use both estimates
at almost every center $y$ for which $u_y\in P$.
To see how the estimates change, take at $u_y$ the radius $v(y)t$ in \eqref{sl:envelope}.
The quantities $M,M^*$ then become $m_y(t),M_y^*(t)$, respectively. By radiality, $p,a_i$ become
$p_y(t)/v(y),\tau_y a_i(y,t)$, respectively. The equality $|\tau_y|=1/v(y)$ shows that
we can keep the same constants and the same thresholds for $M^*$.

Write $\theta=[\omega_P]$. The equality $[\sigma_i]=1$ and the invariance of $\theta$ imply that
$[\theta\sigma_i-\omega_P]=0$. We can therefore apply \eqref{ra:dirichlet} to write
\begin{equation}\label{li:decomp}
 \theta\sigma_i=\omega_P+\ddc V_{i,\ell}+e_{i,\ell}\omega,
 \qquad V_{i,\ell}\in C_c^\infty(\mathscr B).
\end{equation}
Fix $u\in P$ such that \eqref{li:dom} and \eqref{li:failure} hold at
almost every $y$ with $u_y\in P$. We further require that \Cref{ra:ratio} hold for
$\omega_P$ and \eqref{ra:error} for every $i\in\mathcal J$. In particular, $0<\theta\le1$.
For each $\ell$, choose an integer $L\ge2^\ell(1+16\max_i\|V_{i,\ell}\|_\infty)$
larger than the threshold in \eqref{li:dom}. We take $R$ such that $M:=M(R/3)=M^*(R/3)>\Lambda_L$
and put $p_*=M/R$. Let $\Omega=D_{2R}$ and $\tau=\psi(3\,\cdot/R)\omega_P$ as in
\Cref{ra:signed}. In the definition of $E$ preceding \eqref{li:mass}, we take $\sigma=4^\ell e_{i,\ell}\omega$,
$i\in\mathcal J$, and $T=2^\ell p_*$. Note that $M(2R)\le6^{3/2}M<15M$.
We apply \eqref{ra:ratioeq} with radius $R$ and test function $\psi(3\,\cdot)$. Combining this with \eqref{ra:error}
for the radius $2R$, we get
\begin{equation}\label{li:bad}
 \|\tau\|\ge\theta M/2,\qquad \nu(\Omega)=O(M)\qquad(\ell\to\infty).
\end{equation}
We may take $C$ larger if necessary so that $C\theta\ge1$. Let $\lambda=\omega_P|_\Omega$.
Note that for $\tau$-almost every $y$ we have $|y|<2R/3$. Comparing the discs with the two centers gives
$M\le m_y(R)\le M_y^*(R)<15M$. Thus we know that \eqref{li:failure} holds at such a point.
We fix one of these points and take $t_0$ satisfying $M_y^*(t_0)=L$. For convenience, we write $q_y(t)=(K_t*\lambda)(y)/\theta$,
$d_i=a_i(y,R)-q_y(R)$ and $d(y)=\operatorname{dist}(y,E^c)$.
We claim that for all such $y$ and all $t$ in
$([t_0,R]\cap(d(y),\infty))\cup\{R\}$ we have the uniform estimate
\begin{equation}\label{li:shift}
   a_i(y,t)=d_i+q_y(t)+o(p_*+p_y(t))\qquad(\ell\to\infty).
\end{equation}
By definition, the error vanishes at $R$. For $t>d(y)$, we have $D(y,t)\not\subset E$,
which implies $m_{\sigma|_\Omega}(y,s)<T$ for $s=t,R$.
Since $(K_t-K_R)(y-\cdot)$ vanishes outside $D(y,R)\subset\Omega$ and
$\|\partial\vartheta_s\|_1\le8/s$, it follows from \eqref{gr:radial}, \eqref{gr:subtract}
and \eqref{li:decomp} that the error is bounded by
$2T/4^\ell+16\|V_{i,\ell}\|_\infty/t\le 2^{-\ell}(2p_*+p_y(t))$
before division by $\theta$.
On this interval we put $F=\max\{p_y,|q_y|/(2C)\}$. Since
$\|\lambda\|\le15M$ and $C\theta\ge1$,
we have $F(R)\le15p_*$. Let us decrease the radius until the function first takes a larger value $b$, say at $t$.
We show that for some index $i$ we have $b/(2C)\le|a_i(y,t)-q_y(t)|\le3Cb$.
If $|q_y|=2Cb$, it suffices to take an index for which $|a_i|\le Cb$, as we may by \eqref{li:dom}.
In the other case, $p_y=b$. We must have $M_y^*=m_y$ at this radius, since $p_y$ increases on each gap.
Now \eqref{li:dom} gives two values of $a_i$, both of modulus at most $Cb$, whose distance
is at least $b/C$. Thus one of the two is at distance at least $b/(2C)$ from $q_y$, as desired.
Taking $\ell$ sufficiently large, we see from \eqref{li:shift} that $|d_i|\in[b/(3C),4Cb]$ for this $i$.
Let us take $b=(16C^2)^kp_*$ for $k=1,2,\ldots$. The intervals just obtained are pairwise disjoint.
In particular, no two of these values attained by $F$ can correspond to the same index $i$. Consequently,
$F\le Bp_*$, where $B=(16C^2)^{1+\#\mathcal J}$.
If $D(y,t_0)\not\subset E$, the common term cancels on subtracting the two equalities in \eqref{li:shift}, giving $U(y,t)=U(y,R)+o(p_*)$
throughout $[t_0,R]$. Such an estimate is incompatible with \eqref{li:failure}, because $p_y(R)\ge p_*$.
We conclude that $D(y,t_0)\subset E$ for $\tau$-almost every $y$. In particular, $\tau(E^c)=0$.

For any $x\notin E$ and $s>0$, set $t=\max(s,\operatorname{dist}(x,\supp\tau))$.
We may choose a point $y\in D(x,2t)$ as above, since $\tau(D(x,2t))>0$.
For $a\ge4t$, we have $x\in D(y,a)$ and hence $a>t_0$. Thus
$m_\lambda(y,a)\le2CBp_*$ by the estimates for $p_y,q_y$ for radii up to $R$
and by $\|\lambda\|\le15M$ for larger radii. Note that $K_s=K_t$ outside $D_t$.
Subtracting $\psi(3x/R)(K_t*\lambda)(x)$ from $(K_t*\tau)(x)$ and using $|\nabla\psi|\le2$,
we obtain from \eqref{li:radial} and \eqref{li:kcompare} with $A=4$
\[
 |(K_s*\tau)(x)|=|(K_t*\tau)(x)|\le |(K_t*\lambda)(x)|+6\|\lambda\|/R
 \le39CBp_*.
\]
Applying \eqref{li:mass} with $(\alpha,\beta,L)=(\tau,0,39CBp_*)$, we obtain
$\theta M/2\le\|\tau\|\le195C_0CB\,2^{-\ell}\nu(\Omega)=o(M)$ by
\eqref{li:bad}. This is a contradiction.
\end{proof}

\par\ifdim\pagegoal<\dimexpr\pagetotal+10\baselineskip\relax\newpage\fi
\subsection{The limit for all radii}\label{li:pass}

In order to prove the convergence for all radii, we make use of the limits of the
differences in \eqref{li:nonzero}. Guo, Hou and Xie
\cite[Theorem~16.1 and \S17.3]{GHX26a} also make use of the finiteness of the set of slopes
and the connectedness of the cluster set in $L^1_{\rm loc}(\C)$.
In \eqref{li:sector}, the limit as $R\to\infty$ is taken in the chosen coordinate.
\begin{proposition}\label[proposition]{li:result}
On almost every covering plane, there are complex numbers $A_i$,
$i\in\mathcal J$, not all equal, and a set $\emptyset\ne I\subset\mathcal J$
such that, setting $P(z)=\max_{j\in I}\Re(-A_jz)$, we have, as $r\to\infty$,
\begin{equation}\label{li:limit}
 M(r)/r\to c=\av_\T P>0,\quad
 \omega(r\,\cdot)/r\to(2\pi)^{-1}\Delta P,\quad
 G_i(r\,\cdot)\to A_i+2\partial_z P\quad\text{in }L^1_{\rm loc}(\C).
\end{equation}
The vague limit of the measures is $c/2$ times the arclength measure on a line
through the origin. In each of the two half-planes the limits of the $G_i$
are constant, at least one being zero and at least one being nonzero.

Moreover, for any $1\le i\le m$, there are an affine
coordinate and an open sector $\mathcal S$ containing $(0,\infty)$
such that, with $E=v_{\rm fl}^2$,
\begin{equation}\label{li:sector}
 H_j(R\,\cdot)\to\lambda_j\ \text{in }L^1_{\rm loc}(\mathcal S),\qquad
 \lambda_i=1,\qquad
 \int_{C\setminus D_1}E\,\frac{dA}{|z|}<\infty .
\end{equation}
Here $0\le j\le m$, the $\lambda_j$ are constants, and $C$ denotes
any closed cone with $C\setminus\{0\}\subset\mathcal S$.
\end{proposition}
\begin{proof}
Set $A_i=\lim_{r\to\infty}U_{i1}(0,r)$.
By \eqref{li:nonzero}, from any sequence $r\to\infty$ we can extract a subsequence
as in \eqref{li:common}--\eqref{li:gradient} with $n=b=1$.
If we add $\Re(z\lim a_1(0,r))$ to $\phi$, we get
$G_i(r\,\cdot)\to A_i+2\partial_z\phi$ in local $L^1$.
Note that the possible slopes are all in $\{-A_i:i\in\mathcal J\}$.
Since the potential vanishes at the origin, only the terms with zero intercept can attain the maximum in a sufficiently small neighbourhood of the origin.
Taking the maximum of these terms, we get $P\le\phi$ for some $I$, with equality near the origin. In particular, $H(0+)=\av_\T P$.

Now we prove the convergence of $f(t)=M(t)/t$. We already know that $f(tr)\to H(t)$ locally
uniformly for $t>0$ along our subsequence, by the monotonicity of $M$ and the continuity of $t\mapsto\mu(D_t)$.
If $f$ does not converge, we can take a number $d$ strictly between the lower and
upper limits of $f$ and different from each of the finitely many possible values of $\av_\T P$.
We choose a sequence $s\to\infty$ with $f(s)\to\limsup f$. For each of its sufficiently large terms, let $r>s$ be the first
point at which the function again takes the value $d$. Taking a subsequence as in \eqref{li:common},
we may further assume that $s/r\to\tau$.
In case $\tau>0$, we get $H(\tau)>d=H(1)$, contrary to \eqref{li:monotone}. Thus we only need to consider $\tau=0$.
In this case, for any fixed $0<t<1$ we eventually have $s<tr<r$, whence $d\le H(t)\le H(1)=d$,
which contradicts $d\ne H(0+)$.

Thus $f(r)\to c>0$ by \eqref{li:nonzero} and the inequality $p(r)\le\sup_{t\ge r}f(t)$.
For each subsequence considered above, $H\equiv c$. Since $P\le\phi$ and the two functions have the same
mean on every circle centered at the origin, we have $\phi=P$. Recalling that $A_1=0$, we see that any cluster point of
$G_1(r\,\cdot)$ in $L^1_{\rm loc}$ can be written as $2\partial_z P$ for one of the finitely
many choices of $P$. But the closure of each tail is compact and connected. These closures decrease,
so their intersection, i.e., the cluster set, is connected. A finite connected set can have at most one point.
This proves \eqref{li:limit}. It remains to describe the measure $\mu=(2\pi)^{-1}\Delta P$.

For this purpose set $a_z=\sup_{t>0}(3ct/4-m_z(t))$. By smoothness and the inclusions between discs with different centers,
$0<a_z\le a_0+3c|z|/4<\infty$. Note that $m_z(t)=M_{u_z}(tv(z))$
and $c(u_z)=c(u)/v(z)$. Substituting in the definition gives $a_z=a_0(u_z)$.
We may thus apply \Cref{ra:ratio} to the sets $\{a_0\le N\}$, $N\in\Z_{>0}$, taking $R_i=B_i=i$.
For almost every $u$ in such a set and any point $z\in\supp\mu$, this gives a sequence of centers for which
$x_i/i\to z$ and $a_{x_i}\le N$. As $P$ is the maximum of finitely many linear forms, $\mu$ is carried by finitely many rays
and has constant density along each of them. Every circle is therefore of $\mu$-measure zero, and we have
$\mu(D(z,t))=\lim_i m_{x_i}(it)/i\ge3ct/4$ for $t>0$.
Taking sufficiently small discs centered at a point of a ray other than the origin, we see that the
density on this ray is at least $3c/8$.
Since the sum of the densities is $c$, there are at most two rays.
The complement of the rays is disconnected, since $\nabla P$ is locally constant
there and $P$ is not linear. Thus the two linear pieces with slopes $-A_j,-A_k$
meet along a line on which the density is $|A_j-A_k|/(2\pi)=c/2$.

For any $1\le i\le m$, we choose the order of $j,k$ so that $\Re((A_i-A_j)/(A_k-A_j))\ge1/2$.
Put $\alpha=1/(b_i(A_i-A_j))$. Since $\Re((A_k-A_j)\alpha)>0$,
we have $G_\ell(\alpha Rz)\to A_\ell-A_j$ in local $L^1$ on a sector containing $(0,\infty)$.
It follows from \eqref{li:list} and $H_0=b_\Sigma G_\Sigma-\sum_{\ell=1}^mH_\ell$
that the limits of $\alpha H_\ell(\alpha Rz)$ are as in \eqref{li:sector}, with $\lambda_i=1$.

In the original coordinate, we have $E(z)/v(z)^2=\mathcal E(u_z)$ and
$m_z(|z|)=M_{u_z}(|-z/\tau_z|)$. It follows from \eqref{ra:swap} that
\begin{equation}\label{li:energy}
 \int_{\mathscr B}\!\int_\C\frac{a_z E(z)}{(a_z+m_z(|z|))^2}\,dA(z)\,d\mathfrak m(u)
    =\langle E\,dA\rangle<\infty
\end{equation}
by $\int_0^\infty a_0\,dM(t)/(a_0+M(t))^2=1$ and \Cref{fl:ordered}.
For any $C$ as in \eqref{li:sector}, choose $\delta>0$ such that
$\operatorname{dist}(\alpha C\cap\T,\supp\mu)>\delta$. By \eqref{li:limit},
we have $m_z(\delta R)=o(R)$ for $z\in\alpha C$, $R=|z|\to\infty$. Hence
$a_z\ge c\delta R/2$ and $a_z+m_z(R)\le a_0+3cR/4+M(2R)=O(R)$.
Applying \eqref{li:energy} on $\alpha C$ and making the change of variables
with density $|\alpha|^2E(\alpha z)$, we obtain \eqref{li:sector}.
\end{proof}

\section{Comparison of neighbouring leaves}\label{se:section}

\subsection{The normalization of time}
In this section we use a common time parameter to compare two neighbouring leaves
(see also \cite[Proposition~18.3 and \S19]{GHX26a}).
Fix $1\le i\le m$ in \eqref{li:sector}. For $y,Y$ as in \Cref{gr:sec}, we put
$w=\|y'_{\mathcal F}\|$ and $E=\|Y'\|_{\rm fl}^2$.
With respect to a local frame $e$ whose image is $V$, write $y'_{\mathcal F}=ge$,
reserving the notation $h$ for the displacement. Then $y'=gV$ and
$\mathcal A_z=gA_e$ by \eqref{gr:operator}.
Note that on the set of flags with $V\in S_0$, both $\widehat E=E/w^2=\|\widetilde V\|_{\rm fl}^2/\|e\|^2$
and the functions $d_j=H_j/g=\tr(J_jA_e)$, $0\le j\le m$, extend smoothly.
Along $Y$, we have $\widehat E=e^{-2\phi_0}\mathcal E$ in view of
$\mathcal E=E/v^2$ and $\phi_0=\log(w/v)$ in \Cref{gr:sec,fl:sec}.
For the $m$ choices in \eqref{li:sector}, we may take the same rational number
$\kappa>0$ sufficiently small so that, for all $j,l$,
\[
 |\lambda_j|\le1/\kappa,\qquad \Re\lambda_j\notin(0,16\kappa),\qquad
 |\lambda_j-\lambda_l|\notin(0,4\kappa).
\]
Fix the set $I_*=\{j:\lambda_j=1\}$. As $\lambda=(\lambda_j)$ varies subject to
the above inequalities, the resulting set of vectors is compact.
Write $d_*$ for the arithmetic mean of the $d_j$ over $j\in I_*$.
We are interested in those flags for which $\widehat E=0$ and $(d_j)\in\C^\times\lambda$
for one of these vectors $\lambda$. At any such flag, $V=0$, the endomorphism $A_e=dV$ leaves the flag invariant and
$d_j=\lambda_jd_i$. In particular, the estimate \eqref{gr:chartbound} gives
$|d_*|=|d_i|\ge\kappa\sqrt{c/(m+1)}\,\|e\|$. This lower bound shows that the set of flags under consideration is compact.

We shall use $L_*(M)$ to denote the arithmetic mean of those eigenvalues of $M$ which belong to $D_*=D(1,\kappa)$,
each eigenvalue being counted according to its multiplicity. We require that $D_*$ contain at least one eigenvalue
and that $\partial D_*$ contain none.
The contour integral formula shows that $L_*$ is holomorphic. Moreover, $L_*(aM)=aL_*(M)$ whenever $a$ is sufficiently close to one.
For $\xi=\alpha e\in\mathcal F$, put $A_\xi=\alpha A_e$.

For fixed $\kappa,I_*$, let $\chi$ be a smooth function supported in a neighbourhood of
the above compact set of flags and equal to one in a smaller neighbourhood.
By \eqref{gr:chartbound} and compactness, we know that $\chi=1$ provided
$\widehat E$ and $\max_j|d_j/d_i-\lambda_j|$ are sufficiently small, uniformly in $\lambda$.
We now put
\begin{equation}\label{se:clock}
 H_*:=gd_*,\qquad \widehat A:=A_e/d_*=\mathcal A_z/H_*,\qquad
 B:=H_*+\chi H_*(L_*(\widehat A)-1),
\end{equation}
where we only use $\widehat A$ near $\supp\chi$. At all other points we set $B=H_*$.
Let us first work on $\supp\chi$. We know that the diagonal entries $d_j/d_*$ of $\widehat A$ in an
adapted unitary frame lie in $D_*$ precisely when $j\in I_*$.
Thus, if we apply $L_*$ to the upper triangular part of the matrix, we get one by the definition of the mean. By \eqref{gr:blocks},
\eqref{gr:flagmetric} and the boundedness of $dL_*$, we then have
$|H_*(L_*(\widehat A)-1)|\le C\sqrt E$ on the support of the cutoff function.
To estimate the derivative, note that in local holomorphic coordinates we have
$H_*\bar\partial\widehat A=\bar\partial\mathcal A_z-\widehat A\bar\partial H_*
=O(E)$ in view of \eqref{gr:operator} and \eqref{gr:control}.
Since we also have $|d\chi|\le C\sqrt E$ along $Y$, the above two estimates give $|\bar\partial B|\le CE$.
To see that $B(R\,\cdot)\to1$ in $L^1_{\rm loc}(\mathcal S)$, we only need to combine
\eqref{li:sector} with the inequality $|B-H_*|\le C\sqrt E$.
When $\chi=1$, we obtain from \eqref{se:clock} and local homogeneity that
\begin{equation}\label{se:lift}
    \xi=\frac{y'_{\mathcal F}}B=\frac{e}{d_* L_*(\widehat A)},
                     \qquad L_*(A_\xi)=1 .
\end{equation}

\subsection{Graphs on one covering plane}
To compare the two leaves, we shall construct paths along which $B$ and the $H_j$
are uniformly close to their respective limits. We first change the origin.
Let $W_r=\{x+\sqrt{-1}y:x\ge0,\ |y|\le rx\}$. Choose $0<r<1/1000$
so small that $W_{32r}\setminus\{0\}\subset\mathcal S$ and set $\eta=r^4$.

Let $\sigma$ range over $128E\,dA$ and
$\sigma_F=\pi^{-1}\bar\partial F\,dA$, $F=B,H_0,\ldots,H_m$,
restricted to $W_{32r}$ and then extended by zero. It follows from \eqref{li:sector}
and the local boundedness of the densities that
$I(z)=\sum_\sigma\int_\C |z-w|^{-1}d|\sigma|(w)$ is continuous.
By the estimate $\av_{D_R}|z-w|^{-1}\le\min(3/R,6/|w|)$ in the proof of
\Cref{gr:common} and the dominated convergence theorem, $I(R\,\cdot)\to0$ in $L^1_{\rm loc}(\C)$. Hence for all sufficiently large $R$, the disc $D(R,rR/4)\subset W_r^\circ$
contains a nonempty open set of points $z_0$ satisfying
\begin{equation}\label{se:tail}
 \Re z_0>1/r,\qquad
 128\int_{W_{8r}}E(z_0+z)\,\frac{dA(z)}{|z|}\le I(z_0)<\eta^4 .
\end{equation}
Here we have used the inclusion $z_0+W_{8r}\subset W_{8r}$.

By \eqref{gr:cauchy}, $F-\mathcal C\sigma_F$ is
holomorphic in $W_{32r}^\circ$. It follows from $|\mathcal C\sigma_F|\le I$,
\eqref{li:sector} and the mean value inequality that
$(F-\mathcal C\sigma_F)(R\,\cdot)\to F_\infty$ locally uniformly in this sector,
where $B_\infty=1$ and $(H_j)_\infty=\lambda_j$.
By the uniform convergence on $W_{8r}\cap\T$, we have
$|F-\mathcal C\sigma_F-F_\infty|\le\eta$ on $z_0+W_{8r}$ provided that $\Re z_0$
is sufficiently large in \eqref{se:tail}.

We now make the translation $z\mapsto z_0+z$
and use the same notation for the translated functions and measures. Then $I(0)<\eta^4$. Set
$O_a=\{\max_\sigma\mathcal M\sigma>a\}$ with $\mathcal M$ as in \eqref{se:tolsa}.
By \eqref{li:radial} we have $|\mathcal C\sigma|\le\mathcal M\sigma\le I$.
Consequently, $O_{\eta^4}$ is disjoint from a neighbourhood of the origin and
\begin{equation}\label{se:mean}
 |F-F_\infty|\le2\eta,\qquad w\ge|H_i|\ge1/2
                   \qquad\text{on }W_{8r}\setminus O_\eta .
\end{equation}
For any such $z$, we have $D(z_0+z,1)\subset W_{32r}$ in the original coordinate.
Hence
$\int_{D(z,1)}Y^*\Omega_{\rm fl}=2\int_{D(z,1)}E\,dA\le\eta/64$.
It follows that $\widehat E\le4E\le\eta/2$ by \Cref{nc:small-area}.

By \eqref{li:radial}, we have $|zK_s(p-z)|\le1+2|p|/s$ and hence
$m_\sigma(p,s)\le(1+2|p|/s)I(0)$. For any $|b|<5r$, we shall construct graphs
$z_b(x)=x+\sqrt{-1}Y_b(x)$ in $W_{6r}\setminus O_\eta$ satisfying
\begin{equation}\label{end:paths}
 |Y_b(x)-bx|\le rx,\qquad |Y_b(x)-Y_b(t)|\le8r|x-t|,\qquad
 Y_c(x)-Y_b(x)\ge(c-b)x
\end{equation}
for $x,t\ge0$ and $b<c<5r$.

In $W_{6r}\cap\{x>0\}$ we allow vertical segments and descents satisfying $dy=-8r|dx|$.
Suppose that there is a polygonal arc $\Gamma$ joining the lower edge to the upper edge
with cost $\int_{\Gamma\setminus O_\eta}(dy)_+/x<10r$.
Removing loops, we complete $\Gamma$ to a simple polygon outside $W_{6r}$.
Set $L=y/x$. Then $dL=(dy-L\,dx)/x$. Since $|L|\le6r$, we obtain
\begin{equation}\label{se:angle}
 \int_\Gamma dL=12r,\qquad dL\le-r|dz|/x\quad\text{whenever }dy<0.
\end{equation}

Fix $\eta/2\le t<\eta$. To each disc $D=D(p,s)$ satisfying $m_\sigma(p,s)\ge t$
for some $\sigma$, we associate a family of squares. Note first that $s\le|p|/1000$. Let $F_t\supset O_\eta$ be the union, over these discs,
of the half-open dyadic squares of side length $<2s$ which meet $7D=D(p,7s)$.
As $t$ increases the union decreases. Keeping only the maximal squares $Q$, we get a partition of
$F_t$. Indeed, the side length of a square cannot exceed $|z|/100$ for any $z\in Q$.

Given a maximal square $Q$ which meets $\Gamma$, we set $x_Q=\inf_Q x$. We denote by $\Omega_Q$
the union of those discs $D$ in the above construction which satisfy $7D\cap Q\ne\varnothing$.
By the maximality of the square, the radius $s$ cannot exceed the side length of $Q$, so that $D\subset D_{2x_Q}$.
We now show that the number of sets containing a given point is bounded. To do this, take any finite family of pairs $(Q,D)$ with $w\in D$.
Let $D(p_*,H)$ be one of the discs with largest radius. We know that each $Q$ meets $D(w,8H)$. We claim that its
side length is at least $H/2$. Otherwise the dyadic parent would have side length $<H$ and would intersect
$D(w,4H)\subset D(p_*,7H)$, which is impossible by maximality. In each $Q$ we can thus take a square of side length $H/2$
contained in $D(w,9H)$. These squares are disjoint. Comparing their areas with that of the disc, we see that at most $324\pi$ sets
$\Omega_Q$ can contain $w$. As $\Omega_Q\subset D_{2x_Q}$, setting $\nu=\sum_\sigma|\sigma|$, we get
$\sum_Q\nu(\Omega_Q)/x_Q\le648\pi I(0)<648\pi\eta^4$.

Now fix $z\in Q\cap F_{t+\theta}$, where $0<\theta<\eta-t$. A square occurring in the definition of
$F_{t+\theta}$ which contains $z$ must lie in $Q$. The disc giving rise to this square satisfies $|z-p|<10s$
and $m_\sigma(p,s)\ge t+\theta$. Increasing the radius, we can find by continuity an $h>s$ such that
$m_\sigma(p,h)=t$. Since $D(p,h)\subset\Omega_Q$ and $K_s=K_h$ outside $D_h$, we have
$\theta\le m_{\sigma|_{\Omega_Q}}(p,s)+m_{\sigma|_{\Omega_Q}}(p,h)$.
Thus $z$ belongs to the exceptional set defined before \eqref{li:mass}
with $\Omega=\Omega_Q$ and $T=\theta/2$.

We claim that for any convex set $P\subset Q\cap W_{6r}$, we have
\begin{equation}\label{se:localized}
 \left|\Im\int_{\Gamma\cap P}K_s(w-z)\,dz\right|\le2\pi
                        \qquad(w\in\C,\ s>0).
\end{equation}
To prove this, recall from \eqref{li:radial} that $\Im(K_s(w-z)\,dz)$ is equal to $-d\arg(z-w)$ multiplied by a
nondecreasing radial function with values in $[0,1]$ away from $w$. The edges through $w$
make no contribution to the integral. Follow almost any ray starting at $w$. By convexity, the crossings of the polygon
which lie in $P$ occur consecutively. We thus have an alternating sum of nondecreasing factors,
whose absolute value is at most one. It suffices now to integrate with respect to the angle.

For each of the three choices $f=1/x,\pm y/x^2$ and each $v>0$, we have a convex set $P=Q\cap W_{6r}\cap\{f>v\}$.
In applying \eqref{li:mass}, we split the measure $dz$ on $\Gamma\cap P$
into its restrictions to $F_{t+\theta}$ and to the complement. For the sum of these two measures we may take
$-2\pi$ as the required lower bound, by \eqref{se:localized}.
Observe that on $Q\cap W_{6r}$ the positive part is given by $f_+=\int_0^{1/x_Q}\mathbf1_{\{f>v\}}\,dv$
and that $\sum_f f_+\le2/x$. Writing $dL=\Im(dz/x)-\Re(y\,dz/x^2)$,
we integrate the estimates in $v$ and sum over $Q$ to obtain, for an absolute constant $C\ge1$,
\begin{equation}\label{se:capacity}
 \left|\int_{\Gamma\cap F_{t+\theta}}dL\right|
 \le C\left(\eta^4/\theta+J(t+\theta)-J(t)\right),
 \qquad J(t)=1+\int_{\Gamma\setminus F_t}\frac{|dz|}{x}.
\end{equation}
Outside $F_{t+\theta}$, the total weighted length of the rising segments is at most $10r$.
Hence by \eqref{se:angle}, the left-hand side is bounded below by
$2r+r(J(t+\theta)-1-10r)\ge rJ(t)$.
Taking $\theta=\eta(\eta-t)$ and
$N=\sup_{\eta/2\le v<\eta}(\eta-v)J(v)\ge\eta/2$, we obtain from \eqref{se:capacity}
\begin{equation}\label{se:cross}
 (1+r/C)(\eta-t)J(t)\le(\eta-t)J(t+\theta)+\eta^3\le N/(1-\eta)+\eta^3 .
\end{equation}
Taking the supremum in \eqref{se:cross} yields $r/C\le\eta/(1-\eta)+2\eta^2\le2\eta$,
which is impossible for sufficiently small $r$.

Denote by $Y_b(x)$ the supremum of the heights that can be reached at $x>0$ from the
lower edge at a cost less than $5r+b$. By rising vertically from the lower edge
or continuing to the upper edge, we obtain $(b-r)x\le Y_b(x)\le(b+r)x$.
If the graph met $O_\eta$, we could start from a nearby reachable point and
go up vertically beyond the supremum without increasing the cost. To prove the
other two inequalities, we need only append a descent in either direction or a rise of height $(c-b)x$.
This proves \eqref{end:paths}. We extend the graphs to the origin by continuity.

We next join two graphs. Let $p$ be the lower of the two points over $x$
and $\Delta>0$ their vertical distance. By \eqref{li:kcompare} with $A=2$,
we have $|K_{2\Delta}*\sigma_B|\le9\eta$ on $D=D(p,2\Delta)$. Since $1/z-K_{2\Delta}$ vanishes outside $D_{2\Delta}$
and has $L^1$ norm at most $4\pi\Delta$, it follows from Fubini's theorem that
\[
 \int_{D\cap W_{8r}}|B-1|\,dA
 \le40\pi\eta\Delta^2+4\pi\Delta|\sigma_B|(D(p,4\Delta))
 \le56\pi\eta\Delta^2 .
\]
Note that the strip between the two graphs over $[x,x+\Delta]$ is contained in $D$.
Hence we can choose a vertical segment across this strip which, together with the two
portions of the graphs starting at $x$, forms an arc $J$ satisfying
\begin{equation}\label{se:join}
 \operatorname{length}(J)\le4\Delta,\qquad
 \int_J|B-1|\,|dz|\le200\eta\Delta .
\end{equation}

For any Jordan domain $A\subset D_R$ with rectifiable boundary,
it follows from $|\bar\partial B|\le CE$ and Green's formula \cite[(1)]{CV15} that
\begin{equation}\label{se:comparetimes}
 \left|\int_{\partial A} B\,dz\right|
 \le 2\int_A|\bar\partial B|\,dA\le CR\int_A E\,\frac{dA}{|z|}.
\end{equation}

\par\ifdim\pagegoal<\dimexpr\pagetotal+5\baselineskip\relax\newpage\fi
\subsection{The transverse secant}\label{end:sec}

\begin{proof}[Conclusion of the proof of \Cref{intro:obstruction}]
We stop each arc when it first meets a level set
of $\widehat E$ and pair the resulting arcs. By summing over disjoint domains, we shall obtain a contradiction
to \eqref{li:sector}.

\proofstep{1}{Choosing two leaves}
Under the assumption made for contradiction in \Cref{pl:sec}, the transverse measure
is nonzero and nonatomic by \Cref{co:law}. By \Cref{fl:ordered,li:result}
and Fubini's theorem, the above construction applies to uncountably many points
$q$ on a single transversal. Since each leaf meets the transversal in at most countably many points,
we may take the $q$ on distinct leaves. The limiting secant determines $i$,
so we first make the choices for all $1\le i\le m$.

By countability, we may fix $\kappa$, all the sets $I_*$ and a common sector
containing $W_{32r}\setminus\{0\}$ for small $r$, on an uncountable subset.
The cutoff functions $\chi$ are then fixed. On the compact pieces of the flag
charts, the bounds for $|B|/w$ and $|\bar\partial B|/E$, as well as the
bound for $\|\xi\|$ where $\chi=1$ in \eqref{se:lift}, are independent
of $r$ and of the plane.

We first take $M$ sufficiently large as in \textbf{Step~3} and then take $r>0$
sufficiently small for the construction of the graphs and for \textbf{Steps~2--4}.
For each plane and each $i$, choose $z_0\in W_r^\circ$ as in
\eqref{se:tail} with $\Re z_0$ sufficiently large.
On $W_{8r}\setminus O_\eta$, we have $\chi=1$ and
\begin{equation}\label{se:gap}
aH_j/B=\lambda_j+O(r)\qquad(|a-1|\le9r)
\end{equation}
by \eqref{se:mean}, $\widehat E\le\eta/2$ and $d_j/d_i=H_j/H_i$.
By openness, we may choose $y(z_0)=f_i(q)$ on a transversal with rational
complex plaque coordinate. Here $f_i$ denotes the holonomy along $y([0,z_0])$.
Since the set of finite chains in our atlas is countable, we can
fix the charts and all the maps $f_i$ on a further uncountable subset.

In local coordinates, consider the tuples formed by $q$ and the
vectors in \eqref{se:lift} at $f_i(q)$, $1\le i\le m$. Take a
nonisolated tuple and a sequence of tuples corresponding to $q_n\ne q$ which converge
to it. Set $s_n=|q_n-q|\to0$. Passing to a subsequence, we may
assume that $(q_n-q)/s_n\to x$. Identifying the tangent spaces of the transversals
with the normal spaces, we choose $i$ such that $x\in P_i(q)\setminus P_{i-1}(q)$.
By Bott transport (\Cref{gr:sec}), $df_i(q)x$ has a nonzero class
$\bar x$ in $P_i/P_{i-1}$ at $f_i(q)$.

\proofstep{2}{The common time up to a first contact}
For this choice of $i$, we translate the coverings $y_1,y_2\colon\C\to U^\circ$
so that $y_1(0)=f_i(q)$ and $y_2(0)=f_i(q_n)$.
For $\nu=1,2$, we use the notation $B_\nu,E_\nu,w_\nu,\widehat E_\nu,\chi_\nu,H_{\nu,j},
d_{\nu,j},\lambda_{\nu,j},J_{\nu,j}$ on the corresponding plane.
On the first plane, we simply write $H_j=H_{1,j}$,
$\lambda_j=\lambda_{1,j}$ and $J_j=J_{1,j}$.
Derivatives along arcs are taken almost everywhere.

For $|b|<r$, set $a=B_1(z_b)\dot z_b$. Then $|a-1|\le9r$ by
\eqref{se:mean} and \eqref{end:paths}. In order to use the same time parameter
on the second plane, we solve the equation $B_2(z)\dot z=a$ with $z(0)=0$ as long as $B_2(z)\ne0$
(cf.~the linear case in \cite[proof of Proposition~2.7]{DNS14}).
Since $B_2$ is smooth and $|B_2(0)-1|\le2\eta$, this equation admits a unique
locally absolutely continuous solution. In a common smooth cover, write
\[
 P=y_1(z_b(t)),\qquad R=y_2(z(t))=\exp_P h,\qquad \ell=\|h^{1,0}\|,
\]
where $\exp$ denotes the Riemannian exponential map of $\omega_{\rm chart}$.
Here and below we identify a real tangent vector with its $(1,0)$ part. When we pass from one chart to another,
we apply the same local isometry to the two points and to the short geodesic
joining them. With the first plane $\mathfrak p$ fixed, we know that
$\ell(0)=O_{\mathfrak p}(s_n)$ and that the class of $h(0)/s_n$ in the normal space
converges to $df_i(q)x$. Now we fix $\eta_*\in(\eta/2,\eta)$ and stop the solution at the first
$t>0$ for which $\ell(t)=r$ or $\widehat E_2(z(t))=\eta_*$, if such a time exists.

We put $\xi_P=y'_{1,\mathcal F}/B_1$ and $\xi_R=y'_{2,\mathcal F}/B_2$.
To compare the two vectors, we let $\tau=\gamma\xi_R$ be the parallel transport of $\xi_P$ with respect to the Chern connection
along the short geodesic to $R$. We shall estimate $\gamma$. For this purpose we set
$X_j=\tr(J_{2,j}A_\tau)=\gamma H_{2,j}/B_2$.
By our choice in \textbf{Step~1}, we know that $|\gamma(0)-1|\le\eta$ for all sufficiently large $n$.
In particular, we have $X_j(0)=\lambda_{2,j}+O(\eta)$ by \eqref{se:mean}.

If we use the same coordinates for both matrices, we have $A_\tau=A_{\xi_P}+O(\ell)$. Let us now write each matrix
in its own adapted unitary frame. In these frames both matrices are upper triangular up to an error of order
$O(\sqrt\eta)$. In fact, we can apply \eqref{gr:blocks}, since $\|\tau\|=\|\xi_P\|\le C$ and
$\widehat E_\nu\le\eta$. Note that the diagonal entries of the first matrix are $(X_l)$ and those of the second are
$(\lambda_{1,l}+O(\eta))$. Evaluating the two characteristic
polynomials at $X_j$ and comparing the values, we get $\prod_l|X_j-\lambda_{1,l}|\le Cr$.
The discs of radius $(Cr)^{1/(m+1)}$ about the distinct points $\lambda_{1,l}$
are pairwise disjoint. By continuity, $X_j$ cannot leave the disc in which it starts. We thus get
$|X_j-\lambda_{2,j}|\le2(Cr)^{1/(m+1)}+C\eta=o(1)$ uniformly on the whole arc.
Since $\lambda_{2,i}=1$, we deduce that $\chi_2=1$ from the equality
$d_{2,j}/d_{2,i}=X_j/X_i$. For the mean $X_*$ taken over $I_*$, we have
$X_*=1+o(1)$. By the definition of $B_2$, \eqref{se:lift} and
the local homogeneity, we obtain
\begin{equation}\label{se:realclock}
 \gamma=X_*L_*(A_\tau/X_*)=L_*(A_\tau)=L_*(A_{\xi_P})+O(\ell)=1+O(\ell).
\end{equation}
In particular, $H_{2,j}/B_2=\lambda_{2,j}+o(1)$.
For any parallel frame $u_{2,i}$ of $P_i/P_{i-1}$, it follows from \eqref{gr:fields} that
\[
 \frac d{dt}\log\|u_{2,i}(z(t))\|=\Re(aH_{2,i}/B_2)>1/2 .
\]
The strict increase of the norm along each arc implies that the arc is simple.

On the second plane, the graphs $z_{\pm4r}$ in \eqref{end:paths}
lie in $3rx\le\pm y\le5rx$. Since $|Y_b(x)|\le2rx$ and
$\dot z=\dot z_b+O(\eta)$ near the origin by \eqref{se:mean} and continuity,
the arc starts between the two graphs.
Let $u>0$ be the first time, if it exists, at which $z(u)$ lies on one of the
graphs or $|z(u)|=3u$. Joining the two graphs starting at $x=2u$, we obtain a
Jordan domain contained in $W_{6r}\cap D_{3u}$, since the gap is at most $20ru$.
Since $z(u)$ lies outside this domain, the arc meets the boundary again for the first time
at some $s\in(0,u]$. The arc $z([0,s])$ together with either of the boundary arcs
$\Gamma$ joining the origin to $z(s)$ bounds a Jordan domain $A$.
By \eqref{se:join} and \eqref{se:mean}, we have
$\int_\Gamma|B_2-1|\,|dz|\le C\eta u$ and
$\int_0^s a\,dt=z_b(s)+O(\eta s)$. It follows from \eqref{se:comparetimes} and
\eqref{se:tail} that
\[
 |z(s)-z_b(s)|\le C\eta u+\left|\int_{\partial A}B_2\,dz\right|\le C'\eta u .
\]
Since $\Re z(s)<2u$, the first point of contact lies on one of the graphs.
Thus $s=u$ by minimality. This contradicts $|\Im z(u)|\le(2r+C'\eta)u<3r\Re z(u)$.
Hence $z(t)\in W_{6r}$ and $|z(t)|\le3t$. Since $w_2$ has a positive minimum
on each compact disc, $|B_2|=w_2/\|\xi_R\|$ is bounded away from zero
along the portion of the arc in that disc. Thus the solution can be continued
until $\ell=r$ or $\widehat E_2=\eta_*$, or else for all time.

\proofstep{3}{The displacement}
In this step we prove that every arc reaches the level $\widehat E_2=\eta_*$. To do this, we estimate the components of the displacement.
Along $P$ we denote the Chern covariant derivative by $\nabla_t$ and let
$h_l=J_lh$, $p_l=\|h_l\|$. We recall that $J_0$ denotes the projection onto $S_0$ and
$J_l$ the projection onto $S_l\cap S_{l-1}^\perp\simeq P_l/P_{l-1}$ for $l>0$.

Note that the speed of either lifted flag is $\sqrt{\widehat E}\,|a|\|\xi\|=O(r^2)$.
Since both the projections and the inverse exponential map are smooth, we know that
$\nabla_tJ_l=O(r^2)$ and $p_l'=O(r^2)$.
In a local frame we can write $\xi_P=\alpha e(P)$. Using the formula for parallel transport with respect to the Chern connection, we get
$\dot P=a\alpha V(P)$ and
$\dot R=a\alpha\gamma^{-1}(1-\theta_e(h))V(R)+O(\ell^2)$.
By \eqref{se:realclock}, we have $\dot R-\dot P=O(\ell)$. This also gives $\dot h=O(\ell)$.
Thus when we differentiate the equality $R-P=h+O(\ell^2)$, the error term remains of
order $O(\ell^2)$. Taking the difference of the two velocities and applying
\eqref{gr:operator}, we get
\[
 (\nabla_t-aA_{\xi_P})h=(\gamma^{-1}-1)\dot P+O(\ell^2).
\]
Note that $\dot P\in S_0$. The first term on the right-hand side thus belongs to $S_0$ and
is of order $O(r^2\ell)$. On the other hand, by $\dot z_b=a/B_1$ and \eqref{gr:blocks}, we know that
$\nabla_t-aA_{\xi_P}$ preserves each of the subspaces $S_j$. We take the real inner
product with $h_l/p_l$ at the points where $p_l>0$. By \eqref{se:gap}, we get
\begin{equation}\label{se:triangular}
 |p_l'-(\Re\lambda_l)p_l|\le C\Big(rp_l+\sum_{j>l}p_j+\ell^2\Big).
\end{equation}
Here we have used $J_l\nabla_t h_j=-(\nabla_tJ_l)h_j$ for $j>l$ and,
for $l=0$, the inequality $\ell\le\sum_jp_j$.

Note that at $t=0$ the components with $l<i$ need not be $o(s_n)$.
For this reason, we set $q_l=p_l^2$ for $l<i$ and $q_l=rp_l$
for $l\ge i$. Set
\[
 Q=\sum_l M^l q_l\ge\ell^2,\qquad S=2\sum_{\Re\lambda_l>0}M^l q_l-Q .
\]
For $j>l$, we have $M^lp_lp_j\le Q/\sqrt M$ and, for $l\ge i$,
$M^lrp_j\le Q/M$. The terms involving $\ell^2$ contribute $O_M(rQ)$
since $p_l\le r$. By \eqref{se:triangular}, the fact that $p_l'=0$ a.e. on $\{p_l=0\}$
and the condition $\Re\lambda_l\notin(0,16\kappa)$, we obtain a.e.
\begin{equation}\label{se:upper}
 S'-4\kappa S\ge (4\kappa-C/\sqrt M-C_Mr)Q\ge\kappa Q .
\end{equation}
By \textbf{Step~1}, we have $S(0)/s_n\to M^ir\|\bar x\|>0$, since
$\lambda_i=1$, $p_j(0)=o(s_n)$ for $j>i$ and $\ell(0)=O_{\mathfrak p}(s_n)$.
Fix $n$ sufficiently large so that $S(0)>0$. By \eqref{se:upper},
absolute continuity and the estimate $p_l'=O(r^2)$, we have
$S(0)e^{4\kappa t}\le S(t)\le Q(t)\le S'(t)/\kappa=O_M(r^3)$ a.e.
By continuity, $\ell^2\le Q<r^2$ along the whole arc. Hence every arc
reaches the prescribed level before $T=-\log S(0)/(4\kappa)$, independently
of $b$ and $\eta_*$.

\proofstep{4}{Counting the arcs}
On each of the compact pieces of the flag charts, $\widehat E$ is the square of a norm. Thus, on the plane,
we have $w|\nabla\widehat E|\le Cw\sqrt{\widehat E}\sqrt E=CE$.
We first apply the coarea formula \cite[\S3.4.3, Theorem~2]{EG92} on compact annuli.
Passing to the limit by monotone convergence allows us to average the level integrals over $(\eta/2,\eta)$.
In view of Sard's theorem \cite[\S3]{Mil65} and the estimate \eqref{se:tail}, there is a
regular value $\eta_*$ in this interval for which
\begin{equation}\label{se:levels}
 \int_{W_{8r}\cap\{\widehat E_2=\eta_*\}}w_2\,\frac{|dz|}{|z|}
      \le\frac C\eta\int_{W_{8r}}E_2\,\frac{dA}{|z|}\le C\eta^3 .
\end{equation}
The endpoints of all the arcs lie in the compact set obtained by intersecting this level set with
$W_{6r}\cap\overline D_{3T}$. We say that two labels $b,c\in(-r,r)$ are partners
when their arcs meet at a point other than the origin or when we can join their endpoints
along the same level in $W_{8r}^\circ$ in such a way that $|z|$ varies by a factor of
at most two. The compact set in question is disjoint from the origin, so finitely many of these level arcs
suffice to cover it. In any infinite set of labels we can therefore find two which are
partners.

If any partners remain, we take a pair $b<c$ with $d=c-b$ greater than
half the supremum of the distances between the remaining partners. We remove all the labels in
$[b-2d,c+2d]$. This removes, in particular, all the partners of either of the two labels $b,c$.
No two remaining partners can lie on opposite sides of $[b,c]$, since the distance between them is $<2d$.
Thus the intervals we select are disjoint, and no two of their left endpoints are partners.
By what we have just proved about infinite sets of labels, we can only select finitely many pairs, and in the end only finitely
many labels are left. Summing the lengths of the intervals removed, we get $5\sum(c-b)\ge2r$.

We first compare the arcs near the origin. On the second plane we take $Z=B_2(0)z/B_1(0)$ as coordinate. Then
$\dot Z=\dot z_b+O(t)$ near the origin by \textbf{Step~2}, since both
$B_1,B_2$ are smooth. Hence $\Re Z$ increases near the origin and we have $\Im Z=Y_b(\Re Z)+O((\Re Z)^2)$.
By \eqref{end:paths}, we know that these finitely many arcs are strictly ordered there.
Now we fix a pair $b<c$ selected above. There are two cases. If the two arcs meet
again, we follow the arc corresponding to $c$ from the origin until we first meet
the arc corresponding to $b$ again. We cut the two arcs at this point and take $\Gamma$ to be this single point.
In the other case, we can join the endpoints by an arc $\Gamma$ of the level set as above.
By our choice of the stopping times, $\Gamma$ cannot intersect the interior of
either arc. In both cases we get a Jordan domain $A_2$.
We denote by $t,s$ the terminal times corresponding to $b,c$, respectively, and put
$m_*=\max(t,s)$. On the first plane we continue both graphs up to $m_*$
and then join them as in \eqref{se:join}. In this way we get a Jordan domain
$A_1\subset D_{3m_*}$. Note that the distance $\Delta$ between the graphs over $m_*$
is bounded below by $(c-b)m_*$ in view of \eqref{end:paths}.

Let us subtract $\int_{\partial A_2}B_2\,dz$ from $\int_{\partial A_1}B_1\,dz$. In both integrals
we choose the orientation so that we go out from the origin along the $b$-arc. Up to the respective
times $t,s$, the integrals cancel each other by the choice of the common time in \textbf{Step~2}. We only need to consider on the first plane
the remaining part of one graph and the joining arc. Integrating along these two pieces gives $s-t+\sqrt{-1}\Delta$ with an error of at most
$9r|s-t|+200\eta\Delta\le|s-t+\sqrt{-1}\Delta|/2$.
Since we have $|z|\le3m_*$ on the solution arcs and $|z|\le6m_*$ along $\Gamma$,
we get from \eqref{se:comparetimes} and $|B_2|\le Cw_2$ that
\[
 c-b\le C\sum_{l=1}^2\int_{A_l}E_l\,\frac{dA}{|z|}
          +C\int_{\Gamma}w_2\,\frac{|dz|}{|z|}.
\]

The domains $A_1$ are disjoint, since the arc joining each pair of graphs stays between
the two complete graphs. Suppose that two of the level arcs intersect. In this case one of them contains an endpoint
of the other, so that two labels belonging to different pairs would be partners.
As we stopped at the first contact with the level set, we see that the boundaries of the domains
$A_2$ meet only at the origin. Moreover, we know from the order of the arcs near the origin in $W_{8r}$ that none of these domains
contains another. We can now sum over the selected pairs. By \eqref{se:tail} and
\eqref{se:levels}, we get
\[
 \frac{2r}{5}\le\sum(c-b)\le C\eta^3=Cr^{12}.
\]
Here $C$ is independent of both $r$ and the number of pairs. This is
impossible for $r$ sufficiently small in \textbf{Step~1}. The proof of
\Cref{intro:obstruction} is complete.
\end{proof}

\appendix

\section{A section estimate for ordinary and arithmetic jets}\label{sec:count}

In both applications, we take the average with weights $1/i$ over the jet orders $i$
(cf.~\cite[(2.18)]{Dem11}). To estimate the number of sections, we use a flag
(cf.~\cite[Lemma~13.2 and proof of Proposition~13.3]{OpenAI26b}).

Let $Y$ be a smooth integral projective $d$-fold, $d\ge1$, over an
algebraically closed field. For a given rational full flag of $\Omega_Y^1$,
denote by $\mu\colon Y'\to Y$ the projection of the closure of its graph in the
flag bundle. Denote by $F_j$ the successive line quotients of the tautological
flag. Then $\sum_{j=1}^d F_j=\mu^*K_Y$ in additive notation.

Choose $A$ so that $A$ and each of the $A\pm F_j$ are very ample on $Y'$.
The sheaf $\mu_*\OO_{Y'}(-A)$ has rank one. Thus it has a nonzero section after we twist it by a sufficiently large
multiple $H$ of any given very ample divisor on $Y$.
In other words, $\mu^*H-A$ is effective. We can now fix a nonzero section of each of the line bundles
$\mu^*H\pm F_j=(\mu^*H-A)+(A\pm F_j)$.
Throughout this appendix we use the notation $h^i=\dim H^i$. By geometric fibers we mean the fibers taken over algebraic
closures of the corresponding residue fields.

Let $k\ge1$. We give each of the $d$ jet variables of order $i$ the same weight $ia_i$,
$1\le i\le k$. When we use the flag to refine the symmetric powers,
the contribution of the $j$-th variable is $a_iF_j$. The ordinary jets correspond to $a_i=1$, as in
\Cref{pl:terminal}. For the arithmetic jets used in \Cref{gt:curves}, we have to take the $i$-fold Frobenius pullback,
so that $a_i=p^i$ in characteristic $p$. Fix $1/\epsilon\in\Z_{>0}$,
let $N:=kd+1$, $h_k:=\sum_{i=1}^k1/i$ and set
\begin{equation}\label{count:choice}
 m=N^2k!a_k/\epsilon,\qquad t=Nk!h_k a_k,\qquad Q=t/\epsilon=mh_k/N .
\end{equation}
Note that $m,t,Q$ are integers. For each $u\in\mathcal I:=\{u\in\Z_{\ge0}^{k\times d}:
\sum_{i,j}ia_i u_{ij}\le m\}$, set
\begin{equation}\label{count:weights}
                  s_j=\sum_i a_i u_{ij},\qquad D_u=\sum_j|s_j-Q|.
\end{equation}
Given a filtration by subbundles with line quotients, we project a
nonzero section successively onto the quotients until we obtain a nonzero image.
We call this image the \emph{first nonzero coefficient} of the section.

\begin{lemma}\label[lemma]{lem:lower}
Let $\mathcal E$ be a vector bundle on $Y$. Suppose that $\mu^*\mathcal E$
admits a filtration by subbundles with line quotients $\sum_j s_jF_j$,
one for each $u\in\mathcal I$. Then $\mathcal E\otimes\OO(tH-QK_Y)$
admits a nonzero section provided that
\begin{equation}\label{count:threshold}
 h_k\ge48d^2/\epsilon,\qquad t\ge n_* .
\end{equation}
Here we can choose $n_*$ depending only on the polarized model and the flag. More precisely, suppose that we are given
a flat projective model of these data over an integral base of finite type
over $\Z$. Then the same constant works for every geometric fiber,
provided the fibers are integral, $Y$ is smooth and $\mu$ is birational.

Moreover, let us fix $Y,\mu,A,H$ over $\C$ and give $\mathcal E$ any filtration by
subbundles with the same indexed quotients on the largest open set
on which the flag is regular. In this case, for all sufficiently large $k$, we can choose the section in such a way that
$D_u\le t$ for its first nonzero coefficient with respect to this filtration.
\end{lemma}
\begin{proof}
To estimate the number of sections, we put $V:=H^0(Y,\mathcal E\otimes\OO(tH-QK_Y))$ and
$B_u:=tA+\sum_j(s_j-Q)F_j$. By normality, we know that $\mu_*\OO_{Y'}=\OO_Y$.
Thus we can compute $V$ on $Y'$. Note that $\mu^*H-A$ is effective. As we only need a lower bound, we may replace
$\mu^*H$ by $A$. Using the long exact sequences in cohomology for
the successive terms of the filtration, we get $\dim V\ge\sum_{u\in\mathcal I}(h^0-h^1)(B_u)$.

Set $D=D_u$, $n=t+D$ and choose $E\in|nA-B_u|$. The classes of $E$
and $2DA-E$ are sums of $D$ classes of the form $A\pm F_j$, with opposite signs
in the two sums. Hence both linear systems are base point free.
For $n\ge n_*$, it follows from relative Serre vanishing and flatness that
$h^1(nA)=0$ and $h^0(nA)=P(n)$ on every geometric fiber, where $P$ is
the Hilbert polynomial of $A$ \cite[(2.2.1)(ii), (7.9.10.1), (7.9.11)]{EGAIII}.
Since $B_u=nA-E$, the restriction sequences for $nA$ and $nA+E$ on $E$ give
\[
 P(n)-(h^0-h^1)(B_u)=h^0(E,nA|_E)\le h^0(E,(nA+E)|_E)=h^0(nA+E)-P(n).
\]
By finite dimensionality, we may choose finitely many points of $E$
such that the germs at these points determine a section of $nA|_E$. A section of $\OO(E)$
which does not vanish at these points is represented by a unit at each of them. Thus multiplication by this section
is injective on global sections, even when $E$ is nonreduced.
Since $|2DA-E|\ne\varnothing$, we have
$(h^0-h^1)(B_u)\ge2P(t)-P(t+3D)$. As $\deg P=d$, increasing $n_*$
if necessary, we may assume that $P(n)/P(t)\le(7/6)(n/t)^d$ for $n\ge t\ge n_*$.

Put $b=m/N=Q/h_k$, $\lambda=1+1/N$ and $S_j=\sum_i Z_{ij}/i$ on
$\Sigma=\{Z_{ij}\ge0:\sum Z_{ij}\le1\}$. The boxes defined by
$u_{ij}=\lfloor m\lambda Z_{ij}/(ia_i)\rfloor$, $u\in\mathcal I$,
have the same volume and cover $\lambda^{-1}\Sigma$ inside $\Sigma$,
since $d\sum_i ia_i\le b$. On each of these boxes, both $(N+1)S_j-s_j/b$ and $S_j$
belong to $[0,1]$. Hence $|s_j/b-NS_j|\le1$.
Taking averages over $\mathcal I$ and $\Sigma$, we obtain, for $a=\pm1/2$,
\[
 \av_u \mathrm e^{a(s_j-Q)/b}
 \le \mathrm e^{3/2-ah_k}\av_\Sigma(1-aS_j)^{-N}
 =\mathrm e^{3/2}\prod_i\frac{\mathrm e^{-a/i}}{1-a/i}\le \mathrm e^2
\]
by the inequality $\lambda^{N-1}\le \mathrm e$, termwise integration of the power series
using \cite[(1.14)]{Dem11} and the inequalities
$x\le-\log(1-x)\le x+x^2$ for $|x|\le1/2$.
Set $\delta=6d^2/(\epsilon h_k)\le1/8$ by \eqref{count:threshold}.
By the concavity of $x^\delta$ and the convexity of the exponential function,
we obtain
\begin{equation}\label{count:mean}
 \av_u (1+3D_u/t)^d\le\big(\av_u \mathrm e^{D_u/(2db)}\big)^\delta
 \le(2\mathrm e^2)^\delta<3/2.
\end{equation}
Consequently, $\dim V\ge\#\mathcal I\,P(t)/4$.

By the properness of the flag bundle, the flag is regular outside a set of
codimension at least two. For the second filtration induced on $V$,
multiplication by the fixed sections of $\mu^*H\pm F_j$ and Hartogs'
extension theorem yield $\operatorname{gr}_u V\hookrightarrow H^0(Y,(t+D_u)H)$.
For $D_u>t$, it follows from the Hilbert polynomial of the chosen polarization that
$\dim\operatorname{gr}_u V=O_H((t+3D_u)^d-t^d)$. By \eqref{count:mean}, the sum of these dimensions is $o(\dim V)$, since
$\delta\to0$ for fixed $\epsilon$. Hence there is a nonzero graded piece with $D_u\le t$.
\end{proof}

\section{Finiteness of the rational and elliptic curves}\label{gt:sec}

\begin{lemma}\label[lemma]{gt:finite}
Let $X$ be a compact Moishezon manifold of dimension at least two
satisfying \eqref{intro:curv}. Then there are only finitely many rational or
elliptic curves meeting $X\setminus Z_\varphi$.
\end{lemma}
\begin{proof}
Suppose to the contrary that there are infinitely many such curves. Denote by $T$ the
analytic Zariski closure of their union. Then it has an irreducible component
$W$ of dimension $d\ge2$. By irreducibility, the components which are not contained in $Z_\varphi$
cover all these curves and hence their analytic Zariski closure $T$.
By \Cref{lem:modelbase}, we may take a smooth projective modification
$\pi\colon Y\to W$. Fix a very ample divisor $H$ on $Y$.
Let $U$ denote the isomorphism locus of $\pi$ in $W_{\rm reg}\setminus Z_\varphi$
with the other components of $T$ removed. The union of the curves meeting $U$ lies in
$W$ and is Zariski dense in it, since all the remaining curves are contained in $T\setminus U$.
Applying \Cref{lem:meromorphic} to $\pi^{-1}$, we see that the normalizations
$u\colon C\to W$ of the curves meeting this open set admit lifts $f\colon C\to Y$ satisfying
$\deg f^*H\le C_H\int_Cu^*\omega_X$, where $C_H>0$ is independent of the curve.

Denote by $J\subset f^*T^{1,0}Y$ the line subbundle extending $\im df$.
The differential gives a nonzero homomorphism from the tangent bundle of the curve to this line bundle. It follows that
$\deg J\ge2-2g(C)\ge0$. We now apply the isomorphism in \eqref{pl:wedge}
with $(S_l,L,q)=(f^*T^{1,0}Y,J,d-1)$ and compose it with
$\bigwedge^q(\bigwedge^2d\pi)$. Note that at a general point of the curve, $d\pi$ is injective
and $d\pi(J)=\C u'$. Thus we can apply \eqref{pl:direct} to $u$ with
$D=J^{d-2}\otimes f^*K_Y^{-1}$ and $Q=1$. Since the integral of the $\ddc$-term
over $C$ is zero, writing $c_X=1/(2\pi)$, we get
\[
 \deg f^*K_Y\ge(d-2)\deg J+(d-1)c_X\int_C u^*\omega_X
       \ge\frac{(d-1)c_X}{C_H}\deg f^*H .
\]
By Chow's theorem, we know that the maps $f$ are algebraic. The above estimate allows us to apply \Cref{gt:curves}
with $c_0=(d-1)c_X/C_H$. Hence the union of their images is not Zariski dense in $Y$, which is a contradiction.
\end{proof}
Let us explain also how the following proposition applies to a smooth projective surface $Y$ of general type. We fix a very ample
divisor $H$. Since $K_Y$ is big, we can take an effective divisor $D\in|kK_Y-H|$ for some $k\ge1$.
For any rational or elliptic curve with normalization $f\colon C\to Y$,
restricting to the curve yields $k\deg f^*K_Y\ge\deg f^*H$ unless $f(C)\subset\supp D$.
Taking $c_0=1/k$ in the following proposition, we obtain the finiteness of these curves,
since any proper closed subset of $Y$ contains only finitely many curves.
\par\ifdim\pagegoal<\dimexpr\pagetotal+4\baselineskip\relax\pagebreak[4]\fi
\begin{proposition}\label[proposition]{gt:curves}
Let $Y$ be a projective manifold of positive dimension
and let $H$ be a very ample divisor on $Y$.
Consider a collection of nonconstant morphisms $f\colon C\to Y$
from smooth connected projective curves of genus at most one.
Suppose that there exists a constant $c_0>0$ such that
$\deg f^*K_Y\ge c_0\deg f^*H$ for each $f$ in the collection.
Then the union of their images is not Zariski dense in $Y$.
\end{proposition}

This proposition follows from the inequality in
\cite[Corollary~1.3]{Peng26} by taking $E=\varnothing$,
$\pi=\mathrm{id}_C$, $r=1$ and $0<\epsilon<c_0$.
We shall give a direct proof by reduction modulo a prime $p$. The assumption on the degrees,
together with $\deg K_C\le0$, implies that the section constructed in
\Cref{lem:lower} vanishes to high order along the jets of the curves in all
ambient directions. For the filtration and the Witt translations, see
\cite[Lemma~12.4 and \S\S14.3--14.4]{OpenAI26b}.
In \eqref{gt:order}, we assign to the last direction $v_s$ the weight $p^s$.
By means of \eqref{gt:power}, we eliminate the leading terms one at a time,
losing at most one order at each step by \eqref{gt:loss}. To pass to the next lower level, we differentiate further
and take a $p$-th root (cf.~\cite[Lemma~3.4]{OpenAI26a}). The resulting
bound for the pole order at level zero is independent of $p$. Hence we can choose
the marked points before choosing $p$.

\begin{proof}[Proof of \Cref{gt:curves}]
Let $p$ be a prime to be specified later and put $\kappa=\overline{\mathbb F}_p$.
For a $\kappa$-algebra $R$ and $s\ge0$, denote by $W_{s+1}(R)$ the ring
of truncated $p$-typical Witt vectors of length $s+1$. For $z,w\in R$
and $x=(x_0,\ldots,x_s)\in W_{s+1}(R)$, set
\[
 [z]:=(z,0,\ldots,0),\qquad
 V^jx:=(\underbrace{0,\ldots,0}_{j},x_0,\ldots,x_{s-j})
 \quad(0\le j\le s).
\]
Here $[z]$ denotes the Teichm\"uller representative of $z$, $V=V^1$
and $V^j=0$ for $j>s$. We use the superscript $[p^j]$ to denote entrywise
$p^j$-th powers. For any $i,j\ge0$, we have
\cite[Ch.~0, \S\S1.1,~1.3]{Ill79}
\begin{equation}\label{gt:witt}
 x=\sum_{j=0}^s V^j[x_j],\quad
 [z]x=(z^{p^j}x_j)_{j=0}^s,\quad
 px=V(x^{[p]}),\quad
 V^i[z]V^j[w]=V^{i+j}[z^{p^j}w^{p^i}].
\end{equation}

For $k\ge1$, let $\mathcal Y$ be smooth of relative dimension $d$ over
$W_{k+1}(\kappa)$ with special fiber $Y_p$. For $0\le s\le k$, the
arithmetic jet space $\mathscr W_s(\mathcal Y)$ is the Greenberg realization
of $\mathcal Y\bmod p^{s+1}$ \cite[\S\S6--7]{BGA18}.
In terms of $R$-points, we have $\mathscr W_s(\mathcal Y)(R)=\mathcal Y(W_{s+1}(R))$.
Over the special fiber $U$ of an \'etale chart, the reduction map
$\rho_s\colon\mathscr W_s(\mathcal Y)\to Y_p$ is given by
\[
      \rho_s^{-1}(U)\cong U\times\mathbb A^{sd}
                              \xrightarrow{\operatorname{pr}_1} U .
\]
In fact, the kernel of $W_{s+1}(R)\to R$ is nilpotent by \eqref{gt:witt}.
Hence a lift of the coordinates of a point of $U(R)$ determines a unique
lift of the point \cite[(17.1.1), (17.3.1), (17.11.3)--(17.11.4)]{EGAIV}.

Denote by $x=(x_0,\ldots,x_s)\in W_{s+1}(R)^d$ the coordinates of
$x\in\rho_s^{-1}(U)(R)$ and assign to the column $x_i$ the weight $ip^i$.
For a change of coordinates $G$ and a tuple $v$ of nilpotent Witt
vectors, formal \'etaleness yields the Taylor expansion
\begin{equation}\label{gt:change}
 G(x+v)=G(x)+dG_xv+\sum_{|\alpha|\ge2}c_\alpha(x)v^\alpha ,
\end{equation}
where $dG_x$ denotes the Jacobian at $x$. We apply this formula to the
componentwise Teichm\"uller lift $[x_0]$ with
$v=x-[x_0]=\sum_{j=1}^s V^j[x_j]$. By \eqref{gt:witt}, a product
of total shift $i$ is of the form $V^i[\beta]$, where $\beta$ has
weight at most $ip^i$.
For Witt vectors $a,b$, it follows from $[z](a+b)=[z]a+[z]b$ that addition is
homogeneous of degree $p^i$ in column $i$ with respect to the weights $p^j$
(cf.~\cite[Corollary~1.6(a)]{DK15}). Hence the degree is at most $ip^i$
for the weights $jp^j$, since $j\le i$. For $i\ge1$, only $dG_{[x_0]}v$
can contribute a term involving $x_i$ to column $i$. Since
$aV^i[z]=V^i[a_0^{p^i}z]$ in $W_{i+1}(R)$, we see that
$G(x)_i$ is the sum of $(dG_{\rho_s(x)})^{[p^i]}x_i$ and a polynomial
in the preceding columns with regular coefficients on the base.

Applying the same argument to the inverse change of coordinates gives the same bound for the weight.
Since the lifts are unique, the changes of coordinates satisfy the cocycle condition. Thus, for any $m\ge0$,
the spaces of polynomials of weight at most $m$ in $x_1,\ldots,x_s$ define
an algebraic vector bundle on $Y_p$. To filter this bundle we order the multidegrees
$(u_s,\ldots,u_1)$ in the variables $x_s,\ldots,x_1$ lexicographically.
In changing coordinates, the only terms which leave the multidegree unchanged are those linear in the corresponding column.
Let $F$ denote the absolute Frobenius, acting by $a\mapsto a^p$ on functions,
and let $\Sym^b$ denote the $b$-th symmetric power. For the successive quotients we thus obtain
\begin{equation}\label{gt:symbol}
 \bigotimes_{i=1}^s\Sym^{u_i}((F^i)^*\Omega^1_{Y_p}),\qquad
              \sum_{i=1}^s ip^iu_i\le m .
\end{equation}

We return to the given manifold. Put $d=\dim Y$ and take \'etale coordinates on a dense open set
$U\subset Y$. The differentials of these coordinates give the flag used in Appendix~\ref{sec:count}.
We use the wedge product of these differentials to define the canonical divisor $K_Y$. When $a$ is sufficiently
large, we can choose $H'\in|aH|$ containing the pole divisors of this form and
those of the coordinate vector fields. We shall replace $(H,c_0)$ by $(H',c_0/a)$
and delete $\supp H$ from $U$.

In the choice of the constants in \eqref{count:choice}, we take $1/\epsilon\in\Z_{>0}$ sufficiently large so that $2\epsilon<c_0$.
Let $k$ be the smallest integer for which the first inequality in \eqref{count:threshold} holds. We put
\begin{equation}\label{gt:bounds}
 \Gamma_k=(dk+1)^2k!/\epsilon,\qquad
 \Gamma_{s-1}=5^{(\Gamma_s+1)^d}\Gamma_s+2d\quad(s=k,\ldots,1).
\end{equation}

Assume, on the contrary, that the union of the images is Zariski dense. In this case, knowing the values at all the points $f(c)\in U$
suffices to determine a section of $\OO_Y(\Gamma_0H)$. Since the space of sections is finite dimensional,
we only need to take the values at finitely many of these points. In other words, we can choose a finite set $Z$ of such points with
$H^0(Y,\mathcal I_Z(\Gamma_0H))=0$, where $\mathcal I_Z$ is the ideal sheaf of $Z$.

We spread out the chosen pointed maps and the data in Appendix~\ref{sec:count}
over a finitely generated $\Z$-subalgebra of $\C$. Since its fraction field is
separably generated over $\mathbb Q$, we may assume that the base is smooth
over $\Z$ after shrinking it. We may further assume that $Y',Y,C$ are flat and projective
with geometrically integral fibers and that $Y,C$ are smooth, while preserving the
\'etale coordinates, the isomorphism over $U$ and the pole bounds
\cite[(8.8.2), (11.2.6)(ii), (12.2.4)(viii), (17.7.8)(ii)]{EGAIV}.
The Euler characteristics of $\OO_C$, $f^*\OO(H)$ and $f^*K_Y$ are
constant by \cite[(7.9.4)]{EGAIII}. Hence the genera and the degrees remain
unchanged. In particular, $f$ remains nonconstant, since $\deg f^*H>0$.
We may also assume that $Z$ is a disjoint union of sections in $U$.
Since $\OO_Y,\OO_Z$ are flat over the base, $\mathcal I_Z$ is also flat,
and its formation commutes with base change. By the semicontinuity theorem
\cite[(7.7.5), I]{EGAIII}, the vanishing still holds after a further shrinking of the base.

The image of the smooth base in $\operatorname{Spec}\Z$ is open. Hence we
may choose a $\kappa$-point with $p>\max\{\Gamma_0,n_*\}$, where $n_*$
is as in \Cref{lem:lower}. By smoothness, this point lifts to
$W_{k+1}(\kappa)$, which gives lifts $\mathcal C\to\mathcal Y$ of the pointed maps. For $0\le s\le k$, denote by
$Z_s\subset\mathscr W_s(\mathcal Y)$ the set of images of the lifted marked
points after truncation to length $s+1$. In particular, $Z_0$ is the reduction of $Z$.

For any rational function $g$ regular at $x\in\rho_s^{-1}(U)$, we define
\begin{equation}\label{gt:order}
 \nu_x(g):=\ord_z g(x+[z]v),\qquad \nu_x(0)=+\infty ,
\end{equation}
where $z$ is a formal variable and $v$ is a tuple of $d$ indeterminate Witt vectors
with columns $v_i$. We add $[z]v$ in the chosen coordinates, taking the
unique lift at $x$ modulo each power of $z$. By \eqref{gt:witt}, the order $\nu_x(g)$
for $g\ne0$ is the least weight of the monomials in $g(x+v)$ when we assign weight $p^i$ to $v_i$,
$0\le i\le s$. We denote by $\operatorname{wt}$ the degree with weights $ip^i$ on
$x_i$, $1\le i\le s$, and by $(g)_\infty$ the pole divisor of the function.

We now proceed by descending induction on $s=k,\ldots,0$. For each of these integers we shall find a
nonzero rational function $Q_s$, polynomial in the variables $x_1,\ldots,x_s$, such that
\begin{equation}\label{gt:vanish}
 \operatorname{wt}Q_s\le \Gamma_s p^s,\qquad
 (Q_s)_\infty\le \Gamma_s p^s\rho_s^*H,\qquad
 \nu_x(Q_s)>2sd p^s\quad(x\in Z_s).
\end{equation}
To see why this suffices, take $s=0$. By the estimate for the pole order and the vanishing at the marked points, we would have
$0\ne Q_0\in H^0(Y_p,\mathcal I_{Z_0}(\Gamma_0H))$.
This contradicts the choice of $Z$.

\proofstep{1}{Construction at level $k$}
First we put $a_i=p^i$ in \eqref{count:choice}. Since $2\le h_k\le(k+1)/2$,
we get $n_*<p\le2dkp^k<t$ and $t+Q\le m=\Gamma_k p^k$.
In \eqref{gt:symbol} we let $s=k$ and $u_i=\sum_j u_{ij}$. Using the flag to refine the symmetric powers
on $Y'$, we get the line quotients in \eqref{count:weights}. By \Cref{lem:lower}, we have a nonzero section $Q_k$ with twist $tH-QK_Y\le(t+Q)H\le mH$.
This proves the first two inequalities in \eqref{gt:vanish}.

To prove the vanishing, fix one of the maps $f$ chosen above and write $Q_k=q_e\rho_k^*e$ in a local frame $e$
of $\OO(tH-QK_Y)$. Consider the coefficients in the expansion of $q_e(x+[z]v)$
and pull them back under $\mathscr W_k(\mathcal C)\to\mathscr W_k(\mathcal Y)$. We use
\'etale coordinates even over $H$. Suppose that, after pulling back and considering all charts,
the first term which does not vanish is $z^rP(x,v)$, where $r<t$.
Note that $[z]^n=0$ modulo $z^n$. Thus by \eqref{gt:change},
when we change coordinates by $G$ and replace the local frame by $e'=\lambda e$, we have
\[
 G(x+[z]v)=G(x)+[z](dG_xv+[z]w),\qquad
 P(x,v)=\lambda(\rho_k(x))P'(x,dG_xv).
\]
Here $w$ is a tuple of Witt vectors and $P'$ is the coefficient of $z^r$ in the new coordinates.
In computing this coefficient, the terms of lower order make no contribution, since they vanish after pullback.
This explains why we can put $z=0$ both in $dG_xv+[z]w$ and in the change of frame.
Among the nonzero homogeneous components of $P$, take the one of least total degree
in $v$. To find its transformation law, it suffices to retain the linear part of $dG_xv$.
The action of this linear part on $v_i$ is precisely $(dG_{\rho_k(x)})^{[p^i]}$. Indeed, given
$a\in W_{k+1}(R)$, we see from \eqref{gt:witt} that
$aV^i[\tau]=V^i[a_0^{p^i}\tau]$ in $W_{k+1}(R[\tau]/(\tau^2))$.

Denote the coordinate vector fields by $E_j$ and substitute
$v_i=\sum_{j=1}^d c_{ij}(F^i)^*E_j$, $0\le i\le k$, where the constants $c_{ij}\in\kappa$ are general.
The fields $E_j$ form a frame at $f(c)$ and hence at a general point of $C$.
For this reason the homogeneous component just chosen is still nonzero after the substitution.
Every monomial occurring in it has weight $r$ by \eqref{gt:order}. Using the bound
$p^iH$ for the poles of $v_i$, we therefore obtain a polynomial in the curve jets with values in
$f^*\OO((t+r)H-QK_Y)$. The polynomial is regular also over $H$ and at points where $df$ vanishes.

A finite covering of $C$ by coordinate charts gives a common upper bound for the weight.
Let $b_i$ be the degrees in the jet variables of the curve and put $b:=\sum_{i=1}^k p^ib_i$.
Now we apply \eqref{gt:symbol} to $\mathcal C$. For the degree of any of the line quotients,
we get after twisting
\[
 \deg\big(f^*\OO((t+r)H-QK_Y)\otimes K_C^b\big)
 \le(t+r-c_0Q)\deg f^*H<0 ,
\]
where we have used $\deg K_C\le0$, $r<t$ and $2\epsilon<c_0$. In particular, none of the
line quotients can have a nonzero section. This contradicts the nonvanishing proved above. Noting that $tH-QK_Y$
restricts to zero on $U$, we get $\nu_x(Q_k)\ge t$ for any $x\in Z_k$.

\proofstep{2}{The induction step}
Suppose that for some $1\le s\le k$ we have proved \eqref{gt:vanish} for $Q_s$.
To eliminate the last column $y:=x_s=(y_1,\ldots,y_d)$, we use the following operators. For a rational function $g$ at any level and
a general point $x$, we put $(D_jg)(x):=\partial_wg(x+[w]e_j)|_{w=0}$,
where $w$ denotes a formal variable and $e_j$ the $j$-th coordinate vector,
$1\le j\le d$. Note that the translations commute with truncation. Moreover, translations in independent
parameters commute with each other, so the corresponding coefficient operators also commute. Taking $p^i$-th powers under composition and using
$p^i[w]=V^i[w^{p^i}]$, we get
\[
 (D_j^{p^i}g)(x)=\operatorname{coeff}_{w^{p^i}}g(x+p^i[w]e_j)
 =\left.\frac d{dw}g(x+V^i[w]e_j)\right|_{w=0}\qquad(0\le i\le s).
\]
The translation in the last expression adds $we_j$ to $x_i$ and leaves the preceding
columns unchanged. Hence the $D_j^{p^i}$ form a triangular frame on
$\rho_s^{-1}(U)$ and
\begin{equation}\label{gt:power}
 D_j^{p^s}=\partial_{y_j}\quad\text{at level }s,\qquad
 D_j^{p^s}=0\quad\text{at level }s-1.
\end{equation}

By the calculation in \textbf{Step~1} with $i=0$, the $D_j$ transform
by the ordinary Jacobian. In particular, $uD_j$ is regular for any local defining equation
$u$ of $\rho_s^*H$. Applying $D_j$ to $u^{-M}g$ with $g$ regular, we see that
the upper bound for the pole order increases from $M$ to at most $M+2$.
It follows from Witt addition that $D_j$ does not increase the weight.
By the equality $[z][w]=[zw]$, we have
\begin{equation}\label{gt:loss}
 z(D_jg)(x+[z]v)=
 \left.\frac{d}{dw}g\bigl(x+[z](v+[w]e_j)\bigr)\right|_{w=0}.
\end{equation}
Hence $\nu_x(D_jg)\ge\nu_x(g)-1$ by \eqref{gt:order}.

Let $K$ be the function field of $\mathscr W_{s-1}(\mathcal Y)$.
We start with $g=Q_s\in K[y]$. Note that the degree of this polynomial in $y$ does not exceed
$\Gamma_s<p$, as the weight of each $y_i$ is $sp^s$.
Suppose that $g$ depends on $y$. Let $hy^\alpha$ be the leading term with respect to the graded
lexicographic order. In this case we have $\partial_y^\alpha g=(\prod_i\alpha_i!)h\ne0$.
We take an index $j$ for which $\alpha_j>0$ and put $g'=hD_jg-gD_jh$.
By the addition law for Witt vectors, we know that $D_jK\subset K$ and $D_jy_i\in K$. Thus in the two products the original leading monomial
has the same coefficient, and no higher monomial appears. On taking the difference, this monomial disappears.
We still need to show that the difference is nonzero. To do this, note that
$D_j(h^{p-1}g)=h^{p-2}g'$. Since $0<\alpha_j<p$, using \eqref{gt:power} we get
\[
 D_j^{p^s-1}(h^{p-2}g')=D_j^{p^s}(h^{p-1}g)
       =h^{p-1}\partial_{y_j}g\ne0 .
\]
For any $x\in Z_s$, the above expression for the leading coefficient in terms of derivatives shows that $h$ is regular at this point.
We apply \eqref{gt:loss} to each of the two products and get
$\nu_x(g')\ge\nu_x(g)+\nu_x(h)-1$. In particular, we lose at most one order of vanishing,
and if $h(x)=0$ we lose none. Note also that each product defining $g'$ involves two copies of $g$
and a total of $p^s|\alpha|+1$ differentiations. Thus if a common bound for the weight and the pole order is
$M\ge\Gamma_s p^s$, we may take as the new bound $2M+2p^s|\alpha|+2\le5M$.
Now we replace $g$ by $g'$ and repeat the above argument. At each step the leading
monomial strictly decreases. Hence we arrive at a function independent of the last column in fewer than $(\Gamma_s+1)^d<p$ steps by
\eqref{gt:bounds}. Since truncation is locally a projection, commutes with
translation and maps $Z_s$ onto $Z_{s-1}$, the same bounds hold when we descend $g$ to the preceding level.

At level $s-1$, replace $g$ by a nonzero derivative $(\prod_jD_j^{\beta_j})g$
with $|\beta|$ maximal. Then $|\beta|\le d(p^s-1)$ by \eqref{gt:power}.
Thus all $D_jg=0$, and it follows from the triangular frame that $dg=0$.
Since the field $\kappa$ is perfect, the Cartier isomorphism in degree zero
\cite[Ch.~0, (2.1.6), Theorem~2.1.9]{Ill79}
yields $g=Q_{s-1}^p$ with $Q_{s-1}$ regular on $\rho_{s-1}^{-1}(U)$,
and hence polynomial in $x_1,\ldots,x_{s-1}$ by the local product description.

The last differentiations increase the pole bound by at most $2d(p^s-1)$.
Taking the root divides the weights and the pole orders by $p$. This gives the first two
bounds by \eqref{gt:bounds}. For any $x\in Z_{s-1}$, it follows from \eqref{gt:loss}
and $p\le dp^s$ that
\begin{equation}\label{gt:round}
 p\nu_x(Q_{s-1})>2sd p^s-p-d(p^s-1)\ge2(s-1)d p^s.
\end{equation}
Dividing by $p$ in \eqref{gt:round}, we complete the induction.
\end{proof}
\par\ifdim\pagegoal<\dimexpr\pagetotal+7\baselineskip\relax\newpage\fi
\section*{Acknowledgments}

The authors thank Xiangsheng Wei for helpful discussions on Appendix~\ref{gt:sec}.
The first author is supported by the Nankai Zhide Foundation,
the China Postdoctoral Science Foundation (CPSF, Grant Nos.~2025M783109
and~2026T190821), and the Postdoctoral Fellowship Program of CPSF
(Grade~B, Grant No.~GZB20260739).

\section*{AI Use Declaration}

The main idea of this work arose from exploratory discussions with AI.
The authors take full responsibility for the paper, including
the arguments and references.

\end{document}